\documentclass[11pt,reqno,oneside]{amsart}
\usepackage[T1]{fontenc}
\usepackage{lmodern,amssymb,mathtools,microtype}
\usepackage[a4paper,textwidth=156mm,textheight=230mm,centering,
 headheight=13pt,headsep=7mm]{geometry}
\usepackage{xcolor,needspace}
\usepackage[pdfencoding=auto,psdextra]{hyperref}
\definecolor{inkblue}{HTML}{234B5B}
\hypersetup{colorlinks=true,linkcolor=inkblue,citecolor=inkblue,urlcolor=inkblue,
 pdftitle={The limit shape of uniform alternating sign matrices},
 pdfauthor={Alexey Bufetov and Evgeny Obukhov},
 pdfsubject={Law of large numbers for the height function of uniformly random alternating sign matrices}}
\newtheorem{theorem}{Theorem}[section]
\newtheorem{proposition}[theorem]{Proposition}
\newtheorem{lemma}[theorem]{Lemma}
\newtheorem{corollary}[theorem]{Corollary}
\newtheorem{conjecture}[theorem]{Conjecture}
\theoremstyle{definition}
\newtheorem{definition}[theorem]{Definition}

\theoremstyle{remark}
\newtheorem{remark}[theorem]{Remark}
\numberwithin{equation}{section}

\usepackage{tikz}
\usepackage{graphicx}
\usetikzlibrary{arrows.meta,calc}

\allowdisplaybreaks[2]
\newcommand{\R}{\mathbb R}

\newcommand{\one}{\mathbf 1}
\title[Limit shape of alternating sign matrices]
{The limit shape of uniform alternating sign matrices}
\author{Alexey Bufetov}
\address{Institute of Mathematics, Leipzig University, Germany}
\email{alexey.bufetov@gmail.com}
\author{Evgeny Obukhov}
\email{evgobmm@gmail.com}
\date{}
\begin{document}
	
	\begin{abstract}
		We prove a law of large numbers for the height function of uniformly random alternating sign matrices (equivalently, the six-vertex model with equal weights and domain-wall boundary conditions). Our proof combines the variational principle of Lammers–Tassy with a rigorous Bethe ansatz analysis of the periodic six-vertex model in external fields. The construction of the limit shape fits naturally into the conductivity-harmonic framework of Kenyon–Prause.
		
		We also supply a complete Lean formalization of the result. 
	\end{abstract}
	
\maketitle
\tableofcontents
\medskip

\section{Introduction and statement of the result}\label{intro:section}\label{sec:introduction}

\subsection{Result}\label{sec:result}
\label{intro:asmdef}\label{intro:heightdef}\label{intro:regions}
\label{sec:first-description}\label{sec:second-description}

An \emph{alternating sign matrix} (ASM) of order $N$ is an
$N\times N$ matrix with entries from $\{-1,0,1\}$ such that, in every
row and every column, the nonzero entries alternate in sign,
beginning and ending with $+1$.  We write $\mathrm{ASM}_N$ for the
set of these matrices; see, e.g., \cite{Bressoud99,Propp01}.

Let $A^{(N)}=(A_{ij})_{1\leq i,j\leq N}$ be the random uniformly distributed alternating sign matrix of size $N$.
The \emph{corner-sum height} $C_A(i,j)$ of a matrix $A$ is the sum
of the entries in its first $i$ rows and first $j$ columns. For the random matrix $A^{(N)}$, it becomes a random variable:
\begin{equation}\label{eq:cornerdef}
	C_N(i,j):=\sum_{a=1}^{i}\sum_{b=1}^{j}A_{ab}, \qquad 0 \le i,j \le N.
\end{equation}
Define its scaled version $c_N: [0,1]^2 \to \R$ via bilinear interpolation
of the values $c_N(i/N,j/N):=N^{-1}C_N(i,j)$,
$0\leq i,j\leq N$.

\par\medskip\noindent\begin{minipage}{\textwidth}
\begin{theorem}\label{thm:main}\label{intro:thm}
	
	There exists a function $c: [0,1]^2 \to \R$ such that
	for every $\varepsilon>0$, there are $a_\varepsilon>0$ and $N_\varepsilon<\infty$ such that
	\begin{equation}\label{eq:LLN}
		\mathrm{Prob} \bigl(\sup_{(x,y) \in [0,1]^2 } \left| c_N (x,y)-c(x,y) \right| >\varepsilon\bigr)
		\leq \exp(-a_\varepsilon N^2),\qquad N\geq N_\varepsilon.
	\end{equation}
	
	The function $c(x,y)$ can be defined explicitly in two equivalent ways, given below. 
\end{theorem}
\end{minipage}\par\medskip

To define the answer, first recall the quadratic function defining the
arctic curve in the lower-left quarter (predicted by Colomo--Pronko \cite{ColomoPronkoLimit10} and Colomo--Sportiello \cite{ColomoSportiello16}, and rigorously
established by Aggarwal \cite{Aggarwal20}):
\begin{equation}\label{eq:arctic-quadratic}
	\mathcal Q(x,y):=x^2+y^2-xy-x-y+\frac14.
\end{equation}
We first specify $c(x,y)$ on the known frozen region and on the two midlines:  
\begin{equation}\label{eq:c-quarter-first}
	\begin{aligned}
		c(x,y):=0, \qquad
		0\le x,y<\frac12, \quad \mathcal Q(x,y)\ge0,\\
		c\left(x,\frac12\right)=\frac{x}{2}, \ 
		0\le x\le\frac12,\qquad 
		c\left(\frac12,y\right)=\frac{y}{2}, \ 
		0\le y\le\frac12. 
	\end{aligned}
\end{equation}
Also, $c(x,y)$ on $[0,1]^2$ has the following symmetries:
\begin{equation}\label{eq:c-reflections}
	c(1-x,y)=y-c(x,y),\qquad
	c(x,1-y)=x-c(x,y).
\end{equation}
Thus, it remains to define $c(x,y)$ on $\{ (x,y): 0 < x,y<\frac12,\ \mathcal Q(x,y)<0 \}$.

Throughout the paper, we use the notation
\begin{equation}\label{intro:liquid}
 S=[0,1]^2,\qquad D=(0,1)^2,\qquad
 U=\{(x,y)\in(0,\tfrac12)^2:\mathcal Q(x,y)<0\}.
\end{equation}
We also set
\begin{equation}\label{intro:strip}
 \alpha=\frac\pi3,\qquad I_B=[-B,B],\qquad
 \mathcal D=\{(B,\theta):B>0,\ |\theta|<\alpha\}.
\end{equation}

\medskip
\needspace{4\baselineskip}
\noindent\textit{Fredholm determinant description.}\enspace
For $B>0$, let $K_B$ be the integral operator on $L^2([-B,B])$ defined via
\begin{equation}\label{eq:fredholm-kernel}
(K_Bf)(t)=\int_{-B}^{B}k(t-s)f(s)\,ds, \qquad \mbox{where $k(z):=\frac{\sqrt3}{2\pi\bigl(1+2\cosh z\bigr)}$}
\end{equation}

We also introduce the function
\begin{equation}\label{eq:ell-def}
    \ell(z):=
    \frac{\sqrt3}
    {4\pi\cosh(z/2)\bigl(2\cosh(z/2)+\sqrt3\bigr)},
    \qquad |\operatorname{Im}z|<\pi.
\end{equation}
For $|v|<\pi$, denote by $Q_{B,v}$ the rank-one operator on
$L^2([-B,B])$ given by
\begin{equation}\label{eq:rank-one}
    (Q_{B,v}f)(t)
    :=\int_{-B}^{B}\ell(s+iv)f(s)\,ds.
\end{equation}
Note that the integral kernel of $Q_{B,v}$ is independent of $t$. Define
\begin{equation}\label{eq:fredholm-dets}
    \tau(B):=\det\bigl(I-K_B\bigr),\qquad
    \tau(B,v):=\det\bigl(I-K_B+Q_{B,v}\bigr),
\end{equation}
and the real-valued function
\begin{equation}\label{eq:P-fredholm}
    \mathcal P(B,v):=\frac{\tau(B,v)}{\tau(B)}-1,
    \qquad B>0,\quad |v|<\pi.
\end{equation}
Lemma~\ref{an:invertibility} below proves that this quotient is well defined and gives a useful integral representation of $\mathcal P(B,v)$ \eqref{an:moment-eq}.

For $0<x,y<1/2$ with $\mathcal Q(x,y)<0$, define
\begin{equation}\label{eq:phase-first}
    \Phi_{x,y}(B,\theta)
    :=x\mathcal P(B,\theta-\frac{2\pi}{3})
      +y\mathcal P(B,\theta+\frac{2\pi}{3})
      +(x+y-1)\mathcal P(B,\theta),
\end{equation}
for $B>0$ and $|\theta|<\pi/3$. Let
$(B(x,y),\theta(x,y))$ be the unique solution of
\begin{equation}\label{eq:stationary-first}
    \partial_B\Phi_{x,y}(B,\theta)=0,
    \qquad
    \partial_\theta\Phi_{x,y}(B,\theta)=0,
    \qquad B>0,\quad |\theta|<\pi/3.
\end{equation}
The existence and uniqueness of this solution are proved in
Theorem~\ref{geo:unique} below. We set
\begin{equation}\label{eq:c-liquid-first}
    c(x,y):=
    \Phi_{x,y}\bigl(B(x,y),\theta(x,y)\bigr).
\end{equation}

This defines $c$ in the liquid part of the lower-left quarter of the
square.

\medskip
\needspace{4\baselineskip}
\noindent\textit{Differential equation description.}\enspace
We now give a differential equation description of the limit shape,
involving a particular solution of Painlev\'e~VI and a linear
elliptic equation. 

Let $r(B)$ be the unique real-analytic solution for $B\geq0$ of
\begin{equation}\label{eq:r-pvi}
    r''
    =r-2r^3
      +2r\coth(3B)\sqrt{(r')^2+r^4-r^2},
    \qquad B>0,
\end{equation}
where the square-root is nonnegative, with
\begin{equation}\label{eq:r-pvi-data}
    r(0)=0,
    \qquad
    r'(0)=\frac{\sqrt3}{\pi}.
\end{equation}
Define
\begin{equation}\label{eq:rho-pvi}
    \rho(B):=\frac{r(B)}{\sinh(3B)},
    \qquad
    \rho(0)=\frac{1}{\pi\sqrt3}.
\end{equation}

Let
\[
    \mathbf F(B,\theta)
    =\bigl(F_0(B,\theta),F_1(B,\theta),F_2(B,\theta)\bigr)
\]
be the unique real-analytic solution for $B\geq0$ and
$|\theta|<\pi/3$ of
\begin{equation}\label{eq:F-pde}
    \partial_B^2\mathbf F+\partial_\theta^2\mathbf F
    =2\rho(B)\,\partial_B\mathbf F,
\end{equation}
with Cauchy data
\begin{equation}\label{eq:F-data}
    \mathbf F(0,\theta)=0,
    \qquad
    \partial_B\mathbf F(0,\theta)
    =\frac{
        \bigl(1,\cos(\theta/2),\sin(\theta/2)\bigr)
      }{\cos(3\theta/2)}.
\end{equation}

For $(x,y)\in[0,1]^2$, set
\begin{equation}\label{eq:XY-coordinates}
    X:=\frac{2-x-y}{\sqrt3},
    \qquad
    Y:=x-y.
\end{equation}
Then
\begin{equation}\label{eq:delta-circle}
    \mathcal Q(x,y)=\frac34\bigl(X^2+Y^2-1\bigr).
\end{equation}
For $0<x,y<1/2$ with $\mathcal Q(x,y)<0$, define
\begin{equation}\label{eq:phase-second}
    \Psi_{x,y}(B,\theta)
    :=F_0(B,\theta)-X F_1(B,\theta)-Y F_2(B,\theta).
\end{equation}
Let $(B(x,y),\theta(x,y))$ be the unique solution in
$B>0$, $|\theta|<\pi/3$ of
\begin{equation}\label{eq:stationary-second}
    \partial_B\Psi_{x,y}(B,\theta)=0,
    \qquad
    \partial_\theta\Psi_{x,y}(B,\theta)=0.
\end{equation}
Then
\begin{equation}\label{eq:c-liquid-second}
    c(x,y)
    :=\frac{3}{2\pi}\,
      \Psi_{x,y}\bigl(B(x,y),\theta(x,y)\bigr).
\end{equation}

The equivalence of the two descriptions is proved in
Proposition~\ref{an:vector-proposition}, which gives an explicit linear
relation between $\bigl(F_0,F_1,F_2\bigr)$ and the three shifted functions
$\mathcal P(B,\theta)$ and
$\mathcal P\left(B,\theta\pm\frac{2\pi}{3}\right)$, see
\eqref{an:vector-phase}.

\subsection{Brief history}\label{sec:history}

The problem considered in this paper has its origins in two research directions:
the study of exactly solvable models in statistical mechanics and the
enumerative theory of alternating sign matrices. Their interplay has led
to a number of remarkable results on the enumeration, asymptotic
behavior, and geometry of these matrices.

\medskip
\noindent\textit{The six-vertex model and the enumeration of alternating sign matrices.}
The physical origins of the six-vertex model go back to Pauling's work
on the residual entropy of ice \cite{Pauling35}. In 1967 Lieb computed
the exact residual entropy of square ice \cite{LiebIce}, one of the
fundamental results in the theory of exactly solvable lattice models.
The solution of the more general six-vertex model, including the
computation of the free energy in external electric fields, was
developed in the works of Lieb, Sutherland, C.N. Yang, and C.P. Yang
\cite{LiebIce,Sutherland67,SutherlandYangYang67}; see
\cite{LiebWu72,Baxter} for classical accounts. These results concern
the thermodynamic limit of the periodic model and provide important
information about the spatially inhomogeneous profiles that arise under
fixed boundary conditions.

Alternating sign matrices were introduced by Mills, Robbins, and Rumsey
in the early 1980s \cite{MillsRobbinsRumsey83}; they also arose in the
study of generalizations of the notion of the determinant \cite{RobbinsRumsey86}.
Mills, Robbins, and Rumsey conjectured the product formula
\[
    |\mathrm{ASM}_N|=\prod_{j=0}^{N-1}\frac{(3j+1)!}{(N+j)!}
\]
for the number of alternating sign matrices of order $N$.
The conjecture was proved by Zeilberger \cite{Zeilberger96}; shortly
afterwards, Kuperberg \cite{Kuperberg96} gave a second proof based on
the correspondence between alternating sign matrices and configurations
of the six-vertex model with domain-wall boundary conditions.
We refer to Bressoud's book \cite{Bressoud99} for a detailed account of
the history of the enumeration problem and to Propp's survey
\cite{Propp01} for several equivalent realizations of these matrices.

Domain-wall boundary conditions were introduced in Korepin's work
on the quantum inverse scattering method \cite{Korepin}. The celebrated
determinant formula for the partition function of the model with these
boundary conditions was obtained by Izergin \cite{Izergin87}; see also
\cite{IzerginCokerKorepin92}. This formula underlies Kuperberg's proof
and numerous subsequent developments. Refined enumeration results,
in particular, Zeilberger's formula \cite{ZeilbergerRefined96} for the
number of ASMs with the unique $1$ in the first row at a prescribed
position, give exact information about the model at the boundary and
have played an important role in the study of its asymptotic geometry.

\medskip
\noindent\textit{Random tilings and the limit-shape phenomenon.}
An important context for the study of the asymptotic geometry of
alternating sign matrices is provided by the theory of random tilings.
Connections between alternating sign matrices and domino tilings of
Aztec diamonds were investigated by Elkies, Kuperberg, Larsen, and
Propp \cite{ElkiesKuperbergLarsenPropp92}. In particular, the
$2$-enumeration of ASMs (with a factor of $2$ for each entry equal to
$-1$) is related to the enumeration of domino tilings of the Aztec
diamond and corresponds to a free-fermionic specialization of the
six-vertex model.

The discovery of the arctic circle phenomenon for uniformly random
domino tilings of the Aztec diamond by Jockusch, Propp, and Shor
\cite{JockuschProppShor}, the description of their local statistics by
Cohn, Elkies, and Propp \cite{CohnElkiesPropp96}, and the determination
of the limit shape of a uniformly random boxed plane partition by
Cohn, Larsen, and Propp \cite{CohnLarsenPropp98} were among the first
rigorous results giving detailed information on spatial phase
separation and macroscopic profiles in random two-dimensional lattice
models. The general variational principle for domino tilings was
established by Cohn, Kenyon, and Propp \cite{CKP}. Subsequent works of
Kenyon, Okounkov, and Sheffield \cite{KenyonOkounkovSheffield06} and
Kenyon and Okounkov \cite{KenyonOkounkov07} revealed the rich algebraic
and analytic structure underlying dimer limit shapes. In particular,
the complex Burgers equation provides a powerful tool for explicitly
solving the corresponding variational problems.

The uniform ASM measure, however, is not a free-fermionic
specialization: in the usual notation for the six-vertex model,
$\Delta=(a^2+b^2-c^2)/(2ab)$, the ice point corresponds to
$\Delta=1/2$, rather than $\Delta=0$. The determinantal methods
available for dimer models are therefore not directly applicable.
The determination of the limit shape of a uniform ASM might be seen as a natural
counterpart of the classical random-tiling problems (like the limit shape of uniformly random domino tilings of the Aztec diamond) in the setting of
an interacting integrable model.

\medskip
\noindent\textit{Domain-wall free energy and spatial phase separation.}
The thermodynamic limit of the six-vertex model with domain-wall
boundary conditions was investigated by Korepin and Zinn-Justin
\cite{KorepinZinnJustin00} and by Zinn-Justin \cite{ZinnJustin00}.
Zinn-Justin's representation of the domain-wall partition function in
terms of a matrix integral opened the way to methods of random matrix
theory. The asymptotics of the partition function in the disordered
regime were rigorously established by Bleher and Fokin
\cite{BleherFokin06}. For subsequent developments covering other
regimes, see the monograph of Bleher and Liechty
\cite{BleherLiechty14} and the references therein.

Numerical investigations provided strong evidence for the coexistence
of frozen and disordered regions in the six-vertex model with
domain-wall boundary conditions; see, in particular, the works of
Sylju{\aa}sen and Zvonarev \cite{SyljuasenZvonarev04}, Allison and
Reshetikhin \cite{AllisonReshetikhin05}, and Wieland \cite{WielandASM}.

\medskip
\noindent\textit{The arctic curve.}
A major step towards the understanding of the asymptotic geometry of alternating sign matrices was made by
Colomo and Pronko. In \cite{ColomoPronkoEFP08} they obtained exact
representations for the emptiness formation probability, a nonlocal
observable measuring the probability of a prescribed frozen corner
region. By analyzing the associated multiple integrals under a
hypothesis on the condensation of solutions of the saddle-point
equations, they predicted the explicit arctic curve for uniformly
random ASMs \cite{ColomoPronkoLimit10}. Colomo and Pronko also obtained a parametric
prediction for the arctic curve in the entire disordered regime
\cite{ColomoPronkoArctic10}. The corresponding prediction for the
outer arctic curve in the antiferroelectric regime was subsequently obtained by
Colomo, Pronko, and Zinn-Justin \cite{ColomoPronkoZinnJustin10}.

A different approach was introduced by Colomo and Sportiello
\cite{ColomoSportiello16}. Their tangent method relates the geometry
of the arctic boundary to the asymptotics of suitable boundary
correlation functions. Besides recovering the square-domain curve,
it enabled predictions for substantially more general domains.
The existence and the explicit form of the arctic boundary for
uniformly random ASMs were rigorously established by Aggarwal
\cite{Aggarwal20}, who justified the geometric
tangent method for the ice model on three-bundle
domains.

\medskip
\noindent\textit{Fluctuations at the boundary of the liquid region.}
A complementary direction concerns the finer asymptotic behavior of
random alternating sign matrices. Near the points where the arctic
curve meets the sides of the square, Gorin and Panova
\cite{GorinPanova15} obtained Gaussian asymptotics for suitable
row observables, and Gorin \cite{Gorin14} proved convergence of the
particle configuration in a fixed number of rows to the GUE-corners
process on the $N^{1/2}$ scale. Gorin and Liechty
\cite{GorinLiechty25} subsequently extended the GUE-corners result
to the symmetric six-vertex model with domain-wall boundary conditions
and positive weights satisfying $\Delta<1$, and identified a different
limiting process for $\Delta>1$. See also the survey of Gorin and
Nicoletti \cite{GorinNicoletti25} for the relations between the
six-vertex model and random matrix distributions.

Away from the tangency points, the predicted transverse fluctuation
scale of the arctic boundary is $N^{1/3}$ in lattice coordinates.
A breakthrough beyond the free-fermionic point was the work of
Ayyer, Chhita, and Johansson \cite{AyyerChhitaJohansson23}, who proved
GOE Tracy--Widom fluctuations for the maximum of the top height-level
path of a uniform ASM. Numerical studies by Lyberg, Korepin, and Viti
\cite{LybergKorepinViti23} and Pr{\"a}hofer and Spohn
\cite{PrahoferSpohn24} provided strong evidence for the GUE
Tracy--Widom law for one-point fluctuations away from the tangency
points, together with estimates of the nonuniversal scaling factors.

Recently, Colomo and Pronko \cite{ColomoPronkoEFP24,ColomoPronkoFrozen26}
conjectured a determinant formula for frozen-square probabilities
at the ice point and obtained GUE Tracy--Widom asymptotics from
this formula. Fischer and Reibnegger \cite{FischerReibnegger26}
proposed an antisymmetrizer approach to the determinant conjecture.
In a recent preprint, Li \cite{Li26} proved the conjectured identity. 
In another recent preprint, Liao
\cite{Liao26} obtained a Pfaffian formula for rectangular frozen-corner
probabilities and proved one-point GUE Tracy--Widom limits and
convergence to the Airy line ensemble near interior points of the
arctic arc, with the corresponding $N^{1/3}$ transverse and $N^{2/3}$
tangential scales.

\medskip
\noindent\textit{The variational approach to the full limit shape.}
A general surface-tension framework for the six-vertex model with
fixed boundary conditions was developed by Zinn-Justin \cite{ZinnJustin02} and Palamarchuk-Reshetikhin \cite{PalamarchukReshetikhin}.
In this approach the limiting height function is characterized by
minimizing the integral of the surface tension evaluated at its
local gradient, subject to the given boundary values. The surface
tension is related by Legendre duality to the free energy of the
periodic six-vertex model in external fields. The integrable structure
of the corresponding limit-shape equations was further studied by
Reshetikhin and Sridhar \cite{ReshetikhinSridhar17} and, for
inhomogeneous six-vertex models, by Keating, Reshetikhin, and Sridhar
\cite{KeatingReshetikhinSridhar22}.

On the probabilistic side, the general theory of random surfaces
was studied by Sheffield \cite{Sheffield05}. More recently,
Lammers and Tassy \cite{LammersTassy24} established a large-deviation
principle for Lipschitz random surfaces and strict convexity of the
surface tension in the interior of the slope domain for models
satisfying their monotonicity hypotheses. Their results, which apply
to uniform square ice, supply the variational characterization,
uniqueness, and concentration used in this paper. On the side of
integrable systems, the rigorous analysis of Bethe roots and the
periodic free energy by Duminil-Copin, Kozlowski, Krachun, Manolescu,
and Tikhonovskaia \cite{DCKKMT}, building on work of Kozlowski
\cite{Kozlowski18}, is of particular relevance to our analysis.

A related recent development in the analytic theory of limit shapes
is the work of Kenyon and Prause \cite{KenyonPrause22}, which uses
intrinsic coordinates to reduce two-dimensional gradient variational
problems to linear elliptic equations with variable conductivity.
Explicit constructions based on this framework were obtained for
dimer and five-vertex models \cite{KenyonPrause24}; see also the
work of de Gier, Kenyon, and Watson \cite{deGierKenyonWatson21}.
At the ice point the surface tension is described through nontrivial
integral equations arising from the Bethe ansatz, making an explicit
solution of the variational problem considerably more involved than
in the free-fermionic setting.

The law of large numbers for uniformly random ASMs was
announced in \cite{BO}. In the present paper we prove this result. 

\subsection{Plan of the proof}\label{sec:proof-plan}

We construct $c$ analytically and identify it with the entropy
maximizer by constructing explicit supporting planes for the square-ice
entropy. The two main ingredients of the proof are the global analysis
of the stationary equations defining $c$ and the rigorous analysis of
the periodic six-vertex model in external fields. A central role in
both parts is played by the resolvent of the integral operator $K_B$,
which provides a common parametrization of the slopes of the analytically
constructed surface and the supporting planes of the entropy.
The proof consists of four parts.

\medskip
\noindent\textit{Part~\ref{part:variational}: The variational framework.}
The results of Lammers--Tassy \cite{LammersTassy24}
(Theorem~\ref{ent:LTtheorem} and Corollary~\ref{ent:genericconc} below)
show that it suffices to identify the unique maximizer of
$\int_S e(\nabla f)$, where $e$ is the negative of the surface tension,
in order to obtain the exponential concentration in Theorem~\ref{thm:main}.
Proposition~\ref{ent:periodiccounts} relates $e$ to the exponential
growth rate of the number of periodic height functions with prescribed
slopes, as in the approach to tilings of Cohn--Kenyon--Propp
\cite{CKP}. This connection allows us to use the transfer matrix of
the periodic six-vertex model to obtain information about the
variational problem.

\medskip
\noindent\textit{Part~\ref{part:analytic}: The analytic construction.}
We express the determinant quotient $\mathcal P$ as an integral
involving the resolvent \eqref{an:moment-eq}. General endpoint
differentiation identities (Lemma~\ref{an:endpoint-system}), together
with the integrable structure of the kernel $k$
(Lemma~\ref{an:commutator}), yield, in the spirit of Tracy--Widom
\cite{TracyWidom}, the nonlinear ODE \eqref{eq:r-pvi} for the rescaled
endpoint resolvent $r$. The same endpoint differentiation identities give
the linear elliptic equation
\[
\operatorname{div}(\omega\nabla\mathcal P)=0,
\qquad
\omega(B)=\pi/Z(B)^2,\quad Z(B)=((I-K_B)^{-1}1)(B).
\]
The scalar equation belongs to a family studied by Dornic--Conte
\cite{DornicConte26}. These equations establish the equivalence
of the two analytic descriptions of the limit shape given in
Section~\ref{sec:result}.

The fact that the three coefficients of the affine function
$\Phi_{x,y}$ in \eqref{eq:phase-first} satisfy the same conductivity
equation relates our construction to the moving-plane approach of
Kenyon--Prause \cite{KenyonPrause22}. However, we obtain the
conductivity directly from the integral operator, without assuming
the differentiability of the surface tension. Its identification with
the conductivity defined by the Hessian of the surface tension in
\cite{KenyonPrause22} is formulated in
Conjecture~\ref{an:hessian-conjecture}.

The main difficulty in the analytic construction is to establish
that the stationary-value description indeed defines a function
on the entire liquid region. The stationary points are saddles,
so the elliptic equation alone does not provide their existence
or uniqueness. Moreover, the parameter domain $\mathcal D$ is
unbounded, and the complex gradient of $\Phi_{x,y}$ has singular
behavior near its two corners $(0,\pm\alpha)$.

To address this problem, we use the explicit solution $G$ of the
whole-line convolution equation $G-k*G=\ell$. Although we do not
have a similarly explicit expression for the finite-interval
resolvent, we obtain a comparison estimate which controls the
difference between the finite-interval and whole-line solutions
solely in terms of the values of the latter outside the interval
(Lemmas~\ref{geo:whole-line}--\ref{geo:comparison-lemma}).
The comparison estimate is sufficiently sharp to preserve the relevant
sign information even near the singular corners. This reduces the
analysis near the boundary of the parameter domain to estimates of an
explicit function. In particular, we obtain sign information about the
complex gradient
\[
w_{x,y}=\partial_B\Phi_{x,y}-i\partial_\theta\Phi_{x,y}
\]
to prove that all its zeros lie inside a rectangle along whose
boundary the winding number is one. On the other hand, the
elliptic equation and real analyticity imply that every zero of the
complex gradient has positive local degree
(cf.\ \cite{AlessandriniMagnanini92}).
Combining these global and local arguments, we establish existence,
uniqueness, and nondegeneracy of the stationary point for every
$(x,y)\in U$ (Theorem~\ref{geo:unique}).

The arctic curve arises naturally in this construction: it consists of the points at which the stationary equation $\partial_B\Phi_{x,y}(0,\theta)=0$
acquires a double root in $\theta$ (see \eqref{an:phase-initial}).
A local degree argument allows us to control the degeneration of the
liquid stationary point at this curve and to extend the stationary
parameters continuously into the frozen region
(Proposition~\ref{geo:frozen-edge}). This extension is essential for
the construction of the supporting field on both sides of the arctic
curve. 

\medskip
\noindent\textit{Part~\ref{part:torus}: The periodic six-vertex model
	and entropy supporting planes.}
We study the unit-weight six-vertex model on the torus in the
presence of external fields. The Bethe-ansatz description of the
periodic free energy goes back to the works of Lieb, Sutherland, C.N. Yang
and C.P. Yang \cite{LiebIce,Sutherland67,SutherlandYangYang67}.
Rigorous results on the distribution of Bethe roots and the
free energy at zero field were obtained in
\cite{Kozlowski18,DCKKMT}. At nonzero fields, the roots corresponding
to the Perron eigenvalue are complex. A major difficulty is to
justify both their condensation on a smooth contour in the
complex plane and the choice of Bethe quantum numbers describing
the Perron eigenvalue.

We separate the construction of the limiting root contour from
the analysis of the finite-volume Bethe equations. First, deforming the integration contour, we solve the
integral equation on a horizontal segment using the resolvent of
Part~\ref{part:analytic}, rather than on the initially unknown Bethe
contour. The actual root contour is then sought
as a level set of the imaginary part of the corresponding
counting function, as in the classical description of complex
Bethe roots
\cite{NohKim96,PalamarchukReshetikhin,KeatingReshetikhinSridhar22}.
The difficulty is to prove that this level set forms a smooth
arc carrying a positive root measure.

Our proof relies on a continuation argument from zero field.
Positivity of the real part of the analytically extended root
density permits the construction of the contour. In turn,
deformation of the integral equation onto this contour replaces
the complex-valued density on the horizontal segment by a
positive measure. The positivity properties of the kernel
then give a stronger lower bound on the real part of the density.
This allows us to establish the existence
of the contour throughout our range of fields
(Theorem~\ref{bet:contour-prop}).

The resulting contour provides a precise approximation to the
finite-volume Bethe roots. Its midpoint quantiles satisfy the
Bethe equations with a small error. To correct them to an exact
solution, we use coercivity of the Hermitian part of the Gaudin
matrix (Lemma~\ref{bet:gaudin}), which plays the role of convexity
in the real-root analysis
\cite{YangYang66,DorlasSamsonov09,Kozlowski18,DCKKMT}.
This yields a quantitative condensation result and a continuous
family of finite-volume solutions. To justify that the constructed
solutions yield actual transfer-matrix eigenvalues, we use a deformation
to generic inhomogeneities and twist parameters and the results of
Tarasov--Varchenko \cite{TarasovVarchenko95}
(Proposition~\ref{bet:eigen-proposition}). The zero-field Perron
solution provided by \cite[Thms.~4--5]{DCKKMT} then serves as the
starting point for the identification of the Perron eigenvalue
throughout our range of fields by continuation
(Proposition~\ref{bet:exactroots}).
In particular, our results establish the complex-contour condensation
and consecutive-quantum-number assertions of Conjectures C.1 and C.2
of Palamarchuk--Reshetikhin \cite[Appendix~C]{PalamarchukReshetikhin}
(cf.\ Conjectures 2.1 and 2.2 in \cite{KeatingReshetikhinSridhar22})
for square ice in the range of densities and fields needed for our
variational problem; see Remark~\ref{bet:PR-conjectures}.

The next step is to connect these thermodynamic results with
the analytic construction of Part~\ref{part:analytic}.
The limiting normalized pressure $E$, written in density and
field coordinates $(s,h)$, is the partial Legendre transform
of the surface tension $-e$ in the second slope,
\[
E(s,h)=\max_{0\leq t\leq1}\{e(s,t)+ht\}
\]
(Proposition~\ref{ent:duality-prop}; cf.\
\cite[\S6]{PalamarchukReshetikhin}).
The endpoint differentiation identities of
Part~\ref{part:analytic} allow us to compute its differential
in the form $dE=j\,ds+t\,dh$, with both $j$ and $t$ expressed
in terms of the resolvent (Proposition~\ref{ent:exactdifferential}).
Related thermodynamic variation
formulas appear in \cite{NohKim96,KeatingReshetikhinSridhar22}.

An elementary identity relating the kernels $k$ and $\ell$
(Lemma~\ref{bet:densityidentities}) identifies the coefficients of $x,y$
in $\Phi_{x,y}$ with the two slope functions of the periodic six-vertex
model. The pressure differential then allows us to construct an explicit
supporting plane for $e$ at these slopes (Theorem~\ref{ent:support-theorem}). In addition, the components of
the resulting supergradient are, up to signs and permutation,
weighted conjugates of the slope functions, with exactly the
same conductivity $\omega$ as in Part~\ref{part:analytic}
(Corollary~\ref{ent:conjugate}). These relations provide the
connection between the Bethe-ansatz analysis and the
variational problem.

\medskip
\noindent\textit{Part~\ref{part:calibration}: Identification of the
	limit shape.}
We first establish the admissibility of the analytically constructed
surface, including its values on the two midlines
(Proposition~\ref{cal:wall}). The reflection symmetries reduce the
variational problem to the lower-left quarter of the square.
We use the supporting planes constructed above to perform a
calibration argument, closely related to those in
\cite{KenyonPrause22,AstalaDusePrauseZhong26}.
The weighted conjugacy relations allow us to construct a
divergence-free field of supergradients of $e$ at $\nabla c$
by evaluating a second family of affine functions at the same
stationary parameters as those defining $c$. The continuous
extension of these parameters into the frozen region ensures
that the field is divergence-free also across the arctic
curve (Proposition~\ref{cal:calibration-prop}). Geometrically, this
corresponds to extending the field along rays tangent to the arctic curve,
as in \cite[Thm.~9.3]{AstalaDusePrauseZhong26}.
A variational comparison using signed truncations, which
avoids boundary integrability assumptions on the supporting
field, identifies $c$ with the entropy maximizer
(Theorem~\ref{cal:maximizer}).

\medskip

\textbf{AI use.} ChatGPT was used at all stages of this project.

\medskip

\textbf{Lean formalization.} A Lean formalization, available at \cite{BOLean}, provides a complete, unconditional formal proof of Theorem \ref{thm:main}. It follows the same detailed plan as the present paper, although, given the different nature of formal and conventional mathematical proofs, a one-to-one correspondence between the two proofs cannot be expected.

\medskip

\textbf{Acknowledgements.}
A. Bufetov was partially supported by the European Research Council (ERC), Grant Agreement No. 101041499.

\part{The variational framework}\label{part:variational}

\section{The variational principle and slope entropy}\label{ent:section}

\subsection{Discrete heights and admissible macroscopic profiles}

We use the ASM and corner-sum definitions from
Section~\ref{sec:result}.
For an alternating sign matrix $A=(a_{\alpha \beta})$ of size $N$ define its (deterministic) corner-sum function:
\begin{equation}\label{ent:corner}
 h_A(i,j):=\sum_{\alpha=1}^{i}\sum_{\beta=1}^{j}a_{\alpha \beta},
 \qquad 0\leq i,j\leq N.
\end{equation}
The following two lemmas describe a classical correspondence between the uniform measure
on alternating sign matrices and the uniform measure on integer-valued
height functions with prescribed increment constraints;
see \cite[\S2, \S4]{Propp01} and references therein. 

\begin{lemma}[Corner-sum characterization]\label{ent:bijection}
The map $A\mapsto h_A$ is a bijection from $\mathrm{ASM}_N$ to the
integer-valued functions $h$ on $\{0,\ldots,N\}^2$ satisfying
\begin{align}
 h(i,0)&=h(0,j)=0, &
 h(N,j)&=j, & h(i,N)&=i,\label{ent:discboundary}\\
 h(i+1,j)-h(i,j)&\in\{0,1\},&
 h(i,j+1)-h(i,j)&\in\{0,1\}.\label{ent:discincrements}
\end{align}
In particular, $h(i,j)=\min(i,j)$ on the boundary of the square.
The inverse map is given by the mixed difference
\begin{equation}\label{ent:mixed}
 a_{ij}=h(i,j)-h(i-1,j)-h(i,j-1)+h(i-1,j-1).
\end{equation}
\end{lemma}

The conventional six-vertex height function is obtained from
the corner-sum height by the transformation
\begin{equation}\label{ent:iceheight}
	\eta(i,j)=2h(i,j)-i-j.
\end{equation}
Throughout the paper we work in the corner-sum convention.

\begin{lemma}[The six local configurations]\label{ent:icepatterns}
The values of a corner-sum height on
the four vertices of an elementary square admit exactly six patterns.
If
\[
 h(i-1,j-1)=0,\quad h(i,j-1)=a,\quad
 h(i-1,j)=b,\quad h(i,j)=c,
\]
these patterns are
\begin{equation}\label{ent:sixpatterns}
 (a,b,c)\in\{(0,0,0),(0,0,1),(1,0,1),
                  (0,1,1),(1,1,1),(1,1,2)\}.
\end{equation}
The mixed difference $c-a-b$ is $+1$ for $(0,0,1)$,
$-1$ for $(1,1,1)$, and zero for the other four patterns, which provides a bijection from Lemma \ref{ent:bijection} explicitly.
\end{lemma}

\begin{definition}[Admissible macroscopic profiles]
\label{ent:admissible}
Recall the notation $S=[0,1]^2$ and $D=(0,1)^2$. For a continuous boundary
trace $g:\partial S\to\mathbb R$, let $\mathcal A_g$ consist of
all continuous functions $f:S\to\mathbb R$ with
$f|_{\partial S}=g$ and the coordinate increment bounds
\begin{align}
 0\leq f(x',y)-f(x,y)&\leq x'-x &&(0\leq x\leq x'\leq1),\nonumber\\
 0\leq f(x,y')-f(x,y)&\leq y'-y &&(0\leq y\leq y'\leq1).
 \label{ent:continc}
\end{align}
For the domain-wall boundary values set
\begin{equation}\label{ent:contboundary}
 b(x,y):=\min(x,y)\quad ((x,y)\in\partial S),
 \qquad \mathcal A:=\mathcal A_b.
\end{equation}
The set $\mathcal A$ is equipped with the uniform norm $\|f\|_\infty=\sup_{z\in S}|f(z)|$.
\end{definition}

The next lemma records elementary properties of $\mathcal A$.

\begin{lemma}[Interpolation, compactness, and slope constraints]
\label{ent:compact}
For every alternating sign matrix, its scaled corner sum (defined as in Section \ref{sec:result}) belongs to $\mathcal A$. The set $\mathcal A$ is
nonempty and compact in the uniform topology.  Moreover, for
$f\in\mathcal A$ the gradient exists almost everywhere and
\begin{equation}\label{ent:gradbox}
 \nabla f(x,y)\in[0,1]^2\qquad\text{for almost every }(x,y)\in S.
\end{equation}
Conversely, the boundary condition \eqref{ent:contboundary} and
the almost-everywhere constraint \eqref{ent:gradbox} for a Lipschitz
function imply \eqref{ent:continc}.  Every $f\in\mathcal A$ satisfies
\begin{equation}\label{ent:heightbounds}
 \max\{0,x+y-1\}\leq f(x,y)\leq\min\{x,y\}.
\end{equation}
\end{lemma}

\subsection{The Lammers--Tassy variational principle}

\begin{definition}[Slope entropy and entropy functional]
\label{ent:entropydef}
For $q=(s,t)\in[0,1]^2$, let $\mathcal M_q$ be the set of
translation-invariant probability measures on integer height functions
on $\mathbb Z^2$ modulo additive constants, satisfying
\eqref{ent:discincrements} and having mean increments $s$ and $t$
in the two coordinate directions, respectively.
The \emph{slope entropy} is
\[
 e(q):=\sup_{\mu\in\mathcal M_q}\lim_{L\to\infty}
 \frac{1}{L^2}\operatorname{Ent}_{\mu}
 \bigl((h(i,j)-h(0,0))_{0\leq i,j<L}\bigr),
\]
where $\operatorname{Ent}_{\mu}$ denotes Shannon entropy.  The limit
is the specific entropy of $\mu$; see \cite[Thm.~4.1]{LammersTassy24}.
Equivalently, $e(q)$ is the negative of the surface tension of the
unit-weight six-vertex model in corner-sum coordinates
\cite[\S2.3]{LammersTassy24}.

For $f\in\mathcal A$, define the \emph{entropy functional} by
\[
 \mathcal E(f):=\int_S e(\nabla f(x,y))\,dx\,dy.
\]
\end{definition}

The following results of \cite{LammersTassy24} are our starting point. 

\begin{theorem}[Lammers--Tassy]
\label{ent:LTtheorem}
The following assertions hold for uniform alternating sign matrices.
\begin{enumerate}
\item The slope entropy $e$ is finite, continuous and concave on
$[0,1]^2$, and strictly concave on $(0,1)^2$.
\item The entropy functional $\mathcal E$ has a unique maximizer
$f_\star$ on $\mathcal A$.
\item The random profiles $c_N$ satisfy a large-deviation principle
in the uniform topology on $C(S)$, with speed $N^2$ and good rate function
\begin{equation}\label{ent:rate}
 I(f)=\begin{cases}
 \mathcal E(f_\star)-\mathcal E(f),& f\in\mathcal A,\\
 +\infty,& f\notin\mathcal A.
 \end{cases}
\end{equation}
\item The partition function satisfies
\begin{equation}\label{ent:pressureDW}
 \lim_{N\to\infty}\frac{1}{N^2}\log|\mathrm{ASM}_N|
 =\mathcal E(f_\star)=\max_{f\in\mathcal A}\mathcal E(f).
\end{equation}
\end{enumerate}
\end{theorem}

\begin{proof}
This is the specialization of \cite[Thms.~4.10, 4.13 and~13.16,
Cor.~4.11]{LammersTassy24} to the six-vertex model with all six
weights equal to one; see in particular \cite[\S13.4]{LammersTassy24}.
Note that the domain-wall boundary profile $b$ is non-taut in the sense of
\cite[Def.~4.6]{LammersTassy24}. Indeed, for example, the function
$f_0(x,y)=xy$ belongs to $\mathcal A$ and satisfies
$\nabla f_0(x,y)=(y,x)\in(0,1)^2$ for every $(x,y)\in D$. The monotonicity condition
\[
c_+c_-\geq\max\{a_+a_-,b_+b_-\}
\]
of \cite[Thm.~13.16]{LammersTassy24} is also satisfied in our case.

\end{proof}

\begin{corollary}[Concentration about the entropy maximizer]
\label{ent:genericconc}
For every $\varepsilon>0$ there exist $a_\varepsilon>0$ and
$N_\varepsilon$ such that
\begin{equation}\label{ent:genericconcbound}
 \mathbb P\bigl(\|c_N-f_\star\|_\infty\geq\varepsilon\bigr)
 \leq e^{-a_\varepsilon N^2},\qquad N\geq N_\varepsilon.
\end{equation}
\end{corollary}

\begin{corollary}[Affine boundary data and frozen slopes]
\label{ent:affinepressure}\label{ent:boundaryEntropy}
Let $q=(s,t)\in(0,1)^2$ and $\Lambda_L=\{0,\ldots,L\}^2$.
Let $b_L$ be integer-valued boundary data on the four sides of
$\Lambda_L$, admitting a filling with increments in $\{0,1\}$, and assume
\[
 \sup_{(i,j)\in\partial\Lambda_L}
 \left|L^{-1}b_L(i,j)-s\frac{i}{L}-t\frac{j}{L}\right|\longrightarrow0.
\]
If $Z_L(b_L)$ denotes the number of such fillings, then
\begin{equation}\label{ent:affinecount}
 \lim_{L\to\infty}\frac1{L^2}\log Z_L(b_L)=e(s,t).
\end{equation}
Moreover,
\begin{equation}\label{ent:edgezero}
 e(q)=0,\qquad q\in\partial[0,1]^2.
\end{equation}
\end{corollary}

\begin{proof}
Let $f_q(x,y)=sx+ty$ and $g_q=f_q|_{\partial S}$. Since the slope
$q$ is interior and the rescaled boundary data converge uniformly to
$g_q$, the variational principle \cite[Thm.~4.10]{LammersTassy24} gives
\[
 \lim_{L\to\infty}\frac{1}{L^2}\log Z_L(b_L)
 =\max_{f\in\mathcal A_{g_q}}\int_S e(\nabla f(x,y))\,dx\,dy.
\]
To evaluate this maximum, note that the boundary values determine the
average gradient of every $f\in\mathcal A_{g_q}$. Indeed, by the
Lipschitz property of $f$ and the fundamental theorem of calculus,
\begin{align*}
 \int_S \partial_x f(x,y)\,dx\,dy
 &=\int_0^1\bigl(f(1,y)-f(0,y)\bigr)\,dy=s,\\
 \int_S \partial_y f(x,y)\,dx\,dy
 &=\int_0^1\bigl(f(x,1)-f(x,0)\bigr)\,dx=t.
\end{align*}
Since $e$ is concave by Theorem~\ref{ent:LTtheorem} and $S$ has area one,
Jensen's inequality yields
\[
 \int_S e(\nabla f(x,y))\,dx\,dy
 \leq e\left(\int_S\nabla f(x,y)\,dx\,dy\right)=e(q).
\]
The affine function $f_q$ itself belongs to $\mathcal A_{g_q}$ and has
constant gradient $q$, so it attains this bound. This proves
\eqref{ent:affinecount}.

For \eqref{ent:edgezero}, suppose, for example, that $s=0$ or $s=1$.
Under any $\mu\in\mathcal M_q$, the horizontal increments take values
in $\{0,1\}$ and have mean $s$. Thus, by translation invariance, almost
surely every horizontal increment equals $s$. Consequently, the height
function on an $L\times L$ block, modulo an additive constant, is
completely determined by the $L-1$ vertical increments along one column.
Its Shannon entropy is therefore at most $(L-1)\log 2$, and the specific
entropy in Definition~\ref{ent:entropydef} is zero. The cases $t=0$ and
$t=1$ are analogous.
This is the freezing property of the six-vertex model (cf.~\cite[Lem.~13.4]{LammersTassy24}).
\end{proof}

Thus, to prove Theorem~\ref{intro:thm} it suffices to identify the
entropy maximizer $f_\star$ with the surface defined in
Section~\ref{intro:section}.

\subsection{Counting periodic height functions}\label{ent:periodic-subsection}

For positive integers $n,k$, let $R_{n,k}=\{0,\ldots,n\}\times\{0,\ldots,k\}$.
For integers $0\leq m\leq n$ and $0\leq d\leq k$, we denote by
$\mathcal T_{n,k}(m,d)$ the set of integer-valued height functions on
$R_{n,k}$ with $h(0,0)=0$, satisfying the increment constraints
\eqref{ent:discincrements} and the winding conditions
\begin{equation}\label{ent:windings}
 h(n,j)=h(0,j)+m,\qquad h(i,k)=h(i,0)+d,
\end{equation}
for all $0\leq j\leq k$ and $0\leq i\leq n$.
These conditions allow the height function to be extended to $\mathbb Z^2$
with periodic increments of periods $n$ and $k$ in the two coordinate
directions, respectively. The integers $m,d$ are the total height increments
around the two coordinate directions of the torus, so the mean slope is
$q=(m/n,d/k)$.

A \emph{class of periodic height functions with fixed boundary values} $T$
is the set of all height functions in $\mathcal T_{n,k}(m,d)$ with a given
boundary trace on $\partial R_{n,k}$. If $T$ is nonempty, its mean slope
$q_T$ is determined by this trace: for any $h\in T$,
\[
 q_T:=\left(\frac{h(n,0)-h(0,0)}{n},
             \frac{h(0,k)-h(0,0)}{k}\right)
     =\left(\frac{m}{n},\frac{d}{k}\right).
\]
In particular, $q_T$ is independent of the choice of $h\in T$.

The following estimates relate the number of periodic height functions to
the slope entropy of Definition~\ref{ent:entropydef}. For related arguments
for domino tilings, see \cite[Thm.~4.1]{CKP}; for the six-vertex
surface tension and periodic free energy, see
\cite[\S6]{PalamarchukReshetikhin}.

\begin{proposition}[Counting periodic height functions]\label{ent:periodiccounts}
\begin{enumerate}
\item Every nonempty class $T$ of periodic height functions with fixed boundary
values on $R_{n,k}$ satisfies
\begin{equation}\label{ent:tilingbound}
 |T|\leq \exp\{nk\,e(q_T)\}.
\end{equation}
Consequently, for $0\leq m\leq n$ and $0\leq d\leq k$,
\begin{equation}\label{ent:toruscountbound}
 |\mathcal T_{n,k}(m,d)|\leq
 2^{n+k}\exp\{nk\,e(m/n,d/k)\}.
\end{equation}
\item For every rational slope $q=(s,t)\in(0,1)^2$, there are
nonempty classes $T_M$ of periodic height functions with fixed boundary
values on $R_{M,M}$ and mean slope $q$ such that
\[
 M^{-2}\log|T_M|\longrightarrow e(q)
\]
as $M\to\infty$ through multiples of the denominators of $s,t$.
\end{enumerate}
\end{proposition}

\begin{proof}
For (1), fix a nonempty class $T$ and first suppose that its mean slope
$q_T=(m/n,d/k)$ lies in $(0,1)^2$. Let $M$ be a common multiple of $n,k$,
and tile $R_{M,M}$ by rectangles of size $n\times k$.
On the rectangle with lower left corner $(an,bk)$, choose any
$h_{a,b}\in T$ and define the height there by
\[
 H(an+i,bk+j)=am+bd+h_{a,b}(i,j),\qquad (i,j)\in R_{n,k}.
\]
Because all functions in $T$ have the same boundary values, the winding
conditions \eqref{ent:windings} ensure that these definitions agree on
shared sides of the rectangles. Hence the choices on the rectangles can
be made independently, giving $|T|^{M^2/(nk)}$ distinct admissible height
functions on $R_{M,M}$ with a common boundary trace, say $b_M$.
Since $n,k$ and the boundary trace of $T$ are fixed, $b_M$ differs from
the affine function $(i,j)\mapsto (m/n)i+(d/k)j$ by a uniformly bounded
amount, independently of $M$: the height shifts $am+bd$ agree exactly
with the affine function at the lower left corners of the rectangles.
Thus Corollary~\ref{ent:affinepressure} applies to $b_M$ and gives
\[
 \frac{1}{nk}\log|T|\leq
 \lim_{M\to\infty}\frac{1}{M^2}\log Z_M(b_M)=e(q_T).
\]
If $q_T\in\partial[0,1]^2$, then all increments in at least one coordinate
direction are forced to be identically $0$ or identically $1$ by
\eqref{ent:windings}. The boundary trace then determines the entire height
function, so $|T|=1$, and \eqref{ent:tilingbound} follows from
\eqref{ent:edgezero}.

Finally, for fixed $m,d$, the increments along the bottom and left sides
of $R_{n,k}$ determine the entire boundary trace by \eqref{ent:windings}
and the normalization $h(0,0)=0$. There are at most $2^{n+k}$ choices of
these increments. Summing \eqref{ent:tilingbound} over the corresponding
nonempty classes, all of which have the same mean slope $(m/n,d/k)$,
yields \eqref{ent:toruscountbound}.

For (2), let $M$ be a common multiple of the denominators of $s,t$, and
consider the height function
\[
 h_M(i,j)=\lfloor si+tj\rfloor,\qquad (i,j)\in R_{M,M}.
\]
It satisfies the increment constraints \eqref{ent:discincrements} and,
since $Ms$ and $Mt$ are integers, the winding conditions
\eqref{ent:windings} with $(m,d)=(Ms,Mt)$. Let $b_M$ be its boundary trace
and let $T_M$ be the class in $\mathcal T_{M,M}(Ms,Mt)$ with this trace.
The class is nonempty because it contains $h_M$. Moreover, every admissible
filling of $b_M$ satisfies the winding conditions and belongs to $T_M$,
so $|T_M|=Z_M(b_M)$. The boundary values differ from $si+tj$ by less than
one, and the desired limit follows from Corollary~\ref{ent:affinepressure}.
\end{proof}

\subsection{Entropy symmetries and supergradients}

The symmetries of the square-ice entropy follow directly from the
height representation (cf.~\cite[\S4]{Propp01} and
\cite[\S6]{PalamarchukReshetikhin}).

\begin{proposition}[Symmetries of the entropy]\label{ent:esym}
For all $(s,t)\in[0,1]^2$,
\begin{equation}\label{ent:entropysym}
 e(s,t)=e(t,s)=e(s,1-t)=e(1-s,t).
\end{equation}
\end{proposition}

\begin{proof}
The transformations $h(i,j)\mapsto h(j,i)$ and
$h(i,j)\mapsto j-h(-i,j)$ preserve the increment restrictions
\eqref{ent:discincrements}. 
\end{proof}

\begin{definition}[Supergradients of the slope entropy]
\label{ent:supergradient}
For $q\in[0,1]^2$, a vector $\boldsymbol j\in\mathbb R^2$
is a \emph{supergradient} of $e$ at $q$ if
\begin{equation}\label{ent:supportdefinition}
 e(q')\leq e(q)+\boldsymbol j\cdot(q'-q),
 \qquad\text{for every }q'\in[0,1]^2.
\end{equation}
The affine function on the right is called a \textit{supporting plane}.
The set of all such vectors will be referred to as the \textit{superdifferential} $\partial^+e(q)$.
Equivalently, $-\boldsymbol j$ is a subgradient of the convex
function $-e$; see \cite[\S23]{Rockafellar}.
\end{definition}

When $e$ is differentiable at an interior slope $q$, concavity
guarantees that $\nabla e(q)$ is a supergradient. 

\part{The analytic construction}\label{part:analytic}

In this part we construct the candidate limit shape of Section~\ref{intro:section} and study its properties. Section~\ref{an:section} gives endpoint differentiation
rules for the resolvent; Section~\ref{an:differential} uses them to
derive the scalar and linear differential equations and identify the two
analytic descriptions. Section~\ref{geo:section} proves that the
stationary point exists uniquely and extends continuously to the arctic arc.
The function in \eqref{eq:phase-first} defines a family of affine planes in $(x,y)$,
whose three coefficients satisfy the same conductivity equation. Thus the
construction has the form of the conductivity-harmonic moving planes of
Kenyon--Prause~\cite[\S3, Thms.~3.1--3.2]{KenyonPrause22}. The identification
of the resulting candidate limit shape with the variational solution is the subject of subsequent 
Parts~\ref{part:torus} and~\ref{part:calibration}.

\section{The Fredholm resolvent and endpoint differentiation}\label{an:section}

In this section we establish the basic properties of the Fredholm
resolvent associated with the kernel in \eqref{eq:fredholm-kernel}.
We first express the determinant quotient $\mathcal P$ in terms of the
resolvent and establish its analytic dependence on the parameters,
including at $B=0$. We then derive general endpoint differentiation
identities. These identities will be used both to obtain the differential
equations of Section~\ref{an:differential} and to compute the derivatives
of thermodynamic quantities in Sections~\ref{bet:section}
and~\ref{ent:planes}.

\subsection{The resolvent and the determinant quotient}

\begin{definition}[Resolvent]\label{an:definitions}
For a finite interval $I=[a,b]$, $a<b$, let $K_I$ be the integral
operator with kernel $k(t-s)$ from \eqref{eq:fredholm-kernel}. We regard
$K_I$ as acting on either $L^2(I)$ or $C(I)$ and write
\[
 D_I=(\mathrm{Id}-K_I)^{-1},\qquad
 R_I=D_I-\mathrm{Id}=D_IK_I,\qquad h_I=D_I\one.
\]
The inverse exists on both spaces by the lemma below, and the two
inverses agree on continuous functions. Here $\one$ is the constant
function one, and $R_I(t,s)$ denotes the continuous integral kernel of
$R_I$. In particular, for $f\in C(I)$,
\[
 (D_If)(t)=f(t)+\int_I R_I(t,s)f(s)\,ds.
\]
For $I_B=[-B,B]$ we use the subscript $B$ instead of $I_B$.
We use the bilinear pairing
$\langle f,g\rangle_I=\int_I f(t)g(t)\,dt$, without complex conjugation.
\end{definition}

\begin{lemma}[Resolvent bounds and the determinant quotient]\label{an:invertibility}
The operator $K_I$ is trace class on $L^2(I)$ and
\begin{equation}\label{an:operator-bounds}
 \|K_I\|_{L^2(I)\to L^2(I)},\quad
 \|K_I\|_{C(I)\to C(I)}\leq\frac13.
\end{equation}
Thus $D_I=\sum_{n\geq0}K_I^n$ on both spaces. The resolvent kernel
is continuous, symmetric and strictly positive, and
\begin{equation}\label{an:height-determinant-bounds}
 1\leq h_I(t)\leq\frac32\quad(t\in I),\qquad
 \det(\mathrm{Id}-K_I)>0.
\end{equation}
The quotient in \eqref{eq:P-fredholm} is well defined, and
\begin{equation}\label{an:moment-eq}
 \mathcal P(B,v)=\int_{-B}^B h_B(t)\ell(t+iv)\,dt
 =\langle\one,D_B\ell(\cdot+iv)\rangle_{I_B},
 \qquad B>0,\quad |v|<\pi.
\end{equation}
\end{lemma}

\begin{proof}
The kernel is even and positive on the real line. With
$\kappa=\sqrt3/(2\pi)$, the substitution $u=\tanh(t/2)$ gives
\[
 \int_{\mathbb R}k(t)\,dt
 =2\kappa\int_{-1}^1\frac{du}{3+u^2}=\frac13.
\]
The row and column integral bounds imply \eqref{an:operator-bounds}
by the Schur test (\cite[Thm.~5.2]{HalmosSunder}) and the uniform norm
estimate, respectively. Since $K_I$ preserves nonnegativity, the
Neumann series gives $1\leq h_I\leq 3/2$.
The kernels of its terms satisfy
$0\leq k_I^{(n)}(t,s)\leq k(0)3^{-(n-1)}$ for $n\geq1$,
so their uniformly convergent sum is a continuous symmetric kernel;
it is strictly positive because its first term is $k(t-s)$.

The smooth kernel defines a trace class operator, see, e.g., \cite[\S2, criterion~2]{Bornemann}.
The eigenvalues of the self-adjoint $K_I$ lie in $[-1/3,1/3]$ and are
absolutely summable, so their determinant product is positive.
The rank-one perturbation $Q_{B,v}$ in \eqref{eq:rank-one} is also trace
class. By the definition of $Q_{B,v}$, we have
\[
 D_BQ_{B,v}f=h_B\langle\ell(\cdot+iv),f\rangle_{I_B}.
\]
By multiplicativity and the rank-one determinant identity
(\cite[Ch.~3]{Simon}), we have
\[
 \frac{\det(\mathrm{Id}-K_B+Q_{B,v})}{\det(\mathrm{Id}-K_B)}
 =\det(\mathrm{Id}+D_BQ_{B,v})
 =1+\langle\ell(\cdot+iv),h_B\rangle_{I_B}.
\]
The symmetry of $D_B$ in the bilinear pairing gives the second expression
in \eqref{an:moment-eq}.

For the symmetric interval $I_B$, the operator $K_B$ commutes with
reflection $t\mapsto-t$ and complex conjugation, since its kernel is even
and real on the real line. The same holds for $D_B$ by the Neumann
series; in particular, $h_B$ is real and even.
\end{proof}

It is interesting to note that the kernel also occurs in the theory of determinantal point processes:
in the notation of Borodin--Olshanski~\cite[Prop.~6.1]{BorodinOlshanski05} (see also \cite{BorodinOlshanski98},\cite{BorodinOlshanski98III}),
it is a rescaled tail kernel of the gamma-kernel process,
\[
 k(t-s)=3K^{\mathrm{tail}}(3t,3s\mid 5/12,1/12).
\]
The reasons for such a coincidence are currently unclear for us. 

\subsection{Analytic dependence}

To study the dependence of the resolvent on the interval length, it is useful to
rescale $I_B$ to the fixed interval $[-1,1]$. This allows us to establish
analytic dependence on the parameters also at $B=0$, where $D_B$ itself
has not been defined.

\begin{lemma}[Analytic dependence of the resolvent]\label{an:regularity}
Let $f$ be holomorphic in a neighborhood of the segment
$\{B_0 x+iv_0:-1\leq x\leq1\}$, where $B_0\geq0$ is real and
$v_0\in\mathbb C$. For real $B>0$ and $v\in\mathbb C$ sufficiently close
to $B_0$ and $v_0$, respectively, define the function
\begin{equation}\label{an:fixed-interval}
 U_f(B,v,x)=[D_Bf(\cdot+iv)](Bx),\qquad -1\leq x\leq1.
\end{equation}
Then the map
\[
 (B,v)\longmapsto U_f(B,v,\cdot)\in X,
 \qquad X=C([-1,1];\mathbb C),
\]
admits a holomorphic extension to a complex neighborhood of $(B_0,v_0)$,
where $X$ is equipped with the uniform norm. In particular, its local
Taylor series in $(B,v)$ converges uniformly in $x\in[-1,1]$.
Moreover, $U_f$ admits a jointly holomorphic, scalar-valued extension in
the three complex variables $(B,v,x)$ to a neighborhood of
$\{(B_0,v_0)\}\times[-1,1]$. In the case $B_0=0$, the extension satisfies
$U_f(0,v,x)=f(iv)$.

Similarly, the function $(B,x,y)\mapsto R_B(Bx,By)$, initially defined for
real $B>0$ and $x,y\in[-1,1]$, admits a jointly holomorphic extension to
a complex neighborhood of $\{B_0\}\times[-1,1]^2$ for every real $B_0\geq0$,
with value $k(0)$ at $B=0$.

In particular, $\mathcal P(B,v)$ admits a jointly holomorphic extension
near every $(B_0,v_0)$ with $B_0\geq0$ and $v_0\in\mathcal S_\pi:=
\{v\in\mathbb C:|\operatorname{Re}v|<\pi\}$, is even in $v$ and real
for real $B,v$, and satisfies
\begin{equation}\label{an:initial}
 \mathcal P(0,v)=0,\qquad \partial_B\mathcal P(0,v)=2\ell(iv).
\end{equation}
\end{lemma}

\begin{proof}
For real $B>0$, rescaling the integral equation for $D_Bf(\cdot+iv)$ to
$[-1,1]$ gives
\[
 (\mathrm{Id}-\mathcal K_B)U_f(B,v,\cdot)=f(B\,\cdot+iv),
 \qquad
 (\mathcal K_Bu)(x)=B\int_{-1}^1 k(B(x-y))u(y)\,dy.
\]
The integration interval is now independent of $B$, and both the
operator and the right-hand side are well defined for complex parameters
near $(B_0,v_0)$. In more detail, the map $B\mapsto\mathcal K_B$ is
holomorphic in the operator norm on $X$, while the map
$(B,v)\mapsto f(B\,\cdot+iv)$ is jointly holomorphic in the uniform norm
on $X$. Indeed, $k$ is holomorphic in a neighborhood of the real segment $[-2B_0,2B_0]$,
and $f$ is holomorphic in a neighborhood of the segment
$\{B_0 x+iv_0:-1\leq x\leq1\}$. Compactness of
$[-1,1]$ ensures that the corresponding Taylor expansions of the kernel
and the source converge uniformly for sufficiently small complex
variations of the parameters.

The operator $\mathrm{Id}-\mathcal K_{B_0}$ is invertible for $B_0>0$ by
Lemma~\ref{an:invertibility}, since the rescaling is an isometry for the
uniform norm. At $B_0=0$ we have $\mathcal K_0=0$. Hence a local Neumann
expansion around $B_0$ shows that $(\mathrm{Id}-\mathcal K_B)^{-1}$ exists
and is holomorphic in the operator norm for complex $B$ near $B_0$
(\cite[Ch.~VII, \S1.1]{Kato}). The formula
\[
 U_f(B,v,\cdot)=(\mathrm{Id}-\mathcal K_B)^{-1}f(B\,\cdot+iv)
\]
thus defines the desired $X$-valued holomorphic extension. It agrees with
\eqref{an:fixed-interval} for real $B>0$ and gives $U_f(0,v,x)=f(iv)$
when $B_0=0$.

To extend the spatial variable as well, use the integral equation
\[
 U_f(B,v,x)=f(Bx+iv)+B\int_{-1}^1 k(B(x-y))U_f(B,v,y)\,dy.
\]
The right-hand side is well defined and jointly holomorphic in $(B,v,x)$
for $(B,v)$ sufficiently close to $(B_0,v_0)$ and complex $x$ sufficiently
close to $[-1,1]$; the integration variable $y$ remains real. The equation
therefore gives the asserted scalar-valued extension. For the resolvent
kernel, the identity $R_B(t,s)=[D_B k(\cdot-s)](t)$ gives, after rescaling,
\[
 R_B(B\,\cdot,By)=(\mathrm{Id}-\mathcal K_B)^{-1}k(B(\,\cdot-y)).
\]
The same argument applies to this source, now depending holomorphically
on $(B,y)$, and gives joint holomorphy in $(B,x,y)$. At $B=0$ the source
is the constant $k(0)$ and the inverse is the identity.

Finally, the integral representation \eqref{an:moment-eq} becomes
\[
 \mathcal P(B,v)=B\int_{-1}^1 U_{\one}(B,0,x)\ell(Bx+iv)\,dx.
\]
Since $\ell$ is holomorphic for $|\operatorname{Im}t|<\pi$, this formula
is jointly holomorphic in the claimed neighborhoods: at real $B_0$,
$\operatorname{Im}(B_0x+iv_0)=\operatorname{Re}v_0$ for real $x$.
Together with $U_{\one}(0,0,x)=1$, it gives \eqref{an:initial}.
For real $B>0$, evenness in $v$ follows by changing $t$ to $-t$ in
\eqref{an:moment-eq} and using the evenness of $h_B$ and $\ell$.
Since $\ell(\overline z)=\overline{\ell(z)}$ and $h_B$ is real, the same
representation gives $\mathcal P(B,-v)=\overline{\mathcal P(B,v)}$ for
real $v$. Thus $\mathcal P$ is real for real $B,v$. By holomorphic continuation,
evenness in $v$ also holds for the extensions, and the extension across
$B=0$ remains real for real $B,v$.
\end{proof}

In particular, although $D_B$ itself has been defined only for $B>0$,
the rescaled functions and the associated scalar quantities in the lemma
extend real analytically to a neighborhood of $B=0$ (for admissible
real parameters), including small negative values of $B$.

\subsection{Endpoint differentiation}

The following formulas are standard endpoint identities of the
integrable-operator method; see Tracy--Widom~\cite[\S II.B,
Eqs.~(2.9)--(2.10) and (2.15)--(2.18)]{TracyWidom}.
When varying an endpoint with the spatial argument fixed, we use the
integral-equation extensions
\[
 u_I(t)=f(t)+\int_a^b k(t-s)u_I(s)\,ds,\qquad u_I|_I=D_If,
\]
\[
 R_I(t,s)=k(t-s)+\int_a^b k(t-r)R_I(r,s)\,dr,\qquad s\in I.
\]
These formulas define the functions also for real $t$ in a neighborhood
of $I$ (within the domain of $f$ in the case of $u_I$). This is needed
when $t$ is an endpoint of the original interval: as the interval varies,
the fixed spatial point may lie outside the perturbed interval. In this
way we distinguish differentiation at a fixed spatial point from the
total derivative of an endpoint value.

\begin{lemma}[Endpoint differentiation]\label{an:endpoint-proposition}
For continuous sources $f,g$ defined in a neighborhood of $I=[a,b]$, with the spatial
argument $t\in I$ and the sources held fixed, one has
\begin{equation}\label{an:endpoint}
 \partial_b u_I(t)=R_I(t,b)u_I(b),\qquad
 \partial_a u_I(t)=-R_I(t,a)u_I(a),
\end{equation}
and
\begin{equation}\label{an:pair}
 \begin{aligned}
 \partial_b\langle f,D_Ig\rangle_I&=(D_If)(b)(D_Ig)(b),\\
 \partial_a\langle f,D_Ig\rangle_I&=-(D_If)(a)(D_Ig)(a).
 \end{aligned}
\end{equation}
\end{lemma}

\begin{proof}
We differentiate the iterated-integral Neumann series. For $n\geq1$,
its $n$th term is
\[
 (K_I^nf)(t)=\int_{I^n} k(t-t_1)k(t_1-t_2)\cdots
 k(t_{n-1}-t_n)f(t_n)\,dt_1\cdots dt_n,
\]
where the same formula defines the term for real $t$ outside $I$.
Differentiating in $b$ gives $n$ boundary contributions. The contribution
from setting the $j$th integration variable equal to $b$ is
\[
 k_I^{(j)}(t,b)(K_I^{n-j}f)(b),\qquad 1\leq j\leq n,
\]
where $K_I^0=\mathrm{Id}$ and the iterated kernel is defined by the same
integral formula also for $t$ outside $I$. By the bounds in the proof of
Lemma~\ref{an:invertibility}, which hold for arbitrary real $t$ by the
whole-line bound on the integral of $k$, the absolute value of this
contribution is at most
\[
 k(0)3^{-(j-1)}3^{-(n-j)}\|f\|_\infty
 =k(0)3^{-(n-1)}\|f\|_\infty.
\]
Here the uniform norm of $f$ is taken over a fixed compact neighborhood
of the original interval containing all sufficiently small perturbations
of it. The Neumann series itself is locally uniformly convergent, and
$\sum_{n\geq1}n3^{-(n-1)}<\infty$ ensures locally uniform convergence of
the differentiated series. The same argument applies to differentiation
in $a$. Thus termwise differentiation is justified.
Differentiating the integral equation in $b$ gives
$(\mathrm{Id}-K_I)\partial_b u_I=k(\cdot-b)u_I(b)$ on $I$;
applying $D_I$ gives the first formula, which extends off $I$ by the
integral equation. The $a$-derivative has the opposite sign.
By Leibniz' rule and the symmetry of the resolvent,
\[
 \partial_b\langle f,D_Ig\rangle_I
 =(D_Ig)(b)\left[f(b)+\int_a^b R_I(b,t)f(t)\,dt\right]
 =(D_Ig)(b)(D_If)(b).
\]
The left-endpoint calculation is analogous.
\end{proof}

For later use, define the two positive endpoint quantities
\begin{equation}\label{an:rho-resolvent}
 \rho(B)=2R_B(B,-B),\qquad Z(B)=h_B(B).
\end{equation}
By Lemma~\ref{an:regularity}, both functions admit holomorphic
extensions to a complex neighborhood of $B=0$, which are
real-valued for real $B$. At $B=0$ we have
$\rho(0)=2k(0)=1/(\pi\sqrt3)$ and $Z(0)=1$.

Proposition~\ref{an:ode} below will identify $\rho$ with the
coefficient specified in \eqref{eq:rho-pvi}.

\begin{lemma}[Differentiation with respect to the interval length and shift]\label{an:endpoint-system}
Let $B>0$ and $v\in\mathbb R$, and let $f,g$ be holomorphic in a
neighborhood of the shifted interval $I_B+iv$. Write $f_v(t)=f(t+iv)$,
$g_v(t)=g(t+iv)$, and denote the endpoint values by
\[
 u_f^\pm=u_f^\pm(B,v):=(D_B f_v)(\pm B),\qquad
 u_g^\pm=u_g^\pm(B,v):=(D_B g_v)(\pm B).
\]
Their total differentials with respect to $(B,v)$, accounting for both
the variation of the interval and the motion of the evaluation point,
satisfy
\begin{equation}\label{an:general-evolution}
 \begin{aligned}
 du_f^+&=\rho u_f^-\,dB+(D_B f'_v)(B)(dB+i\,dv),\\
 du_f^-&=\rho u_f^+\,dB+(D_B f'_v)(-B)(-dB+i\,dv),
 \end{aligned}
\end{equation}
where $f'_v(t)=f'(t+iv)$. In particular,
\begin{equation}\label{an:complex-evolution}
 (\partial_B+i\partial_v)u_f^+=\rho u_f^-,\qquad
 (\partial_B-i\partial_v)u_f^-=\rho u_f^+.
\end{equation}
The shifted pairing satisfies
\begin{equation}\label{an:shifted-pairing}
 d\langle f_v,D_Bg_v\rangle_{I_B}
 =u_f^+u_g^+(dB+i\,dv)+u_f^-u_g^-(dB-i\,dv).
\end{equation}
By Lemma~\ref{an:regularity}, these identities also hold for the local
holomorphic extensions near every $(B_0,v_0)$ with real $B_0\geq0$ and
$v_0\in\mathbb C$, whenever the sources are holomorphic in a neighborhood
of $I_{B_0}+iv_0$ (of the point $iv_0$ if $B_0=0$).
In particular, $Z'=\rho Z$ for $B\geq0$.
\end{lemma}

\begin{proof}
To apply the differentiation formulas at a fixed spatial point \eqref{an:endpoint},
we first translate the interval so that the evaluation point does not
move. Since the kernel depends only on the difference of its arguments, we have
\[
 u_f^+=(D_{[-2B,0]}f(\cdot+B+iv))(0),\qquad
 u_f^-=(D_{[0,2B]}f(\cdot-B+iv))(0).
\]
Using \eqref{an:endpoint}, we obtain
\[
 2R_{[-2B,0]}(0,-2B)u_f^-\,dB
 =2R_B(B,-B)u_f^-\,dB=\rho u_f^-\,dB.
\]
The remaining contribution comes from differentiating the source
$f(\cdot+B+iv)$. By linearity of the resolvent operator and translation
back to $I_B$, it is $(D_B f'_v)(B)(dB+i\,dv)$. This proves the first
formula in \eqref{an:general-evolution}. The second formula in \eqref{an:general-evolution} is proved analogously. 

Taking the indicated linear combinations of the $B$- and $v$-derivatives
cancels the terms involving $f'_v$ and gives \eqref{an:complex-evolution}.
For $f=\one$, the derivative of the source vanishes and
$u_{\one}^+=u_{\one}^-=Z$ by reflection symmetry, so $Z'=\rho Z$.

For the pairing, at fixed $v$ both endpoints move with $B$.
Equation \eqref{an:pair} therefore gives
\[
 \partial_B\langle f_v,D_Bg_v\rangle_{I_B}
 =u_f^+u_g^++u_f^-u_g^-.
\]
To compute the $v$-derivative, introduce a real translation parameter
$\delta$. Translation invariance gives
\[
 \langle f_v(\cdot+\delta),D_Bg_v(\cdot+\delta)\rangle_{I_B}
 =\langle f_v,D_{[-B+\delta,B+\delta]}g_v\rangle_{[-B+\delta,B+\delta]}.
\]
By bilinearity of the pairing and linearity of $D_B$, differentiation
in $v$ gives
\[
 \partial_v\langle f_v,D_Bg_v\rangle_{I_B}
 =i\langle f'_v,D_Bg_v\rangle_{I_B}
  +i\langle f_v,D_Bg'_v\rangle_{I_B},
\]
where $g'_v(t)=g'(t+iv)$. This is $i$ times the derivative of the
left-hand side of the translation identity with respect to $\delta$ at
$\delta=0$. On the right-hand side, both endpoints move at unit speed
with $\delta$.
Applying \eqref{an:pair} thus yields
\[
 \partial_v\langle f_v,D_Bg_v\rangle_{I_B}
 =i(u_f^+u_g^+-u_f^-u_g^-).
\]
Combining the two derivatives gives \eqref{an:shifted-pairing}.

Finally, Lemma~\ref{an:regularity} gives local holomorphic extensions of
the endpoint values (including those for $f'_v$) and of $\rho,Z$
near each admissible $(B_0,v_0)$ with $B_0\geq0$. The pairing has the
corresponding extension by the formula
\[
 \langle f_v,D_Bg_v\rangle_{I_B}
 =B\int_{-1}^1 f(Bx+iv)U_g(B,v,x)\,dx.
\]
For real $B>0$ the same differentiation argument applies also to complex
$v$ for which the sources are holomorphic in a neighborhood of $I_B+iv$;
the $v$-derivative is then the complex derivative. By analyticity the
identities hold for the local holomorphic extensions, including those
at $B_0=0$.
\end{proof}

Two useful consequences for the determinant quotient follow by taking $f=\one$ and
$g=\ell$. With $u^\pm=(D_B\ell(\cdot+iv))(\pm B)$, we have
\begin{equation}\label{an:moment-derivative}
 \mathcal P_B=Z(u^++u^-),\qquad \mathcal P_v=iZ(u^+-u^-),
 \qquad \mathcal P_B-i\mathcal P_v=2Zu^+.
\end{equation}
For $B>0$ and real $v$ with $|v|<\pi$, the reflection and conjugation
symmetries of $D_B$, together with $\ell(-z)=\ell(z)$ and
$\ell(\overline z)=\overline{\ell(z)}$, give $u^-=\overline{u^+}$. Thus
\[
 \mathcal P_B=2Z\operatorname{Re}u^+,\qquad
 \mathcal P_v=-2Z\operatorname{Im}u^+.
\]
Together with \eqref{an:complex-evolution} and the identity $Z'=\rho Z$,
formulas \eqref{an:moment-derivative} yield the linear elliptic equation
for $\mathcal P$ in Section~\ref{an:differential}. They will also be used
in the analysis of the complex gradient in Section~\ref{geo:section}.
The general identities of Lemma~\ref{an:endpoint-system} will be applied
to the thermodynamic quantities in Sections~\ref{bet:section}
and~\ref{ent:planes}.

\section{Differential equations for the resolvent and \texorpdfstring{$\mathcal P$}{P}}\label{an:differential}

In this section we establish the equivalence of two descriptions of the candidate surface formulated in Section~\ref{sec:second-description}.
The calculation uses the integrable-kernel method of
Its, Izergin, Korepin and Slavnov~\cite{IIKS} and the endpoint method of
Tracy--Widom~\cite[\S\S II.A--B, II.E]{TracyWidom}; see also
\cite[Thm.~6.5 and \S7]{BorodinDeift02} for the connection between
integrable Fredholm determinants and Painlev\'e equations. 

\subsection{The nonlinear ordinary differential equation}

The particular form of the kernel \(k\) allows us to express its resolvent through the images of two exponential functions under \(D_B\). We therefore introduce the corresponding endpoint values.

Set $\kappa=\sqrt3/(2\pi)$, and for $j=1,2$ let
$p_j^\pm(B)=(D_Be^{j\,\cdot})(\pm B)$. These functions are positive by
the Neumann series and analytic by Lemma~\ref{an:regularity}, with
$p_j^\pm(0)=1$. Applying \eqref{an:general-evolution} to the
exponential functions gives
\begin{equation}\label{an:p-system}
 (p_j^+)'=jp_j^++\rho p_j^-,\qquad
 (p_j^-)'=-jp_j^-+\rho p_j^+.
\end{equation}

\begin{lemma}[Integrable resolvent kernel]\label{an:commutator}
For $u_{j,I}=D_Ie^{j\,\cdot}$, $j=1,2$, one has
\begin{equation}\label{an:commutator-kernel}
 (e^{3t}-e^{3s})R_I(t,s)
 =\kappa\bigl(u_{2,I}(t)u_{1,I}(s)-u_{1,I}(t)u_{2,I}(s)\bigr).
\end{equation}
In particular, the function $r(B)=\rho(B)\sinh(3B)$ satisfies
\begin{equation}\label{an:r-pq}
 r=\kappa(p_2^+p_1^--p_1^+p_2^-).
\end{equation}
\end{lemma}

\begin{proof}
Let $M$ be multiplication by $e^{3t}$, and write
$[M,K_I]=MK_I-K_IM$. The explicit kernel gives
\[
 (e^{3t}-e^{3s})k(t-s)=\kappa(e^{2t+s}-e^{t+2s}),
\]
so the commutator has rank two. More explicitly, for $f\in C(I)$,
\[
 [M,K_I]f=\kappa\bigl(e^{2\,\cdot}\langle e^{\cdot},f\rangle_I
                -e^{\cdot}\langle e^{2\,\cdot},f\rangle_I\bigr).
\]
Since $D_I=(\mathrm{Id}-K_I)^{-1}=\mathrm{Id}+R_I$, we have
\[
 [M,R_I]=[M,D_I]=D_I[M,K_I]D_I.
\]
By the bilinear symmetry of $D_I$, the right-hand side acts as
\[
 D_I[M,K_I]D_If=\kappa\bigl(
 u_{2,I}\langle u_{1,I},f\rangle_I
 -u_{1,I}\langle u_{2,I},f\rangle_I\bigr).
\]
Comparing its kernel with the kernel $(e^{3t}-e^{3s})R_I(t,s)$ of
$[M,R_I]$ gives \eqref{an:commutator-kernel}, as in
\cite[Eq.~(2.7) and \S II.E]{TracyWidom}; see also
\cite[Eqs.~(18)--(33)]{Nishigaki98} for a related hyperbolic kernel.
For $I=I_B$, evaluate at $t=B,s=-B$. By \eqref{an:rho-resolvent},
the left-hand side is
\[
 2\sinh(3B)R_B(B,-B)=\rho(B)\sinh(3B)=r(B),
\]
which gives \eqref{an:r-pq}.
\end{proof}

\begin{proposition}[The nonlinear ordinary differential equation]\label{an:ode}
The function $r=\rho\sinh(3B)$ is the unique real-analytic solution on
$B\geq0$ of
\begin{equation}\label{an:scalar}
 r''=r-2r^3+2r\coth(3B)\sqrt{(r')^2+r^4-r^2},\qquad B>0,
\end{equation}
with $r(0)=0$, $r'(0)=\sqrt3/\pi$, and the nonnegative square root.
Its radicand is strictly positive on the entire half-line.
\end{proposition}

\begin{proof}
The definition gives the analytic solution candidate and the initial
values, since $\rho(0)=1/(\pi\sqrt3)$. In order to obtain a closed
equation for $r$, introduce the positive products
\[
 A_+=\kappa e^{-3B}p_1^+p_2^+,\qquad
 A_-=\kappa e^{3B}p_1^-p_2^-.
\]
The exponential factors are chosen to cancel the terms $\pm j p_j^\pm$
in \eqref{an:p-system} when differentiating $p_1^\pm p_2^\pm$.
For example,
\[
 A_+'=\kappa e^{-3B}\bigl((p_1^+)'p_2^++p_1^+(p_2^+)'
             -3p_1^+p_2^+\bigr)
 =\kappa\rho e^{-3B}(p_1^-p_2^++p_1^+p_2^-).
\]
Differentiating \eqref{an:r-pq} and these products with
\eqref{an:p-system} gives
\begin{align*}
 r'&=\kappa(p_2^+p_1^-+p_1^+p_2^-),\\
 r''&=r+2\rho(e^{3B}A_++e^{-3B}A_-),\\
 A_+'&=\rho r'e^{-3B},\qquad A_-'=\rho r'e^{3B}.
\end{align*}
In particular, $(A_--A_+)'=2rr'$, since $r=\rho\sinh(3B)$.
At zero both products equal $\kappa$; hence $A_--A_+=r^2$.
Also $4A_+A_-=(r')^2-r^2$ by the definitions and the formulas for
$r,r'$. Consequently,
\[
 A_++A_-=\sqrt{(r')^2+r^4-r^2}>0.
\]
Substitute the identity
$e^{3B}A_++e^{-3B}A_-=\cosh(3B)(A_++A_-)-\sinh(3B)r^2$
in the formula for $r''$ to obtain \eqref{an:scalar} with the
required branch. The resolvent construction is valid for every $B>0$,
so this also proves global existence.

For uniqueness at the singular initial point, let $\widetilde r$ be
another real-analytic solution with the same initial values.
Both radicands are strictly positive near zero. If the Taylor series
first differ in degree $m\geq2$, write
$r-\widetilde r=cB^m+O(B^{m+1})$, $c\ne0$. The difference of the
radicands and of their square roots is $O(B^{m-1})$. Because
$r,\widetilde r=O(B)$ and $\coth(3B)=O(B^{-1})$, the right-hand sides
of \eqref{an:scalar} differ by $O(B^{m-1})$, whereas the left-hand sides
differ by $m(m-1)cB^{m-2}+O(B^{m-1})$, a contradiction.
Thus the solutions agree near zero and hence on the connected half-line
by real analyticity.
\end{proof}

\begin{remark}[Relation to the Painlev\'e equation of Dornic--Conte]
Our kernel can be written as
$k(t)=\kappa\sinh(t/2)/\sinh(3t/2)$.
It is the hyperbolic kernel of \cite[Eq.~(2.38)]{DornicConte26} with
$\nu=3/2$ and $\theta=1/3$, normalized to mass $1/3$ rather than one.
The off-diagonal resolvent variable $\sigma$ in \cite[Eq.~(2.52)]{DornicConte26} is $r/2$
for $T=B$. In particular, squaring \eqref{an:scalar} gives exactly
\cite[Eq.~(2.56)]{DornicConte26}:
\[
 (r''-r+2r^3)^2=4r^2\coth^2(3B)((r')^2+r^4-r^2).
\]
\end{remark}

\subsection{The linear elliptic equation and the two descriptions}

\begin{proposition}[The elliptic equation for $\mathcal P$]\label{an:pde}
For $B\geq0$ and $|v|<\pi$,
\begin{equation}\label{an:moment-pde}
 \mathcal P_{BB}+\mathcal P_{vv}=2\rho\mathcal P_B,
 \qquad \mathcal P(0,v)=0,\qquad \mathcal P_B(0,v)=2\ell(iv).
\end{equation}
Equivalently, $\operatorname{div}(\omega\nabla\mathcal P)=0$ in
$(B,v)$ coordinates, where
\begin{equation}\label{an:conductivity}
 \omega(B)=\frac{\pi}{Z(B)^2},\qquad \omega'=-2\rho\omega.
\end{equation}
\end{proposition}

\begin{proof}
Apply $\partial_B+i\partial_v$ to the last identity in
\eqref{an:moment-derivative}. Using \eqref{an:complex-evolution} and
$Z'=\rho Z$ gives
\[
 \mathcal P_{BB}+\mathcal P_{vv}
 =2(\partial_B+i\partial_v)(Zu^+)
 =2\rho Z(u^++u^-)=2\rho\mathcal P_B.
\]
The initial data and extension to zero follow from Lemma~\ref{an:regularity}.
The conductivity form follows by differentiating $\omega$.
The multiplicative constant in $\omega$ is immaterial for the elliptic
equation; the factor $\pi$ is chosen to agree with the normalization
of the conjugate differentials in Section~\ref{ent:planes},
see \eqref{ent:conjugate-eq}.
\end{proof}

The positive conductivity $\omega$ is common to all translates of
$\mathcal P$ in $v$, hence to the three coefficients of the function in
\eqref{eq:phase-first}. Since $Z(0)=1$ and $Z'=\rho Z$, it can also be
written entirely in terms of the scalar equation of
Proposition~\ref{an:ode}:
\[
 \omega(B)=\pi\exp\!\left(-2\int_0^B\rho(u)\,du\right).
\]
This is the conductivity-harmonic structure of
\cite[\S3, Thms.~3.1--3.2]{KenyonPrause22}. Its weighted conjugate
differentials will be used in Section~\ref{ent:planes} below.

\begin{proposition}[Equivalence of the analytic descriptions]\label{an:vector-proposition}
For $B\geq0$ and $|\theta|<\alpha$, set
\[
 a=\frac{2\pi}{3}\mathcal P(B,\theta-2\alpha),\quad
 b=\frac{2\pi}{3}\mathcal P(B,\theta+2\alpha),\quad
 d=\frac{2\pi}{3}\mathcal P(B,\theta).
\]
Then the vector
\begin{equation}\label{an:vector}
 \mathbf F=(a+b+d,\ \tfrac{\sqrt3}{2}(a+b+2d),\ \tfrac12(b-a))
\end{equation}
is the unique real-analytic solution of \eqref{eq:F-pde}--\eqref{eq:F-data}
on the entire half-strip. For $X,Y$ as in \eqref{eq:XY-coordinates},
\begin{equation}\label{an:vector-phase}
 \Phi_{x,y}=\frac{3}{2\pi}(F_0-XF_1-YF_2)=\frac{3}{2\pi}\Psi_{x,y}.
\end{equation}
Thus the stationary equations and the resulting heights in both descriptions
coincide. In particular, $\Phi_{x,y}$ (affinely extended to all real $x,y$)
satisfies
\begin{gather}
 \Phi_{BB}+\Phi_{\theta\theta}=2\rho\Phi_B,\label{an:phase-pde}\\
 \Phi(0,\theta)=0,\qquad
 \Phi_B(0,\theta)=\frac{3}{2\pi}
 \frac{1-X\cos(\theta/2)-Y\sin(\theta/2)}{\cos(3\theta/2)}.
 \label{an:phase-initial}
\end{gather}
\end{proposition}

\begin{proof}
The three shifted functions satisfy the same equation by
Proposition~\ref{an:pde}, and vanish at $B=0$. To check the initial normal
derivatives, put $c_\theta=\cos(\theta/2)$, $s_\theta=\sin(\theta/2)$,
$C_\theta=\cos(3\theta/2)$. The kernel identity
$(4\pi/3)\ell(iv)\cos(3v/2)=2\cos(v/2)/\sqrt3-1$ from
\eqref{eq:ell-def}, together with \eqref{an:initial}, yields
\[
 (a_B,b_B,d_B)(0,\theta)=\frac{1}{C_\theta}
 \left(1-\frac{c_\theta}{\sqrt3}-s_\theta,
       1-\frac{c_\theta}{\sqrt3}+s_\theta,
       \frac{2c_\theta}{\sqrt3}-1\right).
\]
Substitution in \eqref{an:vector} gives the data \eqref{eq:F-data}.
Local analytic uniqueness is the Cauchy--Kowalevski theorem in normal
form $\mathbf F_{BB}=2\rho\mathbf F_B-\mathbf F_{\theta\theta}$
(\cite[\S4.6.3]{Evans}); equality near the initial line extends to the
connected strip by analyticity. Existence on the whole strip is already
provided by the integral representation.
Finally, the definitions of $X,Y$ give
$F_0-XF_1-YF_2=xa+yb+(x+y-1)d$, proving \eqref{an:vector-phase}.
The last two identities follow from \eqref{eq:F-pde}--\eqref{eq:F-data}.
\end{proof}

The conductivity in the general framework of Kenyon--Prause is the
square root of the Hessian determinant of the surface tension
\cite[\S3, Eqs.~(11)--(14)]{KenyonPrause22}. The dressed-charge
relations of Noh--Kim~\cite[Eqs.~(7), (59), (65), (68)]{NohKim96}
suggest the same identification (in the corner-sum normalization
of Definition~\ref{ent:entropydef}). The following statement is correct and has important geometric consequences. However, it lies beyond the scope of this paper, so we formulate it as a conjecture. 

\begin{conjecture}[The Hessian of the surface tension]\label{an:hessian-conjecture}
For $(B,\theta)\in\mathcal D$, let
\[
 q(B,\theta)=\bigl(\mathcal P(B,\theta-2\alpha)+\mathcal P(B,\theta),\,
                 \mathcal P(B,\theta+2\alpha)+\mathcal P(B,\theta)\bigr).
\]
Writing $A=D_{(B,\theta)}q$, the map $q$ is a local real-analytic
diffeomorphism into $(0,1/2)^2$ with $\det A>0$. The surface tension
$-e$ is real analytic near each $q(B,\theta)$, with positive definite
Hessian $\mathsf H=\operatorname{Hess}(-e)(q(B,\theta))$ given by
\[
 \mathsf H=\omega(B)\det(A)(AA^{\mathsf T})^{-1},
 \qquad\text{hence}\qquad
 \sqrt{\det\mathsf H}=\omega(B)=\frac{\pi}{Z(B)^2}.
\]
\end{conjecture}

The supporting-plane and conjugacy identities established below in
Theorem~\ref{ent:support-theorem} and Corollary~\ref{ent:conjugate}
are also consistent with this identification. 

\section{The stationary point}\label{geo:section}

We now establish existence, uniqueness, and nondegeneracy of the stationary
point appearing in the two equivalent analytic descriptions of
Section~\ref{sec:result}. The proof combines two ingredients. First,
the endpoint representation of the derivatives of $\Phi_{x,y}$ from
Section~\ref{an:section} allows us to control its gradient near the boundary
of the parameter domain by comparison with an explicit solution of a
convolution equation on the real line. These estimates imply that the
complex gradient has winding number one along a contour enclosing all
its zeros. Second, the elliptic equation of Section~\ref{an:differential},
together with real analyticity, implies that every zero of the complex
gradient has strictly positive local degree. Together these facts give
a unique nondegenerate stationary point. Finally, we study the behavior
of the stationary parameters at the arctic arc and extend them continuously
to the frozen region.

\subsection{The complex gradient and the whole-line resolvent}

Although the stationary-value description in Section~\ref{sec:result}
is formulated for $z\in U$, the formula \eqref{eq:phase-first} for
$\Phi_z=\Phi_{x,y}$ is affine in $(x,y)$ and makes sense on the entire
open lower-left quarter $(0,1/2)^2$. We use this extension below to
study the stationary parameters at the arctic arc and in the frozen
region. Set $\zeta=B+i\theta$ and define the complex gradient
\begin{equation}\label{geo:field}
 w_z(\zeta)=\Phi_{z,B}(B,\theta)-i\Phi_{z,\theta}(B,\theta)
           =2\partial_\zeta\Phi_z(B,\theta),
 \qquad \partial_\zeta=\tfrac12(\partial_B-i\partial_\theta).
\end{equation}
Its zeros are precisely the stationary points of $\Phi_z$. The function
$w_z$ is real analytic, though generally not holomorphic. The choice of
the minus sign in its definition is convenient: as we will see in the
proof of Theorem~\ref{geo:unique}, the first nonzero homogeneous Taylor
term of $w_z$ at a zero is holomorphic, and hence the local degree is
positive.

By the endpoint differentiation formula \eqref{an:moment-derivative},
the complex gradient can be expressed in terms of the resolvent applied
to the linear combination of shifted kernels corresponding to
\eqref{eq:phase-first}. This motivates the following notation: for
$|\theta|<\alpha$ and $B>0$, set
\begin{equation}\label{geo:source}
 \begin{aligned}
 f_{z,\theta}(t)={}&x\ell(t+i(\theta-2\alpha))
      +y\ell(t+i(\theta+2\alpha))+(x+y-1)\ell(t+i\theta),\\
 E_z(B,\theta)={}&(D_B f_{z,\theta})(B),
 \end{aligned}
\end{equation}
where $D_B=(\mathrm{Id}-K_B)^{-1}$ is the resolvent of
Definition~\ref{an:definitions}. In the last expression we restrict the
source $f_{z,\theta}$ to $I_B$ and evaluate the result at the right endpoint.

\begin{lemma}[The complex gradient of $\Phi_z$]\label{geo:boundary-data}
The complex gradient extends real analytically across $B=0$ and satisfies
\begin{equation}\label{geo:wall}
 w_z(i\theta)=\frac{3}{2\pi}
 \frac{1-X\cos(\theta/2)-Y\sin(\theta/2)}{\cos(3\theta/2)}.
\end{equation}
In particular, this value is positive for $z\in U$ and $|\theta|<\alpha$.
For $B\geq0$ and $|\theta|<\alpha$, with derivatives at $B=0$
understood through the local real-analytic extension, one has
\begin{equation}\label{geo:beltrami}
 \partial_{\bar\zeta}w_z=\rho(B)\operatorname{Re}w_z,
 \qquad \partial_{\bar\zeta}=\tfrac12(\partial_B+i\partial_\theta).
\end{equation}
Finally, for $B>0$,
\begin{equation}\label{geo:endpoint}
 w_z(B+i\theta)=2Z(B)E_z(B,\theta),\qquad Z(B)>0.
\end{equation}
\end{lemma}

\begin{proof}
By Lemma~\ref{an:regularity}, each of the three shifted functions
$\mathcal P$ in \eqref{eq:phase-first} extends jointly real analytically
to a neighborhood of $(0,\theta_0)$ for every $|\theta_0|<\alpha$.
The same is true for $\Phi_z$ and its derivatives, with joint analytic
dependence on $(x,y)$ as well. 

By Proposition~\ref{an:vector-proposition}, $\Phi_z(0,\theta)=0$,
so $\Phi_{z,\theta}(0,\theta)=0$. Thus $w_z(i\theta)$ is real and equals
$\Phi_{z,B}(0,\theta)$, given by \eqref{an:phase-initial}. This proves
\eqref{geo:wall}. If $z\in U$, then $X^2+Y^2<1$ by
\eqref{eq:delta-circle}. By Cauchy--Schwarz,
\[
 X\cos(\theta/2)+Y\sin(\theta/2)\leq\sqrt{X^2+Y^2}<1.
\]
The denominator $\cos(3\theta/2)$ is positive for $|\theta|<\alpha=\pi/3$,
so $w_z(i\theta)>0$.

The first-order equation follows from
\[
 \partial_{\bar\zeta}w_z
 =\tfrac12(\Phi_{z,BB}+\Phi_{z,\theta\theta})
 =\rho(B)\Phi_{z,B}=\rho(B)\operatorname{Re}w_z,
\]
where we used \eqref{an:phase-pde}. By real analyticity of the functions
and of $\rho$ at zero, the equation also holds in the local extensions
across $B=0$. Finally, applying \eqref{an:moment-derivative} to the
three shifted functions in $\Phi_z$ and using linearity of $D_B$ gives
\eqref{geo:endpoint}.
\end{proof}

The two identities \eqref{geo:beltrami} and \eqref{geo:endpoint} play
complementary roles. The first determines the local structure of zeros
of $w_z$, while the second reduces the estimates near the boundary of
$\mathcal D$ to estimates of the endpoint value of a resolvent. Although
we do not have a simple explicit formula for this resolvent on $I_B$,
the corresponding convolution equation on the entire real line can be
solved explicitly. Below we write $k*G(t):=\int_{\mathbb R}k(t-s)G(s)\,ds$.

\begin{lemma}[Whole-line convolution identity]\label{geo:whole-line}
The function
\begin{equation}\label{geo:G}
 G(t)=\frac{3}{8\pi(1+\sqrt2\cosh(3t/4))}
\end{equation}
satisfies $G-k*G=\ell$ on $\mathbb R$, and
$\int_{\mathbb R}\ell(t)\,dt=1/6$. The convolution identity also holds
with $G$ and $\ell$ replaced by their translates by $iv$ for real
$|v|<\pi$ (the kernel $k$ is not shifted).
\end{lemma}

\begin{proof}
We solve the convolution equation by the Fourier transform, with
convention $\widehat f(\xi)=\int_{\mathbb R}e^{-i\xi t}f(t)\,dt$.
The equation determines the candidate transform uniquely:
\[
 \widehat G(\xi)=\frac{\widehat\ell(\xi)}{1-\widehat k(\xi)},
\]
where the denominator is nonzero since
$|\widehat k(\xi)|\leq\|k\|_{L^1(\mathbb R)}=1/3$.
To compute this quotient, we use the hyperbolic Fourier integral
\cite[(3.983.1)]{GR}:
\[
 p_{a,\beta}(t)=\frac{a\sin\beta}{2\pi(\cosh(at)+\cos\beta)},\qquad
 \widehat p_{a,\beta}(\xi)=\frac{\sinh(\beta\xi/a)}{\sinh(\pi\xi/a)},
 \quad a>0,\quad 0<\beta<\pi.
\]
From \eqref{eq:fredholm-kernel} and \eqref{eq:ell-def}, we have
$k=p_{1,\pi/3}$ and $\ell=p_{1/2,\pi/2}-2p_{1/2,\pi/6}$.
Putting $u=\pi\xi/3$ gives
\[
 \widehat k(\xi)=\frac{\sinh u}{\sinh3u},\qquad
 \widehat\ell(\xi)=\frac{\sinh3u-2\sinh u}{\sinh6u}.
\]
In particular, $\widehat\ell(0)=1/6$. The identities
\[
 \sinh3u-2\sinh u=\frac{\sinh u\cosh3u}{\cosh u},\qquad
 \sinh3u-\sinh u=2\sinh u\cosh2u
\]
yield
\[
 \frac{\widehat\ell(\xi)}{1-\widehat k(\xi)}
 =\frac{1}{4\cosh u\cosh2u}
 =\frac{\sinh u}{\sinh4u}.
\]
The last expression is exactly the transform of
$p_{3/4,\pi/4}$, which gives \eqref{geo:G}. Since $G$, $k$, and $\ell$
are integrable and continuous, the convolution theorem and uniqueness
of the Fourier transform give $G-k*G=\ell$ pointwise.

For the translated identity, fix real $t$ and consider the function
\[
 H_t(a)=G(t+a)-\ell(t+a)-\int_{\mathbb R}k(t-s)G(s+a)\,ds.
\]
For real $a$, translation invariance of the convolution gives $H_t(a)=0$.
Both $G$ and $\ell$ are holomorphic for $|\operatorname{Im}t|<\pi$ and
decay exponentially on compact substrips. In particular, the integral
in $H_t(a)$ is locally uniformly convergent in $|\operatorname{Im}a|<\pi$
and holomorphic there, by domination on compact subsets. Hence $H_t(iv)=0$ for every real $|v|<\pi$.
\end{proof}

The advantage of the whole-line equation is that its solution can be
compared with the finite-interval solution without estimating the source
inside the interval. Indeed, the error is controlled by the values of the
whole-line solution outside $I_B$. We state the comparison for arbitrary
real-linear functionals, since below we will need to estimate not only
the real part but also two combinations of the real and imaginary parts.

\begin{lemma}[Comparison with the whole-line solution]\label{geo:comparison-lemma}
Let $B>0$, let $u:\mathbb R\to\mathbb C$ be bounded and continuous,
$f=u-k*u$, and let $L:\mathbb C\to\mathbb R$ be real linear. If
$M=\sup_{|t|\geq B}|L(u(t))|$, then
\begin{equation}\label{geo:comparison}
 |L((D_Bf)(t)-u(t))|\leq M/3,\qquad t\in I_B,
\end{equation}
where the source $f$ is restricted to $I_B$ in $D_Bf$.
\end{lemma}

\begin{proof}
Write the part of the convolution outside $I_B$ as
\[
 e(t)=\int_{\mathbb R\setminus I_B}k(t-s)u(s)\,ds.
\]
Restricting $f=u-k*u$ to $I_B$ gives
$f=(\mathrm{Id}-K_B)u-e$ there. Applying $D_B$ yields
$D_Bf-u=-D_Be$ on $I_B$. As the kernel $k$ is real and nonnegative,
\[
 |L(e(t))|\leq M\int_{\mathbb R\setminus I_B}k(t-s)\,ds
 =M(\tfrac13-K_B\one(t)),\qquad t\in I_B,
\]
where we used $\int_{\mathbb R}k(t)\,dt=1/3$.
Since $K_B$ has real-valued kernel, the real-linear functional $L$ (applied
pointwise) commutes with $K_B$, and hence with $D_B$ by the Neumann
series. The same series shows that $D_B$ preserves nonnegativity.
Rather than bounding the norm of $D_B$ directly, we retain the
$t$-dependence of the missing kernel mass $\tfrac13-K_B\one(t)$,
which yields a sharper bound. Using $h_B=D_B\one$ and
$D_BK_B\one=h_B-\one$, we obtain
\[
 \begin{aligned}
 |L(D_Be)|&\leq D_B|L(e)|\\
 &\leq M D_B(\tfrac13\one-K_B\one)\\
 &=M(\tfrac13 h_B-(h_B-\one))\\
 &=M(\one-\tfrac23 h_B)\leq M/3,
 \end{aligned}
\]
pointwise on $I_B$, where the last inequality uses $h_B\geq1$ from
Lemma~\ref{an:invertibility}. This proves \eqref{geo:comparison}.
\end{proof}

For the source in \eqref{geo:source}, Lemma~\ref{geo:whole-line} gives
the bounded whole-line solution
\begin{equation}\label{geo:W}
 \begin{aligned}
 W_{z,\theta}(t)={}&xG(t+i(\theta-2\alpha))
 +yG(t+i(\theta+2\alpha))+(x+y-1)G(t+i\theta),\\
 W_{z,\theta}-k*W_{z,\theta}={}&f_{z,\theta}.
 \end{aligned}
\end{equation}
In particular, the comparison lemma evaluated at $t=B$ gives
\begin{equation}\label{geo:endpoint-comparison}
 \bigl|L(E_z(B,\theta)-W_{z,\theta}(B))\bigr|
 \leq\frac13\sup_{|t|\geq B}|L(W_{z,\theta}(t))|.
\end{equation}
We will use this estimate with $L=\operatorname{Re}$ and with
$L=\operatorname{Re}\pm\operatorname{Im}$.

The function $G$ is even and satisfies
$G(\overline t)=\overline{G(t)}$ (where defined), so
\[
 W_{z,\theta}(-t)=\overline{W_{z,\theta}(t)},\qquad
 W_{(y,x),-\theta}(t)=\overline{W_{(x,y),\theta}(t)}
 \quad(t\in\mathbb R).
\]
The evenness of $\mathcal P(B,v)$ in $v$ also gives
$\Phi_{y,x}(B,-\theta)=\Phi_{x,y}(B,\theta)$, and therefore
\begin{equation}\label{geo:reflection}
 w_{(y,x)}(B-i\theta)=\overline{w_{(x,y)}(B+i\theta)}.
\end{equation}
All the boundary estimates below follow from three elementary properties
of $G$: its decay at infinity, its real part at particular shifts, and
its simple pole at $i\pi$.

\subsection{Boundary estimates for the complex gradient}

For a fixed $z\in U$, we already know from \eqref{geo:wall} that
$\operatorname{Re}w_z>0$ on $B=0$. We will show that
$\operatorname{Re}w_z<0$ for large $B$ and near the angular sides
$\theta=\pm\alpha$ away from $B=0$. These opposite signs cannot hold
uniformly near the two corners $(0,\pm\alpha)$, where separate estimates
involving the imaginary part are needed. Together the estimates will
allow us to compute the winding number on a rectangle enclosing all
zeros of $w_z$ (see Figure~\ref{fig:stationary-contour}).

The two lemmas below apply to every fixed $z\in(0,1/2)^2$; the liquid
region assumption is needed for the positive sign on $B=0$.
Throughout their proofs we use the fact that every real-linear functional
has the same sign on $E_z$ and on $w_z$, by \eqref{geo:endpoint} and
$Z(B)>0$.

\begin{lemma}[Signs for large $B$ and near the angular sides]\label{geo:outer-signs}
For all sufficiently large $B$, $\operatorname{Re}w_z(B+i\theta)<0$
uniformly for $|\theta|<\alpha$. The same strict inequality holds near
each angular side $\theta=\pm\alpha$ with $B$ bounded away from zero,
uniformly on compact $B$-intervals in $(0,\infty)$.
\end{lemma}

\begin{proof}
\emph{Large-$B$ estimate.}
For large positive $t$, uniformly for real $|v|\leq\pi$, the explicit
formula \eqref{geo:G} gives
\[
 G(t+iv)=\frac{3\sqrt2}{8\pi}e^{-3t/4}e^{-3iv/4}
                +O(e^{-3t/2}).
\]
Putting $s=3\theta/4$ and recalling that $3(2\alpha)/4=\pi/2$, we obtain
from \eqref{geo:W}
\[
 W_{z,\theta}(t)=\frac{3\sqrt2}{8\pi}e^{-3t/4}e^{-is}
 \bigl(x+y-1+i(x-y)\bigr)+O(e^{-3t/2}).
\]
Taking the real part gives
$\operatorname{Re}W_{z,\theta}(t)=a_z(\theta)e^{-3t/4}+O(e^{-3t/2})$,
where
\[
 a_z(\theta)=\frac{3\sqrt2}{8\pi}
 \left[(x+y-1)\cos(3\theta/4)+(x-y)\sin(3\theta/4)\right].
\]
To see that this coefficient is uniformly negative for $|\theta|\leq\alpha$,
observe that
$1-x-y-|x-y|=1-2\max(x,y)>0$ in the open quarter.
As $|s|\leq\pi/4$, we have $|\sin s|\leq\cos s$ and
$\cos s\geq1/\sqrt2$. It follows that
\[
 a_z(\theta)\leq-\frac{3}{8\pi}(1-2\max(x,y))<0.
\]
For $t\geq B$, the absolute value of the real part of $W_{z,\theta}(t)$
is thus bounded by $-a_z(\theta)e^{-3t/4}+Ce^{-3t/2}$ with $C$ independent
of $\theta$; this bound decreases with $t$. By reflection in $t$, writing
$q=e^{-3B/4}$, we get
\[
 \sup_{|t|\geq B}|\operatorname{Re}W_{z,\theta}(t)|
 \leq-a_z(\theta)q+O(q^2).
\]
Applying \eqref{geo:endpoint-comparison} with $L=\operatorname{Re}$ gives
\[
 \operatorname{Re}E_z(B,\theta)
 \leq a_z(\theta)q-\tfrac13a_z(\theta)q+O(q^2)
 =\tfrac23a_z(\theta)q+O(q^2)<0
\]
for all sufficiently large $B$, uniformly in $\theta$.

\medskip\noindent\emph{Estimates near the angular sides.}
For $t\ne0$ we denote by $W_{z,\pm\alpha}(t)$ the limits of
$W_{z,\theta}(t)$ as $\theta\to\pm\alpha$ from within the strip.
These are defined by the explicit expression in \eqref{geo:W}.
At the upper angular side the three shifts in \eqref{geo:W} are
$-\alpha,\pi,\alpha$. For $t\ne0$ and $u=3t/4$, the formula
\eqref{geo:G} gives
\[
 G(t\pm i\alpha)=\frac{3}{8\pi(1+\cosh u\pm i\sinh u)},\qquad
 G(t+i\pi)=\frac{3}{8\pi(1-\cosh u+i\sinh u)}.
\]
Writing $C=\cosh u$ and $S=\sinh u$, the identity $C^2-S^2=1$ gives
\[
 \operatorname{Re}\frac{1}{1+C\pm iS}
 =\frac{1+C}{(1+C)^2+S^2}=\frac1{2C},\qquad
 \operatorname{Re}\frac{1}{1-C+iS}
 =\frac{1-C}{(1-C)^2+S^2}=-\frac1{2C}.
\]
Thus, despite the pole of $G(t+i\pi)$ at $t=0$, its real part for
$t\ne0$ is particularly simple. Substituting these identities into
\eqref{geo:W} and using reflection with exchange of $x$ and $y$, we get
\begin{equation}\label{geo:side-values}
 \operatorname{Re}W_{z,\alpha}(t)=\frac{3(2x-1)}{16\pi\cosh(3t/4)},
 \qquad
 \operatorname{Re}W_{z,-\alpha}(t)=\frac{3(2y-1)}{16\pi\cosh(3t/4)}.
\end{equation}
Both expressions are negative and their absolute values decrease with
$|t|$.

Although $W_{z,\theta}$ is singular at $t=0$ in the limit
$\theta\to\pm\alpha$, the endpoint comparison only involves its values
for $|t|\geq B$. Fix any compact interval $[b_-,b_+]\subset(0,\infty)$
for $B$. The convergence $W_{z,\theta}\to W_{z,\pm\alpha}$ is uniform on
$|t|\geq b_-$: on bounded exterior intervals it follows from continuity
away from the pole, and at infinity from the uniform exponential decay.
Let $M_B(\theta)=\sup_{|t|\geq B}|\operatorname{Re}W_{z,\theta}(t)|$.
Since $\cosh(3t/4)$ is increasing as a function of $|t|$,
the absolute values in \eqref{geo:side-values} attain their
maximum over $|t|\geq B$ at $t=\pm B$. As both real parts
are negative, we obtain
\[
M_B(\pm\alpha)=-\operatorname{Re}W_{z,\pm\alpha}(B).
\]
Moreover,
$|M_B(\theta)-M_B(\pm\alpha)|$ is bounded by the supremum of
$|W_{z,\theta}-W_{z,\pm\alpha}|$ on $|t|\geq b_-$. Therefore,
\[
 \operatorname{Re}W_{z,\theta}(B)+\tfrac13M_B(\theta)
 \longrightarrow \tfrac23\operatorname{Re}W_{z,\pm\alpha}(B)<0,
\]
uniformly for $B\in[b_-,b_+]$. The limiting expression is bounded away
from zero on this compact interval, so \eqref{geo:endpoint-comparison}
proves the angular-side signs.
\end{proof}

For the corner estimates, we use two open half-planes in the complex
$w_z$-plane, each intersecting both the right and left half-planes.
The condition $\operatorname{Re}w_z-\operatorname{Im}w_z>0$ allows a
transition from the right to the left half-plane through the lower
half-plane, while $\operatorname{Re}w_z+\operatorname{Im}w_z>0$
allows such a transition through the upper half-plane. These conditions
not only exclude zeros near the corners, but also distinguish the two
ways in which the boundary values can pass between the right and left
half-planes. This distinction will be used in the degree computation.

\begin{lemma}[Estimates near the corners]\label{geo:corner-signs}
In interior neighborhoods of $(0,\alpha)$ and $(0,-\alpha)$, respectively,
one has
\begin{equation}\label{geo:corner-wedges}
 \operatorname{Re}w_z-\operatorname{Im}w_z>0,\qquad
 \operatorname{Re}w_z+\operatorname{Im}w_z>0.
\end{equation}
\end{lemma}

\begin{proof}
At the upper corner put $\delta=\alpha-\theta>0$. The sole term in
\eqref{geo:W} becoming singular is $yG(t+i(\pi-\delta))$.
The derivative of the denominator factor of $G$ at its zero $i\pi$ is
\[
 \left.\frac{d}{dt}\bigl(1+\sqrt2\cosh(3t/4)\bigr)\right|_{t=i\pi}
 =\frac{3\sqrt2}{4}\sinh(3i\pi/4)=\frac{3i}{4}.
\]
Thus $\operatorname{Res}_{t=i\pi}G(t)=-i/(2\pi)$. Putting $a=y/(2\pi)>0$,
we have
\[
 W_{z,\theta}(t)=-\frac{ia}{t-i\delta}+O(1)
 =\frac{a\delta}{t^2+\delta^2}-i\frac{at}{t^2+\delta^2}+O(1).
\]
The error is bounded uniformly for real $t$ and small $\delta$: near
zero use the Laurent expansion, and off that neighborhood use
boundedness away from the poles and the exponential decay of $G$.

At the right endpoint $t=B>0$, the singular term has positive real
part and negative imaginary part. The functional
$L(u)=\operatorname{Re}u-\operatorname{Im}u$ therefore adds their
absolute values, giving
\[
 L(W_{z,\theta}(B))=a\frac{B+\delta}{B^2+\delta^2}+O(1)
 \geq\frac{a}{\sqrt{B^2+\delta^2}}-O(1).
\]
On the exterior region,
$\sup_{|t|\geq B}|W_{z,\theta}(t)|\leq
 a/\sqrt{B^2+\delta^2}+O(1)$. Since $|L(u)|\leq\sqrt2|u|$,
the comparison estimate \eqref{geo:endpoint-comparison} yields
\[
 L(E_z(B,\theta))\geq
 \left(1-\frac{\sqrt2}{3}\right)\frac{a}{\sqrt{B^2+\delta^2}}-O(1)>0
\]
when $(B,\delta)$ is sufficiently close to $(0,0)$. The essential point
is that the coefficient $1-\sqrt2/3$ is positive: the singular term
dominates the comparison error uniformly, regardless of the relative
sizes of $B$ and $\delta$. Equation \eqref{geo:endpoint} gives the
upper-corner sign. Exchanging $x,y$ and conjugating, as in
\eqref{geo:reflection}, proves the lower-corner sign with
$L=\operatorname{Re}+\operatorname{Im}$.
\end{proof}

\subsection{Existence and uniqueness of the stationary point}

We use planar degree (see \cite[\S\S5--6]{Milnor}) and the local
structure of zeros of the complex gradient. Related critical-point
counts for planar elliptic equations are developed in
\cite[\S2, Thms.~2.1--2.2]{AlessandriniMagnanini92}; see also
\cite{HartmanWintner53,Alessandrini}. In our setting, real analyticity
makes the local argument elementary.

\begin{theorem}[The unique stationary point]\label{geo:unique}
For every $z\in U$ the function $\Phi_z$ has exactly one stationary point
$(B_z,\theta_z)\in\mathcal D$. It is a nondegenerate saddle, and the
functions $z\mapsto B_z$ and $z\mapsto\theta_z$ are real analytic on $U$.
\end{theorem}

\begin{proof}
\emph{Step 1. Construction of a contour enclosing all zeros.}
Fix $z\in U$. Choose $B_+$ so large that the large-$B$ estimate of
Lemma~\ref{geo:outer-signs} holds for $B\geq B_+$.
Choose $0<\varepsilon<\min(\alpha/2,B_+)$ small enough that both corner boxes
$0<B\leq\varepsilon$, $\alpha-\varepsilon\leq|\theta|<\alpha$
satisfy Lemma~\ref{geo:corner-signs}. On the compact interval
$B\in[\varepsilon/2,B_+]$, choose $0<\delta<\varepsilon/2$ so that
$\operatorname{Re}w_z<0$ for $\alpha-\delta\leq|\theta|<\alpha$,
using Lemma~\ref{geo:outer-signs}. Finally, \eqref{geo:wall} and
compactness of the angular interval give $0<B_-<\varepsilon/2$ such
that $\operatorname{Re}w_z>0$ for $0\leq B\leq B_-$ and
$|\theta|\leq\alpha-\varepsilon/2$.

All zeros in the noncompact domain $\mathcal D$ lie in the interior of
\[
 \mathcal R=[B_-,B_+]\times[-\alpha+\delta,\alpha-\delta].
\]
Indeed, for $B\geq B_+$ the real part is negative. If $0<B\leq B_-$,
either $|\theta|\leq\alpha-\varepsilon/2$, where the real part is positive,
or the point lies in a corner box, where one of the mixed sign conditions
\eqref{geo:corner-wedges} holds. Finally, in the remaining region near
$\theta=\pm\alpha$, namely $B_-<B<B_+$ and
$\alpha-\delta\leq|\theta|<\alpha$, the angular-side estimate applies
when $B\geq\varepsilon/2$ and the corner estimate applies when
$B<\varepsilon/2$. This also proves that $w_z$ does not vanish on
$\partial\mathcal R$.

\begin{figure}[htbp]
 \centering
 \begin{tikzpicture}[>=Latex,every node/.style={font=\small},
   segment/.style={line width=1.1pt},
   corner/.style={segment,inkblue}]
  \draw[->,thin] (0,-1.98)--(0,2.1) node[above] {$\theta$};
  \draw[->,thin] (0,0)--(6.6,0) node[right] {$B$};
  \draw[gray,densely dashed] (0,1.8)--(6.25,1.8);
  \draw[gray,densely dashed] (0,-1.8)--(6.25,-1.8);
  \node[left] at (0,1.8) {$\alpha$};
  \node[left] at (0,-1.8) {$-\alpha$};
  \node[below left] at (0,0) {$0$};
  \node[left] at (0,1.38) {$\alpha-\delta$};
  \node[left] at (0,-1.38) {$-\alpha+\delta$};
  \draw[gray,dotted] (0,1.38)--(.78,1.38);
  \draw[gray,dotted] (0,-1.38)--(.78,-1.38);
  \fill[black!3] (.78,-1.38) rectangle (5.7,1.38);
  \draw[segment] (.78,-.82)--(.78,.82);
  \draw[corner] (.78,.82)--(.78,1.38)--(1.75,1.38);
  \draw[corner] (.78,-.82)--(.78,-1.38)--(1.75,-1.38);
  \draw[segment] (1.75,-1.38)--(5.7,-1.38)--(5.7,1.38)--(1.75,1.38);
  \draw[segment,-{Latex[length=2mm]}] (.78,.24)--(.78,-.25);
  \draw[segment,-{Latex[length=2mm]}] (3,-1.38)--(3.55,-1.38);
  \draw[segment,-{Latex[length=2mm]}] (5.7,-.25)--(5.7,.25);
  \draw[segment,-{Latex[length=2mm]}] (3.55,1.38)--(3,1.38);
  \foreach \p in {(.78,.82),(.78,-.82),(1.75,1.38),(1.75,-1.38)}
    \fill[inkblue] \p circle (1.35pt);
  \node[below left,inner sep=2pt] at (.78,0) {$B_-$};
  \node[below right,inner sep=2pt] at (5.7,0) {$B_+$};
  \node[fill=black!3,inner sep=2pt] at (3.35,.42) {$\mathcal R$};
  \node[anchor=west] at (.94,.37) {$\operatorname{Re}w_z>0$};
  \node[anchor=east] at (5.55,-.43) {$\operatorname{Re}w_z<0$};
  \node[inkblue,anchor=west,inner sep=2pt] (upperSign) at (1.25,1.10)
       {$\operatorname{Re}w_z-\operatorname{Im}w_z>0$};
  \node[inkblue,anchor=west,inner sep=2pt] (lowerSign) at (1.25,-1.10)
       {$\operatorname{Re}w_z+\operatorname{Im}w_z>0$};
  \draw[inkblue,thin] (.78,1.10)--(upperSign.west);
  \draw[inkblue,thin] (.78,-1.10)--(lowerSign.west);
 \end{tikzpicture}
 \caption{The positively oriented contour $\partial\mathcal R$ in the
 parameter strip. On the left central portion the real
 part of $w_z$ is positive, and on the long arc along the lower, right,
 and upper sides it is negative. The two short corner portions have
 the indicated mixed signs. At each of the four marked transition
 points both adjacent sign conditions hold.}
 \label{fig:stationary-contour}
\end{figure}
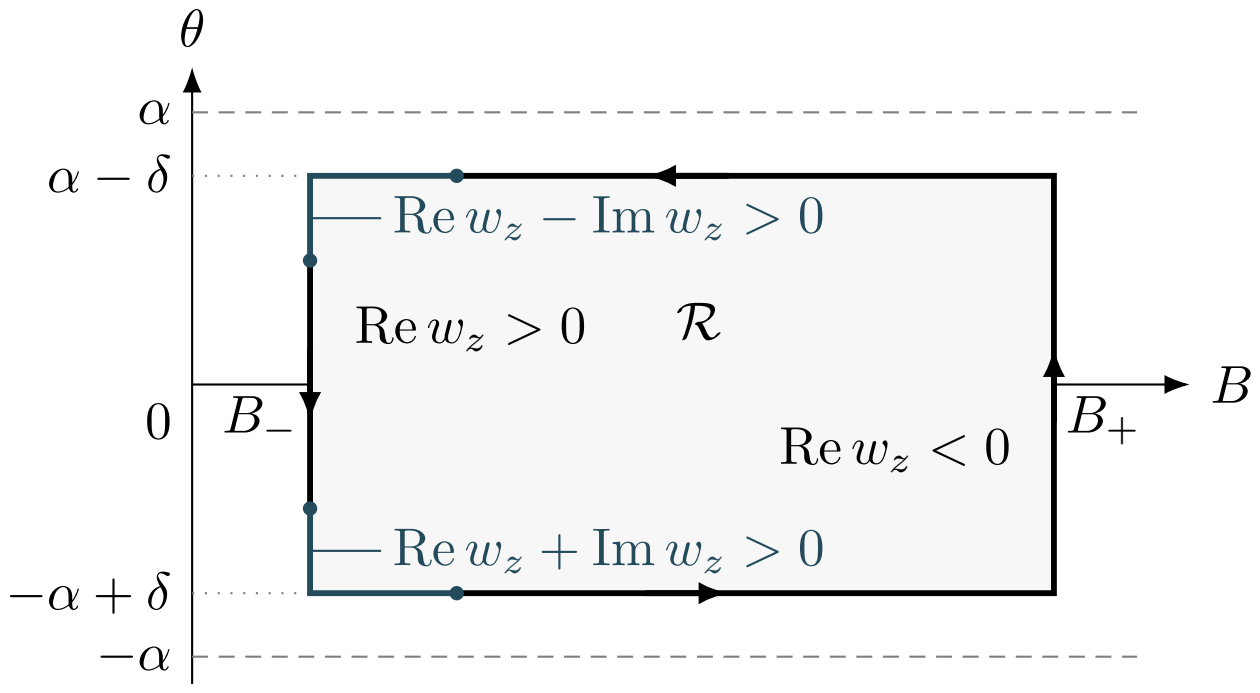

\medskip\noindent\emph{Step 2. Degree by comparison with an affine map.}
The boundary of $\mathcal R$ is divided into four portions as indicated
in Figure~\ref{fig:stationary-contour}. On the left central portion
($B=B_-$, $|\theta|\leq\alpha-\varepsilon/2$) the real part of $w_z$
is positive. On the long portion along the lower, right, and upper
sides with $B\geq\varepsilon/2$ it is negative. The remaining two corner
portions satisfy the mixed sign conditions \eqref{geo:corner-wedges},
with $B\leq\varepsilon/2$ and $|\theta|\geq\alpha-\varepsilon/2$.
Both adjacent sign conditions hold at the four transition points.

Choose $B_-<B_*<\varepsilon/2$ and consider the affine map
\[
 F(\zeta)=B_*-\zeta,\qquad \zeta=B+i\theta.
\]
It satisfies the same half-plane conditions as $w_z$ on each of the
four portions of the boundary. Indeed, $\operatorname{Re}F=B_*-B$
is positive on the left central portion and negative on the long
portion. On the upper corner portion,
\[
 \operatorname{Re}F-\operatorname{Im}F
 =B_*-B+\theta\geq B_*+\alpha-\varepsilon>0,
\]
since $B\leq\varepsilon/2$ and $\theta\geq\alpha-\varepsilon/2$.
On the lower corner portion the same bound holds for
$\operatorname{Re}F+\operatorname{Im}F=B_*-B-\theta$.

Each of these open half-planes is convex and does not contain zero.
Hence the straight-line homotopy
\[
 H_s(\zeta)=(1-s)w_z(\zeta)+sF(\zeta),\qquad 0\leq s\leq1,
\]
is nonvanishing on $\partial\mathcal R$. By homotopy invariance of
the planar degree,
\[
 \deg(w_z,\mathcal R^\circ,0)=\deg(F,\mathcal R^\circ,0)=1.
\]
The last equality follows because $F$ has exactly one zero in
$\mathcal R^\circ$, at $(B_*,0)$, and its real Jacobian matrix is
$-I_2$, of determinant $1$.

\medskip\noindent\emph{Step 3. Local structure of zeros and uniqueness.}
We next show that each zero of $w_z$ has a positive integer local degree.
At a zero $\zeta_0$, let $P_m(\eta,\bar\eta)$ be the first nonzero
homogeneous term of its real-analytic Taylor series, so that
\[
 w_z(\zeta_0+\eta)=P_m(\eta,\bar\eta)+O(|\eta|^{m+1}),\qquad m\geq1.
\]
Such a term exists: otherwise the complex gradient would vanish
identically in the connected strip by real analyticity, contrary to
\eqref{geo:wall}. In the first-order equation \eqref{geo:beltrami},
the right-hand side vanishes to order at least $m$, since $\rho$ is
locally bounded. The homogeneous term of degree $m-1$ on the left-hand
side is $\partial_{\bar\eta}P_m$, so this term must vanish. Writing
\[
 P_m(\eta,\bar\eta)=\sum_{j=0}^m b_j\eta^{m-j}\bar\eta^j,
\]
we see that $\partial_{\bar\eta}P_m=0$ forces $b_j=0$ for every $j\geq1$.
In particular, for some $a\ne0$,
\begin{equation}\label{geo:leading-term}
 w_z(\zeta_0+\eta)=a\eta^m+O(|\eta|^{m+1}).
\end{equation}
The leading monomial dominates the error uniformly on sufficiently
small circles around $\zeta_0$. Hence the zero is isolated, and its
local degree equals the winding number of $a\eta^m$ on such a circle,
which is $m$. Notice that this local argument uses only real analyticity,
the equation \eqref{geo:beltrami}, and the fact that the function is not
identically zero in a neighborhood. We will apply it again at $B=0$
in the proof of Proposition~\ref{geo:frozen-edge}.

Since all zeros lie in a compact interior set and are isolated, there
are only finitely many of them, say $\zeta_1,\ldots,\zeta_n$. If their
local degrees are $m_1,\ldots,m_n$, additivity of degree gives
\[
 1=\deg(w_z,\mathcal R^\circ,0)=\sum_{j=1}^n m_j.
\]
As all $m_j$ are positive integers, there is exactly one zero, and its
local degree is one.

\medskip\noindent\emph{Step 4. Nondegeneracy and real-analytic dependence.}
At the unique zero, \eqref{geo:leading-term} holds with $m=1$. 
Identifying $\mathbb C$ with $\mathbb R^2$, we see from
the Taylor expansion that the Jacobian matrix of $w_z$
at $\zeta_0$ is
\[
Dw_z(\zeta_0)=
\begin{pmatrix}
	\operatorname{Re}a & -\operatorname{Im}a\\
	\operatorname{Im}a & \operatorname{Re}a
\end{pmatrix}.
\]
In particular, $\det Dw_z(\zeta_0)=|a|^2>0$.

Since the components of
$w_z$ are $(\Phi_{z,B},-\Phi_{z,\theta})$, we have
\[
 D_{(B,\theta)}w_z=
 \begin{pmatrix}
 \Phi_{z,BB}&\Phi_{z,B\theta}\\
 -\Phi_{z,\theta B}&-\Phi_{z,\theta\theta}
 \end{pmatrix},\qquad
 \det\operatorname{Hess}_{(B,\theta)}\Phi_z=-|a|^2<0
\]
at the zero. Therefore, the stationary point is a nondegenerate saddle.
In fact, \eqref{an:phase-pde} also gives
$\Phi_{z,BB}+\Phi_{z,\theta\theta}=0$ at the stationary point, so the two
Hessian eigenvalues are nonzero and opposite.

Finally, Lemma~\ref{an:regularity} and the affine dependence on $(x,y)$
give joint real analyticity of $w_z$ in $(B,\theta,x,y)$. The invertible
Jacobian in $(B,\theta)$ allows us to apply the real-analytic implicit
function theorem (\cite[\S6.1]{KrantzParks}) at every stationary point.
Uniqueness joins these local solutions throughout $U$.
\end{proof}

The symmetry \eqref{geo:reflection} and uniqueness give
$B_{(y,x)}=B_{(x,y)}$ and $\theta_{(y,x)}=-\theta_{(x,y)}$; in particular,
$\theta_{(x,x)}=0$ on the liquid part of the diagonal.

For every fixed pair $(B,\theta)$, the function $\Phi_{x,y}(B,\theta)$
is affine in $(x,y)$. In the spirit of the moving-plane construction of
\cite[Thm.~3.2]{KenyonPrause22}, its coefficients give the slopes
of the function $c$ when evaluated at the stationary parameters.

\begin{corollary}[Derivatives of the stationary value]\label{geo:envelope}
The function $c$ on $U$ is real analytic, with
\begin{equation}\label{geo:envelope-slopes}
 \begin{aligned}
 c_x(z)&=\mathcal P(B_z,\theta_z-2\alpha)+\mathcal P(B_z,\theta_z),\\
 c_y(z)&=\mathcal P(B_z,\theta_z+2\alpha)+\mathcal P(B_z,\theta_z).
 \end{aligned}
\end{equation}
\end{corollary}

\begin{proof}
The function $c(z)=\Phi_z(B_z,\theta_z)$ is real analytic by
Theorem~\ref{geo:unique} and Lemma~\ref{an:regularity}. By the chain rule,
with all derivatives of $\Phi_z$ evaluated at $(B_z,\theta_z)$,
\[
 \begin{aligned}
 c_x(z)&=\partial_x\Phi_z+\Phi_{z,B}\partial_x B_z
                         +\Phi_{z,\theta}\partial_x\theta_z\\
       &=\partial_x\Phi_z
        =\mathcal P(B_z,\theta_z-2\alpha)+\mathcal P(B_z,\theta_z),
 \end{aligned}
\]
where the terms involving the derivatives of the parameters vanish
by stationarity. The $y$-derivative is obtained in the same way.
\end{proof}

In Theorem~\ref{ent:support-theorem} these two derivatives will be
identified with the slopes of the periodic six-vertex model.

\subsection{Continuation of the stationary parameters to the frozen region}

The arctic arc in the lower-left open quarter is given by $X^2+Y^2=1$ by
\eqref{eq:delta-circle}; compare the six-vertex and ASM boundary
calculations in \cite{ColomoPronkoArctic10,ColomoPronkoLimit10,Aggarwal20}.

Since $\Phi_z(0,\theta)=0$ for every admissible $\theta$, taking $B=0$
already gives the prescribed frozen height, independently of $\theta$.
However, the construction of the divergence-free supporting field in
Proposition~\ref{cal:calibration-prop} requires a continuous choice of
parameters satisfying both stationary equations, including in the
frozen region: the two equations ensure that the terms involving the
derivatives of the parameters vanish when differentiating the potential
$\chi$ there. We therefore seek a continuous extension of the liquid
stationary parameters. Since $\Phi_{z,\theta}(0,\theta)=0$ identically,
it remains to find $\theta$ such that $\Phi_{z,B}(0,\theta)=0$,
or equivalently, by \eqref{geo:wall},
\[
 X\cos(\theta/2)+Y\sin(\theta/2)=1.
\]

\begin{proposition}[Stationary parameters in the frozen region and continuity at the arctic arc]\label{geo:frozen-edge}
For $z=(x,y)\in(0,1/2)^2$ with $R=(X^2+Y^2)^{1/2}\geq1$, put
\[
 \phi=\arcsin(Y/R),\qquad \theta_f^\pm(z)=2(\phi\pm\arccos(1/R)).
\]
Then $|\theta_f^\pm|<\alpha$, and the stationary points of $\Phi_z$ on
$B=0$, $|\theta|<\alpha$, are precisely $(0,\theta_f^\pm(z))$.
The two angles are distinct for $R>1$ and coincide at $2\phi$ on the
arc. Both branches are continuous on the frozen region and real
analytic where $R>1$. We fix $\theta_f(z)=\theta_f^-(z)$ for the
remainder of the paper. If $z_0$ lies on the open arc, with
$(X,Y)=(\cos\phi_0,\sin\phi_0)$ there, then as $z\to z_0$ in $U$,
\begin{equation}\label{geo:arc-limit}
 (B_z,\theta_z)\longrightarrow(0,2\phi_0),\qquad
 c(z)\longrightarrow0,\qquad \nabla c(z)\longrightarrow(0,0).
\end{equation}
\end{proposition}

\begin{proof}
\emph{Stationary parameters on the frozen side.}
Since $X>0$, we have $X=R\cos\phi$, $Y=R\sin\phi$. Also,
$|\sin\phi|=|Y|/R\leq|Y|=|x-y|<1/2$, so $|\phi|<\pi/6$.
The stationarity condition on $B=0$ takes the form
$R\cos(\theta/2-\phi)=1$. Set $\psi=\arccos(1/R)\geq0$.
Since $|\theta/2-\phi|<\pi/3$ for $|\theta|<\alpha$, the only possible
solutions are the two angles $2(\phi-\psi)$ and $2(\phi+\psi)$;
they coincide when $R=1$. We check that both are admissible. The coordinates
\eqref{eq:XY-coordinates} give
\[
 R\cos(\phi+\pi/6)=1-x<1=R\cos\psi,\qquad
 R\cos(\pi/6-\phi)=1-y<1=R\cos\psi.
\]
The arguments $\pi/6\pm\phi$ belong to $(0,\pi/3)$ and
$\psi\in[0,\pi/2)$. By strict monotonicity of the cosine on $[0,\pi]$,
\[
 \psi<\min(\pi/6+\phi,\pi/6-\phi)=\pi/6-|\phi|.
\]
It follows that $|2(\phi\pm\psi)|\leq2(|\phi|+\psi)<\alpha$.
At both angles the numerator $1-R\cos(\theta/2-\phi)$ in
\eqref{geo:wall} vanishes, giving stationarity at $B=0$. The regularity
of both branches follows directly from their formulas. Either branch
could be used for the construction of the supporting field, since both
are stationary and have the same continuous limit on the arc. As stated
in the proposition, we use the minus branch $\theta_f=\theta_f^-$ below.

\medskip\noindent\emph{Continuity at the arctic arc.}
At an arctic point $z_0$, the boundary stationary point is a double
zero of the complex gradient, as we now show. Thus we cannot directly
apply the nondegenerate implicit function theorem used in the proof of
Theorem~\ref{geo:unique}. Instead, we compute the degree in a small right
half-disk centered at the boundary zero. This will give a stationary
point with $B>0$ nearby for liquid points sufficiently close to $z_0$.

Set $\theta_0=2\phi_0$ and $g_z(\eta)=w_z(i\theta_0+\eta)$. At $z=z_0$,
equation \eqref{geo:wall} gives, for small real $t$,
\[
 g_{z_0}(it)=\frac{3}{2\pi}\frac{1-\cos(t/2)}{\cos(3(\theta_0+t)/2)}
            =at^2+O(t^3),\qquad
 a=\frac{3}{16\pi\cos(3\theta_0/2)}>0.
\]
Here we used $1-\cos(t/2)=t^2/8+O(t^4)$ and $|\theta_0|<\alpha$.
By Lemma~\ref{geo:boundary-data}, the complex gradient is real analytic
in a full neighborhood of $i\theta_0$, and the first-order equation
holds there as well. It is not identically zero by the preceding
expansion along the line $B=0$. Hence the local leading-term argument
of Step~3 in the proof of Theorem~\ref{geo:unique} applies. The leading
term must be a holomorphic monomial; its restriction to $\eta=it$
therefore determines its degree and coefficient. We obtain
\[
 g_{z_0}(\eta)=-a\eta^2+O(|\eta|^3).
\]

Fix $r>0$ so small that the closed right half-disk of radius $r$
lies in the local analytic neighborhood and $r<\alpha-|\theta_0|$.
By reducing $r$ further, the error in the preceding Taylor expansion
on its semicircle is less than $ar^2/4$. Put
$H_r=\{\operatorname{Re}\eta>0,\ |\eta|<r\}$.
By joint continuity in $(z,\eta)$, for $z\in U$ sufficiently close to $z_0$,
\[
 |g_z(\eta)+a\eta^2|<ar^2/2\qquad
 (|\eta|=r,\ \operatorname{Re}\eta\geq0).
\]
On the imaginary diameter, by \eqref{geo:wall}, $g_z$ is strictly
positive and real because $z\in U$.

We compare $g_z$ with the polynomial $p_r(\eta)=a(r^2/2-\eta^2)$.
The purpose of adding the positive constant $ar^2/2$ to the leading
term $-a\eta^2$ is to split its double zero into two simple zeros,
$\eta=\pm r/\sqrt2$, exactly one of which lies in $H_r$
(Figure~\ref{fig:stationary-halfdisk}). At the same time,
$p_r(it)=a(r^2/2+t^2)>0$ on the imaginary diameter, and the constant
perturbation is smaller in modulus than $-a\eta^2$ on the semicircle.

\begin{figure}[htbp]
 \centering
 \begin{tikzpicture}[>=Latex,every node/.style={font=\small}]
  \fill[black!5] (0,-1.45) arc[start angle=-90,end angle=90,radius=1.45] -- cycle;
  \draw[->,thin,gray] (-2.05,0)--(2.15,0) node[right] {$\operatorname{Re}\eta$};
  \draw[->,thin,gray] (0,-1.77)--(0,1.87) node[above] {$\operatorname{Im}\eta$};
  \draw[semithick] (0,-1.45) arc[start angle=-90,end angle=90,radius=1.45];
  \draw[inkblue,line width=1pt] (0,-1.45)--(0,1.45);
  \draw[black,fill=white] (-1.0253,0) circle (1.9pt);
  \fill[black] (1.0253,0) circle (1.9pt);
  \node[below=2pt] at (-1.0253,0) {$-r/\sqrt2$};
  \node[below left,inner sep=1.5pt] at (1.0253,0) {$r/\sqrt2$};
  \node[left] at (0,1.45) {$ir$};
  \node[left] at (0,-1.45) {$-ir$};
  \node[below left] at (0,0) {$0$};
  \node at (.68,.69) {$H_r$};
 \end{tikzpicture}
 \caption{The right half-disk $H_r$ and the two zeros of the comparison
 polynomial $p_r(\eta)=a(r^2/2-\eta^2)$. Only the positive zero lies
 inside $H_r$. On the imaginary diameter both $g_z$ (for $z\in U$)
 and $p_r$ are positive real numbers.}
 \label{fig:stationary-halfdisk}
\end{figure}
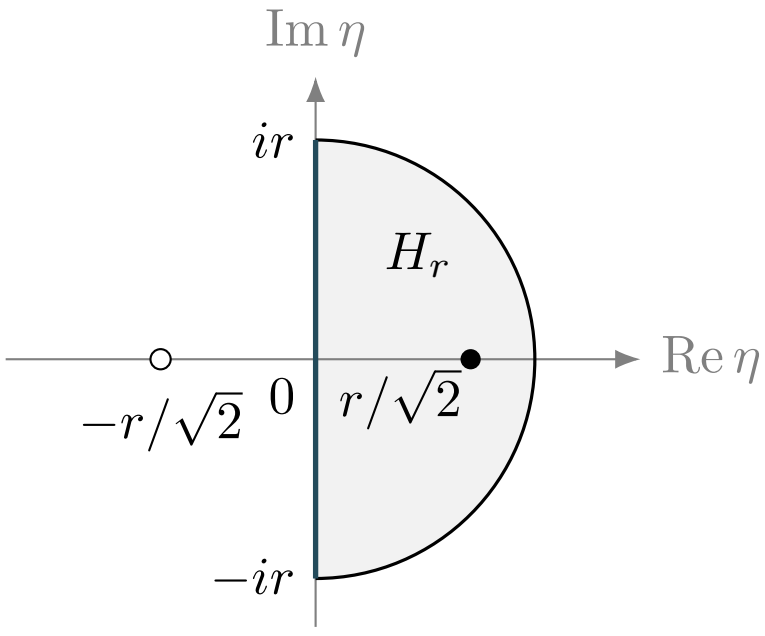

To compare the degrees, use the straight-line homotopy
$h_s(\eta)=(1-s)g_z(\eta)+s p_r(\eta)$ for $0\leq s\leq1$.
On the semicircle $|\eta|=r$, $\operatorname{Re}\eta\geq0$, we have
\[
 |h_s(\eta)+a\eta^2|\leq ar^2/2,
 \qquad |h_s(\eta)|\geq ar^2-ar^2/2=ar^2/2>0.
\]
On the imaginary diameter both $g_z$ and $p_r$ are positive real
numbers, hence the homotopy does not vanish there either. By homotopy
invariance of degree,
\[
 \deg(g_z,H_r,0)=\deg(p_r,H_r,0)=1,
\]
where the last equality holds because $p_r$ has exactly one simple
holomorphic zero in $H_r$. Thus $g_z$ has a zero in $H_r$.
Theorem~\ref{geo:unique} identifies it with the unique stationary point,
so $|B_z+i(\theta_z-\theta_0)|<r$. Since $r$ can be taken arbitrarily
small, the claimed parameter limit follows.

The height limit follows by continuity of $\Phi_z$ and
$\Phi_z(0,\theta)=0$. Moreover, by Corollary~\ref{geo:envelope} and
continuity of $\mathcal P$ at $B=0$, all three shifted functions in
\eqref{geo:envelope-slopes} tend to zero. Consequently,
$\nabla c(z)\to(0,0)$ as $z\to z_0$ from the liquid region.
\end{proof}

This completes the analytic construction in both descriptions of
Section~\ref{sec:result}. In Part~\ref{part:torus} we identify the
slopes of $c$ in \eqref{geo:envelope-slopes} with the slopes of the torus
model and construct supporting planes for the entropy. These will be
the inputs to the calibration in Section~\ref{cal:section}.

\part{The periodic six-vertex model and entropy supporting planes}\label{part:torus}

In this part we study the six-vertex model on a torus. In this geometry, 
the transfer-matrix solution of square ice goes back to Lieb
\cite{LiebIce}; the inclusion of external electric fields is due to
Sutherland, Yang, and Yang \cite{SutherlandYangYang67}; see also the classical account
\cite[\S\S IV.E and V.E-V.F]{LiebWu72}. The connection
between the Bethe ansatz and the height variational problem was developed
in \cite{ZinnJustin02,PalamarchukReshetikhin,ReshetikhinSridhar17}.
In particular, Conjectures C.1 and C.2 of
\cite[Appendix~C]{PalamarchukReshetikhin} concern the condensation of
Perron Bethe roots on a smooth complex contour and the selection of
consecutive Bethe quantum numbers. We establish these properties for
square ice in the range of particle densities and fields described below, see
Remark~\ref{bet:PR-conjectures}.

In short, the approach is to construct the continuum contour by the resolvent
of Part~\ref{part:analytic}, then construct finite-volume Bethe roots close
to its quantiles and compute the pressure. The periodic counting estimates of
Section~\ref{ent:section} identify the pressure, up to an affine field
term, with a partial Legendre transform of the entropy. Its derivatives give the supergradients
and conjugate differentials required for the calibration.

\section{The periodic transfer matrix and the Bethe contour}\label{bet:section}

In this section we study the Bethe ansatz for the twisted transfer matrix. Our starting Bethe ansatz formulas
are classical (see \cite[Chaps.~8--9]{Baxter} and \cite[\S3]{KMST}).
The main new technical difficulty that we address in this section is the complex deformation of the Perron roots. 

Recall the notation that we use repeatedly: 
$\alpha=\pi/3$, and $k,\ell$ are the kernels introduced in
Section~\ref{intro:section}.

\subsection{Transfer matrices and finite Bethe equations}

\begin{definition}[Twisted row transfer matrix]\label{bet:rowdef}
Fix a positive integer \(n\) and an integer $m$, such that \(0\le m\le n\).  Let
\(\mathcal S_{n,m}\) be the set of words in alphabet $\{0,1 \}$ of length \(n\)
containing exactly \(m\) ones.  A \textit{row configuration} consists of
incoming and outgoing vertical edge configurations \(\boldsymbol v,\boldsymbol v'\)
and horizontal occupation variables \(h_1,\ldots,h_n\), with the cyclic convention
\(h_{n+1}=h_1\).  At the \(j\)-th vertex impose the ice rule
\[
           h_j+v_j=h_{j+1}+v_j',\qquad 1\le j\le n.
\]
Every allowed vertex has weight one.  The \emph{twisted row transfer
matrix} \(M_{n,m}(T)\), for \(T>0\), is a square matrix with rows and columns both indexed by 
\(\mathcal S_{n,m}\); it has entries
\[
 M_{n,m}(T)_{\boldsymbol v,\boldsymbol v'}
   =\sum_{\substack{h_1,\ldots,h_n\in\{0,1\}\\
          h_j+v_j=h_{j+1}+v'_j\ (1\le j\le n)}}T^{h_1}.
\]
We denote by \(\Lambda_{n,m}(T)\) its spectral radius.
\end{definition}

\begin{figure}[htbp]
	\centering
	\begin{tikzpicture}[
		>=Latex,
		site/.style={circle,draw,fill=white,
			minimum size=7mm,inner sep=0pt,font=\small},
		arrow/.style={semithick,-{Latex[length=1.8mm]}},
		seamlink/.style={densely dashed,thin,
			-{Latex[length=1.8mm]}},
		every node/.style={font=\small}
		]
		\node[site] (a) at (0,0) {$1$};
		\node[site] (b) at (2.3,0) {$2$};
		\node[site] (c) at (7.1,0) {$n$};
		\node at (4.65,0) {$\cdots$};
		
		\coordinate (left) at (-1.65,0);
		\coordinate (right) at (8.75,0);
		
		\draw[arrow] (left) -- (a.west);
		\draw[arrow] (a.east) -- (b.west);
		\draw[arrow] (b.east) -- (3.8,0);
		\draw[arrow] (5.45,0) -- (c.west);
		\draw[arrow] (c.east) -- (right);
		
		\node[above] at (-0.62,0.05) {$h_1$};
		\node[above] at (1.15,0.05) {$h_2$};
		\node[above] at (3.30,0.05) {$h_3$};
		\node[above] at (6.25,0.05) {$h_n$};
		\node[above] at (8.15,0.05) {$h_{n+1}$};
		
		\foreach \v/\j in {a/1,b/2,c/n} {
			\draw[arrow]
			($ (\v.south)+(0,-0.78) $) -- (\v.south);
			\draw[arrow]
			(\v.north) -- ($ (\v.north)+(0,0.78) $);
			\node[below] at
			($ (\v.south)+(0,-0.78) $) {$v_{\j}$};
			\node[above] at
			($ (\v.north)+(0,0.78) $) {$v'_{\j}$};
		}
		
		\draw[line width=1.8pt]
		(-1.27,-0.20) -- (-1.27,0.20);
		\node[above] at (-1.30,0.48)
		{twist $T^{h_1}$};
		
		\draw[seamlink] (right)
		.. controls (9.35,-2.9) and (-2.25,-2.9)
		.. (left);
		\node at (3.55,-2.55)
		{periodic identification: $h_{n+1}=h_1$};
	\end{tikzpicture}
	
	\caption{The twisted row transfer matrix
		$M_{n,m}(T)$. At each vertex,
		$h_j+v_j=h_{j+1}+v'_j$.
		The incoming and outgoing vertical configurations satisfy
		$\sum_{j=1}^n v_j=\sum_{j=1}^n v'_j=m$.
		The marked edge contributes the factor $T^{h_1}$;
		all six allowed local vertex configurations otherwise
		have weight $1$. The untwisted matrix is $M_{n,m}(1)$.}
	\label{fig:twisted-row}
\end{figure}
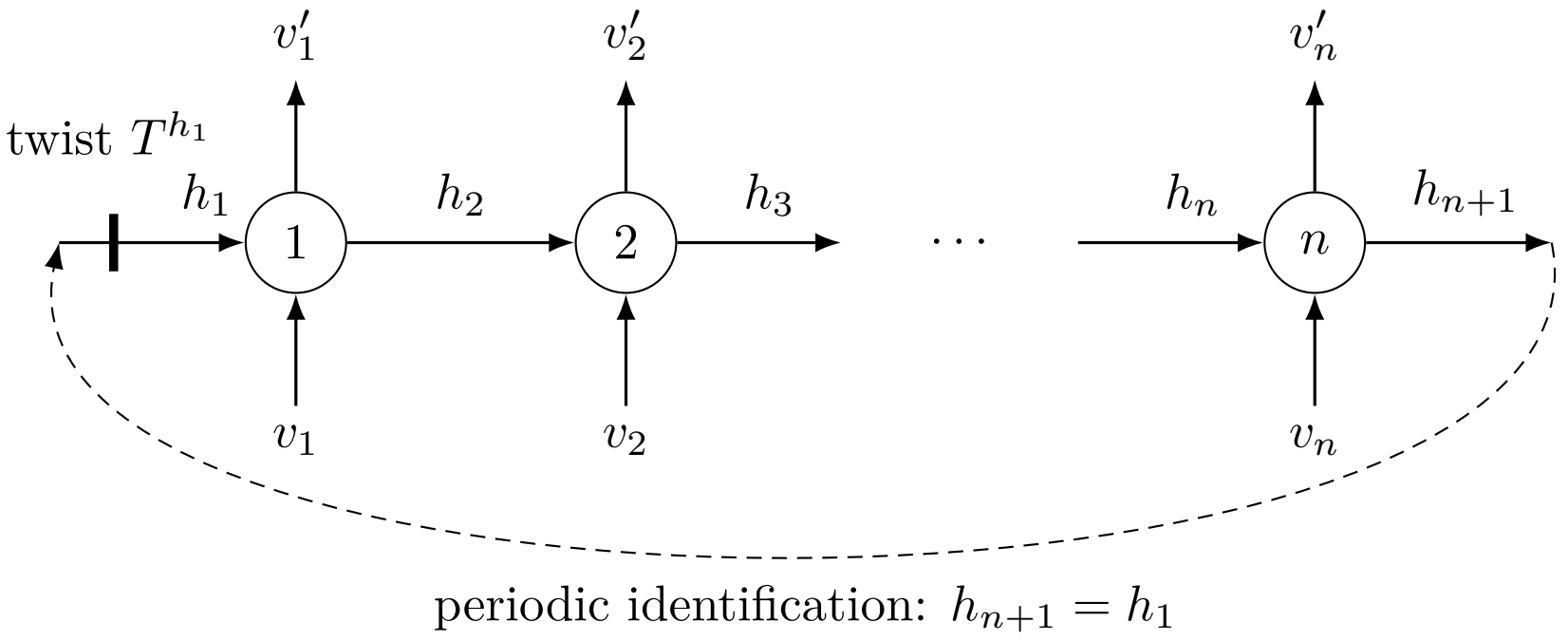

The ice rule implies \(\sum_jv_j=\sum_jv'_j\). 
A cyclic relabeling changes the location of the marked edge and conjugates the matrix by
a permutation of its states.

The matrix is primitive for every $T>0$: the diagonal entries are
positive, and each exchange of adjacent entries of the vertical edges $10\leftrightarrow01$
is an allowed transition. Therefore, the Perron--Frobenius theorem gives a
positive, algebraically simple eigenvalue $\Lambda_{n,m}(T)$, with all
other eigenvalues of strictly smaller modulus. 

The momentum function and logarithmic Bethe equations
below are well-known; see
\cite[\S1.4, Eqs.~(18)--(19), and Appendix~A.1]{DCKKMT}
for the untwisted equations and
\cite[\S3, Eq.~(3.4)]{KMST}
for their twisted version.

\begin{definition}[Momentum function and logarithmic Bethe equations]\label{bet:mapdef}
On the strip \(|\operatorname{Im}z|<2\alpha\), let us define the odd
\emph{momentum}
\begin{equation}\label{bet:momentum}
 p(z)=-i\left(\log\cosh\frac{z+i\alpha}{2}
                   -\log\cosh\frac{z-i\alpha}{2}\right),
 \qquad p(0)=0.
\end{equation}
The logarithms here are the analytic branches real on positive
arguments (both hyperbolic cosine values have positive real part
on this strip).
For even \(n,m\) with \(0<m<n/2\), set
\[
 \mathcal T_m=\{\boldsymbol z\in\mathbb C^m:
       |\operatorname{Im}z_j|<\pi/2,\ 
       |\operatorname{Im}(z_j-z_k)|<\pi/2\ \text{for all }j,k\}.
\]
The \emph{Bethe map} is the holomorphic map
\[
 \mathcal B_j(\boldsymbol z)
       =np(z_j)+\sum_{k=0}^{m-1}p(z_j-z_k),
                    \qquad 0\le j<m.
\]
For a real field \(H\) we will study the roots of
\begin{equation}\label{bet:finite}
 \mathcal B_j(\boldsymbol z)
       =\pi(2j+1-m)+inH,\qquad 0\le j<m.
\end{equation}
We use the convention
\(T=e^{-nH}\) for the corresponding row twist.
\end{definition}

Note that differentiating \eqref{bet:momentum} recovers the kernel of
Section~\ref{an:section}:
\begin{equation}\label{bet:momentum-derivative}
 p'(z)=\frac{\sin\alpha}{\cosh z+\cos\alpha}=2\pi k(z).
\end{equation}

The real-part estimate below is a complex analogue of the classical
convexity argument for real Bethe roots; see
\cite{YangYang66}, \cite[\S2]{DorlasSamsonov09}, and
\cite[\S3.1]{DCKKMT}. It will control the construction of solutions close to the quantiles in
Section~\ref{tor:pressure-section}.

\begin{lemma}[Positivity of the Hermitian part of the Gaudin matrix and uniqueness]\label{bet:gaudin}
	For every $\boldsymbol z\in\mathcal T_m$, the Gaudin matrix (the Jacobian)
	$\mathcal G(\boldsymbol z)=D\mathcal B(\boldsymbol z)$
	satisfies
	\begin{equation}\label{bet:monotone}
		\begin{aligned}
			\operatorname{Re}\sum_j
			\overline{d_j}(\mathcal G(\boldsymbol z)d)_j
			&=n\sum_j\operatorname{Re}p'(z_j)|d_j|^2\\
			&\quad+\frac12\sum_{j,k}
			\operatorname{Re}p'(z_j-z_k)|d_j-d_k|^2>0
		\end{aligned}
	\end{equation}
	for every nonzero $d\in\mathbb C^m$.
	Consequently, $\mathcal G(\boldsymbol z)$ is invertible
	and $\mathcal B$ is injective on $\mathcal T_m$.
	
	Moreover, any solution $\boldsymbol z\in\mathcal T_m$
	of \eqref{bet:finite} with real $H$ has pairwise
	distinct coordinates and satisfies
	\begin{equation}\label{bet:root-reflection}
		z_{m-1-j}=-\overline{z_j},\qquad 0\le j<m.
	\end{equation}
	In particular, since $m$ is even, no root lies
	on the imaginary axis.
\end{lemma}

\begin{proof}
Differentiating the Bethe map in the direction $d\in\mathbb C^m$
gives
\[
 (\mathcal G(\boldsymbol z)d)_j
 =np'(z_j)d_j+\sum_k p'(z_j-z_k)(d_j-d_k).
\]
Since $p$ is odd, $p'$ is even. Thus, pairing the terms indexed by
$(j,k)$ and $(k,j)$ in the sum obtained after multiplying by
$\overline{d_j}$ and summing over $j$, we get
\[
 \sum_j\overline{d_j}(\mathcal G(\boldsymbol z)d)_j
 =n\sum_j p'(z_j)|d_j|^2
  +\frac12\sum_{j,k}p'(z_j-z_k)|d_j-d_k|^2.
\]
Taking real parts yields the identity in \eqref{bet:monotone}.
To see its strict positivity, note that for $z=x+iy$ with
$|y|<\pi/2$ one has
\[
 \operatorname{Re}(\cosh z+\cos\alpha)
 =\cosh x\cos y+\cos\alpha>0.
\]
By \eqref{bet:momentum-derivative}, this implies
$\operatorname{Re}p'(z)>0$. The defining inequalities of
$\mathcal T_m$ ensure that this applies both to $z_j$ and to
$z_j-z_k$. Hence the first sum in \eqref{bet:monotone} is strictly
positive for $d\ne0$, while the second is nonnegative. In particular,
$\mathcal G(\boldsymbol z)$ has trivial kernel and is therefore
invertible.

To deduce global injectivity, take distinct
$\boldsymbol z,\boldsymbol w\in\mathcal T_m$ and set
$d=\boldsymbol z-\boldsymbol w$. The set $\mathcal T_m$ is convex. The entire segment
$\boldsymbol w+td$, $0\le t\le1$, therefore lies in $\mathcal T_m$.
By the fundamental theorem of calculus and \eqref{bet:monotone},
 \begin{equation*}
 \operatorname{Re}\sum_j\overline{d_j}
       (\mathcal B_j(\boldsymbol z)-\mathcal B_j(\boldsymbol w))
 =\int_0^1\operatorname{Re}\sum_j\overline{d_j}
       (\mathcal G(\boldsymbol w+td)d)_j\,dt>0.
 \end{equation*}
In particular, $\mathcal B(\boldsymbol z)\ne\mathcal B(\boldsymbol w)$.

Now suppose that $\boldsymbol z$ solves \eqref{bet:finite}.
If $z_j=z_k$ for $j\ne k$, then
$\mathcal B_j(\boldsymbol z)=\mathcal B_k(\boldsymbol z)$, whereas
the corresponding right-hand sides in \eqref{bet:finite} differ
by $2\pi(j-k)$. Thus the roots are pairwise distinct.
For the reflection symmetry, set
$\widetilde z_j=-\overline{z_{m-1-j}}$.
The reflected vector belongs to $\mathcal T_m$. By oddness of $p$
and the symmetry $p(\overline z)=\overline{p(z)}$, which follows
from \eqref{bet:momentum}, we obtain, after reindexing the sum
in the Bethe map,
\[
 \begin{aligned}
 \mathcal B_j(\widetilde{\boldsymbol z})
 =-\overline{\mathcal B_{m-1-j}(\boldsymbol z)}
 =-\overline{\pi(m-1-2j)+inH}
 =\pi(2j+1-m)+inH.
 \end{aligned}
\]
Hence
$\widetilde{\boldsymbol z}$ solves the same system as
$\boldsymbol z$, and injectivity gives \eqref{bet:root-reflection}.
Finally, if $z_j$ were purely imaginary, then
$z_{m-1-j}=-\overline{z_j}=z_j$. Since $m$ is even,
$m-1-j\ne j$, contradicting the distinctness of the roots.
\end{proof}

\par\medskip\noindent\begin{minipage}{\textwidth}
	\begin{proposition}[Bethe eigenvalue and continuation of the Perron branch]
		\label{bet:eigen-proposition}
		Let $\boldsymbol z\in\mathcal T_m$ solve
		\eqref{bet:finite} for some real $H$, and set
		$T=e^{-nH}$. Then the number
		\begin{equation}\label{bet:eigen}
			\begin{aligned}
				\lambda(\boldsymbol z,T)
				&=\prod_{j=0}^{m-1}S_0(z_j)
				+T\prod_{j=0}^{m-1}S_1(z_j),\\
				S_0(z)&=\frac{\sinh(z/2+i\alpha)}{\sinh(z/2)},
				\qquad
				S_1(z)=\frac{\sinh(z/2-i\alpha)}{\sinh(z/2)}.
			\end{aligned}
		\end{equation}
		is an eigenvalue of $M_{n,m}(T)$.
		
		Moreover, suppose that $H(t)\in\mathbb R$ and
		$\boldsymbol z(t)\in\mathcal T_m$, $0\le t\le1$,
		depend continuously on $t$, satisfy
		\eqref{bet:finite} for every $t$. If the Bethe eigenvalue
		at $t=0$ is the Perron eigenvalue, then
		\[
		\lambda\bigl(\boldsymbol z(t),e^{-nH(t)}\bigr)
		=\Lambda_{n,m}\bigl(e^{-nH(t)}\bigr),
		\qquad 0\le t\le1.
		\]
	\end{proposition}
\end{minipage}\par\medskip

\begin{proof}
We check the conventions of the twisted algebraic Bethe ansatz
in \cite[\S3]{KMST}. Take the trigonometric $R$-matrix with weights
$\sinh(u+\eta),\sinh u,\sinh\eta$, where $\eta=i\alpha$,
normalize by $\sinh\eta$, and use the auxiliary twist
$\operatorname{diag}(1,T)$. At $u_*=\eta$ all six weights are one,
so the transfer matrix has the spectrum of $M_{n,m}(T)$
(the two matrices use opposite input--output indexing). Its vacuum
functions and Bethe rapidities in these conventions are
\[
 a(u)=\left(\frac{\sinh(u+\eta)}{\sinh\eta}\right)^n,
 \qquad d(u)=\left(\frac{\sinh u}{\sinh\eta}\right)^n,
 \qquad u_j=u_*+z_j/2.
\]
Since $a(u_*)=d(u_*)=1$, the formal eigenvalue formula of
\cite[Eq.~(3.3)]{KMST} at $u_*$ gives \eqref{bet:eigen}.
The algebraic Bethe equations \cite[Eq.~(3.4)]{KMST} are
\begin{equation}\label{bet:aba-equations}
 \frac{a(u_j)}{d(u_j)}\prod_{k\ne j}
 \frac{\sinh(u_k-u_j+\eta)}{\sinh(u_k-u_j-\eta)}=T.
\end{equation}
To relate these to \eqref{bet:finite}, use $3\alpha=\pi$ and
\eqref{bet:momentum} to obtain
\[
 \frac{a(u_j)}{d(u_j)}=e^{inp(z_j)},\qquad
 \frac{\sinh(u_k-u_j+\eta)}{\sinh(u_k-u_j-\eta)}
 =-e^{ip(z_j-z_k)}.
\]
Thus the left-hand side of \eqref{bet:aba-equations} is
$(-1)^{m-1}e^{i\mathcal B_j(\boldsymbol z)}$ (the term with $k=j$
in the Bethe map is zero). By \eqref{bet:finite} this equals
$(-1)^{m-1}(-1)^{m-1}e^{-nH}=T$.

One possible way to prove the nonvanishing of the homogeneous Bethe vector would be
the Gaudin--Korepin norm formula \cite{Korepin}. We use another, slightly simpler route via the deformation and the results of Tarasov-Varchenko \cite{TarasovVarchenko95}.
The idea is to deform the homogeneous solution to one for which
nonvanishing is known, and then pass to the limit at the level of
eigenvalues, rather than at the level of eigenvectors.
Replace the local $R$-matrices by $R(u-\xi_r)$, $1\le r\le n$,
and the twist by $\widetilde T$ near $T$. The vacuum functions become
products of the corresponding shifted factors.
At the homogeneous solution, all vacuum and scattering factors in
\eqref{bet:aba-equations} are nonzero: their possible zeros would
require $|\operatorname{Im}z_j|$ or
$|\operatorname{Im}(z_j-z_k)|$ to be at least $2\alpha>\pi/2$.
Moreover, Lemma~\ref{bet:gaudin} gives distinct roots and excludes
$z_j=0$, so the eigenvalue denominators $\sinh(z_j/2)$ are also nonzero.
We can therefore take local logarithms of the perturbed Bethe equations.
At the homogeneous solution their Jacobian with respect to the $u_j$
is $2i\mathcal G(\boldsymbol z)$, since $z_j=2(u_j-u_*)$
and the logarithm of the left-hand side of \eqref{bet:aba-equations}
differs from $i\mathcal B_j$ by a locally constant term.
By Lemma~\ref{bet:gaudin} this Jacobian is invertible. The holomorphic
implicit function theorem gives a family of solutions depending
holomorphically on $(\boldsymbol\xi,\widetilde T)$ near
$(\boldsymbol0,T)$, with the original solution at $(\boldsymbol0,T)$.
All the above nonvanishing and distinctness conditions persist
in a sufficiently small neighborhood.

We can now apply \cite[Thms.~4.1 and 5.1]{TarasovVarchenko95}.
With $q=e^\eta$, $t_j=e^{2u_j}$, $Z_r=q^{-1}e^{2\xi_r}$ and
$\kappa=\widetilde T$, our algebraic equations are their (4.2) with
highest weights $1/2$. In their Section~4 the local matrix at
$e^{2u}$ is our normalized $R(u-\xi_r)$ multiplied by
$2q^{-1/2}e^{u+\xi_r}\sinh\eta$ and conjugated on the quantum factor
by $\operatorname{diag}(1,q^{1/2}e^{u-\xi_r})$. Their eigenvalue formula (4.3) has the
corresponding scalar normalization.
The conditions for an admissible off-diagonal solution in their
terminology are that the $t_j$ are nonzero and pairwise distinct,
$t_j\ne q^{\pm1}Z_r$, and $t_j\ne q^2t_k$ for $j\ne k$.
At the homogeneous point these follow from the strip conditions and
the distinctness of the roots, and hence hold for the continued
solution near that point.
Since $q^2$ has order three, the two-dimensional local modules are
restricted, and their Theorem~5.1 applies when the $Z_rq^{\pm1}$
are pairwise distinct and $\widetilde T$ is generic. Such parameters
can be chosen arbitrarily close to $(\boldsymbol0,T)$: the separation
conditions exclude only finitely many equalities among the
inhomogeneity parameters, and the twist can also be perturbed.
For these parameters Theorem~5.1 ensures that the corresponding Bethe
vector is nonzero, and Theorem~4.1 then gives the formal eigenvalue
as an actual eigenvalue of the perturbed transfer matrix in the
$m$-particle sector. Both the perturbed matrix and the eigenvalue
formula at $u_*$ depend continuously on the parameters in our
neighborhood. Passing to the limit in the characteristic polynomial
identity proves that \eqref{bet:eigen} is an eigenvalue of the
original homogeneous matrix, without needing any information about
the limit of the Bethe vectors.

For the second assertion, write $T(t)=e^{-nH(t)}$ and
$\lambda(t)=\lambda(\boldsymbol z(t),T(t))$. By the first part of the
proof, $\lambda(t)$ is an eigenvalue of $M_{n,m}(T(t))$ for every $t$.
Both $\lambda(t)$ and $\Lambda_{n,m}(T(t))$ are continuous in $t$;
for the former this follows from \eqref{bet:eigen} and the absence
of zero roots, and for the latter from continuity of the spectral
radius. By assumption they coincide at $t=0$.
The set of $t\in[0,1]$ at which they coincide is closed by continuity.
It is also open in $[0,1]$: at any point of coincidence, the Perron
eigenvalue is algebraically simple. A sufficiently small disk around
this eigenvalue contains exactly one eigenvalue, counted with
algebraic multiplicity, for all nearby values of $t$, by continuity
of the roots of the characteristic polynomial. Both continuous
eigenvalues lie in this disk and must therefore coincide.
Therefore, the two eigenvalues coincide everywhere.
\end{proof}

\subsection{Bethe root densities and endpoint identities}

The identity \eqref{bet:momentum-derivative} connects the Bethe equations with
the Fredholm analysis of Sections~\ref{an:section}--\ref{an:differential}.
The operator
\(D_B=(\mathrm{Id}-K_B)^{-1}\) from
Definition~\ref{an:definitions} is called the \emph{dressing operator} in
the Bethe ansatz literature. Its Neumann series of positive operators and
symmetry were established in Lemma~\ref{an:invertibility}.

To motivate the appearance of a continuum equation, consider a solution
$\boldsymbol z$ of \eqref{bet:finite} and its normalized counting function
\[
 \Xi_n(z)=p(z)+\frac1n\sum_{k=0}^{m-1}p(z-z_k).
\]
At the roots, the values of $\Xi_n$ have successive real parts spaced by
$2\pi/n$ and constant imaginary part $H$. By
\eqref{bet:momentum-derivative},
\[
 \frac{1}{2\pi}\Xi_n'(z)
 =k(z)+\frac1n\sum_{k=0}^{m-1}k(z-z_k).
\]
If the empirical root measure $n^{-1}\sum_k\delta_{z_k}$ converges to a
measure $R(\xi)\,d\xi$ on an oriented contour $\Gamma$, the spacing of the
counting function suggests that its limiting derivative divided by
$2\pi$ is precisely $R$ along $\Gamma$. This leads formally to the
continuum Bethe equation
\[
 R(z)=k(z)+\int_\Gamma k(z-\xi)R(\xi)\,d\xi,
 \qquad z\in\Gamma.
\]
Our approach is to solve this equation first on the horizontal segment
$[-B,B]+iv$, with $R(t+iv)=U_v(t)$, and then to construct the actual
Bethe contour with the same endpoints in
Section~\ref{bet:counting-subsection}, where the deformation of the
integration contour is justified. 

At $v=0$, the candidate limiting Bethe root density introduced below
satisfies
\[
U_0(t)-\int_{-B}^{B}k(t-s)U_0(s)\,ds=k(t).
\]
This is the usual continuum Bethe equation in our
normalization. Indeed, it agrees with
\cite[Eq.~(15) and Appendix~A.1]{DCKKMT}
at $\Delta=1/2$, after setting
$q=B/2$ and $\rho(\lambda\mid q)=2U_0(2\lambda)$.
The corresponding density constraint is
\cite[Eq.~(16)]{DCKKMT}.

\begin{definition}[Root density and particle density]\label{bet:densitydef}
For \(B>0\) and real \(|v|<2\alpha\), set
\begin{align}
 U_v(t)&=(D_B[k(\,\cdot+iv)])(t),\notag\\
 R_v(z)&=k(z)+\int_{-B}^B k(z-t-iv)U_v(t)\,dt,
                                      \label{bet:R}\\
 \sigma(B,v)&=\int_{-B}^B U_v(t)\,dt.\notag
\end{align}
The function \(R_v\) is holomorphic on
\[
 \Omega_v=\{z\in\mathbb C:
       |\operatorname{Im}z|<2\alpha,\quad
       |\operatorname{Im}z-v|<2\alpha\}.
\]
This domain contains the segment \([-B,B]+iv\) and, for
\(-\alpha\le v\le0\), the rectangle \([-B,B]+i[v,0]\).
The function $U_v$ solves the integral equation on the real interval
$[-B,B]$,
\[
 U_v(t)-\int_{-B}^B k(t-u)U_v(u)\,du=k(t+iv).
\]
In view of this equation, $R_v$ is the holomorphic extension of the
function $t+iv\mapsto U_v(t)$ from the shifted interval to $\Omega_v$.
The operator \(D_B\), and therefore \(U_v\) and \(R_v\),
depend on \(B\), even when that dependence is suppressed in
notation.

The quantity $\sigma$ is the total mass of $R_v(z)\,dz$ along the
horizontal segment oriented from left to right. When $v\ne0$, $U_v$ is
in general complex-valued; the positive root measure on the actual
Bethe contour will be constructed in Section~\ref{bet:counting-subsection}.
For $-\alpha\le v\le0$, $\sigma$ will be identified with the limiting
\emph{particle density} $m/n$ (the density of occupied vertical edges,
normalized per lattice site rather than per root); see
Theorem~\ref{bet:contour-prop} and Proposition~\ref{bet:exactroots}. Slightly prematurely, we will already refer to it as a density. 
We use the same analytic formula on the larger strip for the shifted
arguments below.
\end{definition}

\begin{lemma}[Resolvent symmetries and endpoint derivatives]
\label{bet:densityidentities}
The function $\sigma(B,v)$ from Definition~\ref{bet:densitydef} is real and even in
\(v\). More precisely, we have
\[
 U_v(-t)=\overline{U_v(t)},\qquad
 R_v(t+iv)=U_v(t)\quad(-B\le t\le B).
\]
The density is related to the function $\mathcal P$ of
Section~\ref{an:section} by
\begin{equation}\label{bet:sigma}
 \sigma(B,v)=\mathcal P(B,v-\alpha)+\mathcal P(B,v+\alpha).
\end{equation}
Moreover, with \(Z=(D_B1)(B)>0\),
\begin{equation}\label{bet:sigdiff}
 \sigma_B(B,v)=2Z\operatorname{Re}U_v(B),\qquad
 \sigma_v(B,v)=-2Z\operatorname{Im}U_v(B).
\end{equation}
After the change of variables \(t=Bx\), the maps
\((B,v,x)\mapsto U_v(Bx)\) and \((B,v)\mapsto\sigma(B,v)\)
are real analytic locally for \(B>0\), \(|v|<2\alpha\),
and \(-1\le x\le1\).  They admit local analytic extensions
across \(B=0\), with \(\sigma(0,v)=0\).
\end{lemma}
\begin{proof}
The resolvent commutes with reflection and with complex
conjugation, because \(k\) is real and even.  As
\(k(-t+iv)=\overline{k(t+iv)}\), the assertion for \(U_v\)
follows.  Integrating over the centered interval shows that
\(\sigma\) is real and even.  The integral equation
\((\mathrm{Id}-K_B)U_v=k(\cdot+iv)\) evaluated at \(t\) gives
\(R_v(t+iv)=U_v(t)\).

For the identity \eqref{bet:sigma}, the elementary
kernel identity
\[
 k(t+iv)=\ell(t+i(v-\alpha))+\ell(t+i(v+\alpha)),
\]
combined with the bilinear symmetry of \(D_B\) and
Lemma~\ref{an:invertibility}, gives
\[
 \sigma=\langle 1,D_Bk(\cdot+iv)\rangle
    =\langle D_B1,k(\cdot+iv)\rangle
    =\mathcal P(B,v-\alpha)+\mathcal P(B,v+\alpha).
\]
All arguments of \(\mathcal P\) lie in the strip covered by
Lemma~\ref{an:regularity}.
To obtain the derivatives, apply the general shifted-pairing rule
\eqref{an:shifted-pairing} to $f=\one$ and $g=k$, using
$\sigma=\langle 1,D_B k(\cdot+iv)\rangle$. Since $h_B$ is even,
$h_B(\pm B)=Z$, and the symmetry of $U_v$ gives
\[
 \begin{aligned}
 d\sigma
 &=ZU_v(B)(dB+i\,dv)+ZU_v(-B)(dB-i\,dv)\\
 &=2Z\operatorname{Re}\{U_v(B)(dB+i\,dv)\}.
 \end{aligned}
\]
Comparing the coefficients of $dB$ and $dv$ yields \eqref{bet:sigdiff}.
Analyticity of $U_v(Bx)$ on the
indicated neighborhoods, including across $B=0$, follows directly from
Lemma~\ref{an:regularity} with source $k$; integrating after rescaling
gives the analyticity of $\sigma$ and $\sigma(0,v)=0$.
\end{proof}

\begin{corollary}[Inverting the density constraint]\label{bet:filling-inverse}
For $-\alpha\le v\le0$, the map $B\mapsto\sigma(B,v)$ increases
strictly from zero to $1/2$. Thus for $0<s<1/2$ there is a unique
$B=b(s,v)>0$ with $\sigma(B,v)=s$. The inverse is locally real
analytic, including at $v=-\alpha,0$, and $b$ is bounded above and
away from zero on compact subsets of $(0,1/2)\times[-\alpha,0]$.
\end{corollary}
\begin{proof}
By \eqref{bet:momentum-derivative}, $\operatorname{Re}k(x+iv)>0$
for $|v|\le\alpha$. The Neumann series of positive operators gives
\[
 \operatorname{Re}U_v(t)=D_B[\operatorname{Re}k(\cdot+iv)](t)>0,
\]
so $\sigma_B>0$ by \eqref{bet:sigdiff}. At $B=0$ the particle density
vanishes. For fixed real $t$, each $K_B^j1(t)$ tends to $3^{-j}$
as $B\to\infty$. The bound $K_B^j1\le3^{-j}$ then gives
$h_B(t)\to3/2$. By the symmetry of $D_B$,
\[
 \lim_{B\to\infty}\sigma(B,v)
 =\lim_{B\to\infty}\int_{-B}^Bh_B(t)k(t+iv)\,dt
 =\frac32\int_{\mathbb R}k(t+iv)\,dt=\frac12.
\]
Here the contour shift uses the holomorphy and exponential decay of
$k$ on $|\operatorname{Im}z|\le\alpha$, and
$\int_{\mathbb R}k=1/3$ by Lemma~\ref{an:invertibility}.
Dominated convergence is uniform in $v$ since the shifted kernels
have a common integrable majorant (for example,
$|k(t+iv)|\le\sqrt3/[2\pi(1+\cosh t)]$).
The inverse function assertion follows from $\sigma_B>0$ and
Lemma~\ref{bet:densityidentities}; compactness gives the bounds on $b$.
\end{proof}

Recall the notation $h_B=D_B\one$ and $Z(B)=h_B(B)$ from
\eqref{an:rho-resolvent}. We call $h_B$ the \textit{dressed charge function}
and $Z$ its \textit{endpoint value}. While $U_v$ describes the root
density, the endpoint of the dressed momentum determines the associated
field. We normalize its imaginary part by $Z(B)$: this leads to a
simple differential identity below, and the resulting quantity $J$ will
be identified with the horizontal field of the limiting Bethe contour
in Section~\ref{bet:counting-subsection}. For $B>0$ and $|v|<2\alpha$, set
\[
 M_v(B)=(D_Bp(\cdot+iv))(B),\qquad
 J(B,v)=\frac{\operatorname{Im}M_v(B)}{Z(B)},
\]
where $p$ is the momentum of Definition~\ref{bet:mapdef}. By
Lemma~\ref{an:regularity}, these quantities extend real analytically
across $B=0$, with
\begin{equation}\label{ent:boundary-moments}
 Z(0)=1,\qquad M_v(0)=p(iv),\qquad
 \sigma(0,v)=0,\qquad J(0,v)=\operatorname{Im}p(iv).
\end{equation}
Related identities for the differentiation of
dressed functions and expressions in terms of their endpoint values appear in
\cite[\S III and Appendix~A]{NohKim96}; see also
\cite[\S3.4, Lemmas~3.9--3.12, Prop.~3.13]{KeatingReshetikhinSridhar22}
for the corresponding endpoint differentiation and second-variation
formulas.

\begin{lemma}[Endpoint identities]\label{ent:endpointmoments}
For $B>0$ and $|v|<2\alpha$ (with $v$ real),
\begin{align}
 Z'&=\rho Z,&
 Z\operatorname{Re}M_v&=\pi\sigma(B,v),\label{ent:MV}\\
 d\sigma(B,v)&=2Z\operatorname{Re}\{U_v(B)(dB+i\,dv)\},&
 dJ(B,v)&=\frac{2\pi}{Z}\operatorname{Im}\{U_v(B)(dB+i\,dv)\}.
 \label{ent:J}
\end{align}
The differentials are in $(B,v)$, and all identities extend to
$B=0$. The particle density $\sigma$ is even and $J$ is odd in $v$.
\end{lemma}

\begin{proof}
Reflection and conjugation symmetry give
$(D_Bp(\cdot+iv))(-B)=-\overline{M_v}$ and
$M_{-v}=\overline{M_v}$, so $J$ is odd. The assertions about
$\sigma$ are those of Lemma~\ref{bet:densityidentities}.
Taking $f=p$ in the general endpoint identity \eqref{an:general-evolution}
and using $p'=2\pi k$ gives
\[
 dM_v=-\rho\overline{M_v}\,dB+2\pi U_v(B)(dB+i\,dv).
\]
Here $Z'=\rho Z$ was already proved in Lemma~\ref{an:endpoint-system}.
Taking the real part of this differential and using the product rule,
we obtain
\[
 \begin{aligned}
 d(Z\operatorname{Re}M_v)
 &=\rho Z\operatorname{Re}M_v\,dB
   -\rho Z\operatorname{Re}M_v\,dB\\
 &\quad+2\pi Z\operatorname{Re}\{U_v(B)(dB+i\,dv)\}\\
 &=\pi\,d\sigma,
 \end{aligned}
\]
where the last equality is \eqref{bet:sigdiff} in differential form.
Thus $Z\operatorname{Re}M_v-\pi\sigma$ is constant as a function of $B$
for fixed $v$. Both terms vanish at $B=0$, by
\eqref{ent:boundary-moments} and the fact that $p(iv)$ is purely
imaginary. This proves \eqref{ent:MV}.

For the imaginary part, the quotient rule gives
\[
 d\left(\frac{M_v}{Z}\right)
 =-\frac{\rho}{Z}(\overline{M_v}+M_v)\,dB
   +\frac{2\pi}{Z}U_v(B)(dB+i\,dv).
\]
The first term on the right is real, which explains the normalization
by $Z$ in the definition of $J$. Taking imaginary parts gives the
formula for $dJ$ in \eqref{ent:J}; the formula for $d\sigma$ is
\eqref{bet:sigdiff} in differential form. Analyticity gives the extension
to $B=0$.
\end{proof}

Combining the two differential identities in \eqref{ent:J}, we obtain
\[
 dJ=\frac{\pi}{Z^2}(-\sigma_v\,dB+\sigma_B\,dv)
    =\omega(B)(-\sigma_v\,dB+\sigma_B\,dv).
\]
Thus $\sigma$ and $J$ satisfy a weighted conjugacy relation with
precisely the conductivity $\omega$ introduced in
\eqref{an:conductivity}. In Section~\ref{ent:planes} this relation
gives the conjugate differentials needed for the final calibration.
Also, the endpoint identities may be summarized as
\[
 M_v(B)=\frac{\pi}{Z(B)}\sigma(B,v)+iZ(B)J(B,v).
\]

In particular, the two real variables $(s,h)=(\sigma(B,v),J(B,v))$
are local real-analytic coordinates for $B>0$, $-\alpha<v<0$.
Indeed, \eqref{ent:J} yields
\begin{equation}\label{bet:field-jacobian}
 \det\frac{\partial(\sigma,J)}{\partial(B,v)}
 =4\pi|U_v(B)|^2>0,
\end{equation}
where the positivity follows from the proof of
Corollary~\ref{bet:filling-inverse}. We will use these coordinates in
Section~\ref{ent:planes}.

\subsection{The counting function and the limiting Bethe root contour}
\label{bet:counting-subsection}

The classical description of complex Bethe contours uses a counting
function with constant imaginary part along the contour; see
\cite[\S II, Eqs.~(24)--(26)]{NohKim96},
\cite[Appendix~C]{PalamarchukReshetikhin}, and
\cite[\S2.2]{KeatingReshetikhinSridhar22}. Our objective is to construct
such a contour with the same endpoints as the horizontal integration
segment of Definition~\ref{bet:densitydef}, on which $R_v(z)\,dz$ is a
positive measure. The main difficulty is to establish positivity of
$\operatorname{Re}R_v$ away from the segment. We resolve this by
continuation from the real interval at zero field: positivity allows
us to construct the contour, and deformation of the integral equation
onto that contour in turn gives a stronger positivity estimate.

Fix $0<s<1/2$ and $-\alpha\le v\le0$, and let $B=b(s,v)$.
Define the counting function on $\Omega_v$ by
\begin{equation}\label{bet:counting}
 \Xi_{s,v}(z)=p(z)+\int_{-B}^Bp(z-t-iv)U_v(t)\,dt,
 \qquad H(s,v)=\operatorname{Im}\Xi_{s,v}(B+iv).
\end{equation}
The domain $\Omega_v$ was specified in Definition~\ref{bet:densitydef};
it contains $\mathcal R_v=[-B,B]+i[v,0]$ and the real axis.
After the substitution $t=Bx$, the integral is over a fixed interval,
with integrand $B p(z-Bx-iv)U_v(Bx)$. Hence
Lemma~\ref{bet:densityidentities} and the analyticity of $b$ give local
real analyticity in $(s,v)$ (including at the ends of the $v$-interval),
with holomorphic dependence on $z$ in $\Omega_v$. Differentiation in $z$
and the reflection symmetry of $p$ and $U_v$ give
\begin{equation}\label{bet:count-endpoints}
 \Xi'(z)=2\pi R_v(z),\qquad
 \Xi(-\overline z)=-\overline{\Xi(z)},\qquad
 \Xi(\pm B+iv)=\pm\pi s+iH(s,v).
\end{equation}
For the endpoint values we have used
$\Xi(B+iv)-\Xi(-B+iv)=2\pi\int_{-B}^BU_v(t)\,dt=2\pi s$.
It is convenient to introduce the normalized counting function
\[
 F_{s,v}(z)=\Xi_{s,v}(z)-iH(s,v),\qquad
 F_{s,v}(\pm B+iv)=\pm\pi s.
\]
The desired contour is the level set $\operatorname{Im}F_{s,v}=0$
in the rectangle $\mathcal R_v$.

The endpoint identities of Lemma~\ref{ent:endpointmoments}
give the following expression for the horizontal field:
\begin{equation}\label{ent:fieldJ-eq}
 H(s,v)=J(b(s,v),v).
\end{equation}
Indeed, put $W(x)=\operatorname{Im}F_{s,v}(x+iv)$. Then
$W(\pm B)=0$, $W'=2\pi\operatorname{Im}U_v$, and taking imaginary
parts in \eqref{bet:counting} gives
\[
 W(x)=\operatorname{Im}p(x+iv)-H+\frac1{2\pi}\int_{-B}^B
 p(x-t)W'(t)\,dt.
\]
Integrating by parts, with no boundary terms since $W(\pm B)=0$, yields
$(\mathrm{Id}-K_B)W=\operatorname{Im}p(\cdot+iv)-H$.
Application of $D_B$ and evaluation at $B$ gives
$0=\operatorname{Im}M_v-HZ$, proving \eqref{ent:fieldJ-eq}.
Differentiating $\sigma(b(s,v),v)=s$ at fixed $s$ gives
$b_v=-\sigma_v/\sigma_B$. Thus, by \eqref{bet:field-jacobian}
and \eqref{bet:sigdiff},
\begin{equation}\label{bet:Hdiff}
 H_v=J_Bb_v+J_v
 =\frac{\det\partial(\sigma,J)/\partial(B,v)}{\sigma_B}
 =\frac{2\pi|U_v(B)|^2}{Z\operatorname{Re}U_v(B)}>0.
\end{equation}
Since $J$ is odd in $v$, $H(s,0)=0$ and $H(s,v)<0$ for $v<0$.
In particular, at each fixed $s$, the map $v\mapsto H(s,v)$ is a
strictly increasing bijection from $[-\alpha,0]$ onto $[H(s,-\alpha),0]$,
with a locally real-analytic inverse.

\begin{theorem}[The Bethe contour and its quantiles]
\label{bet:contour-prop}
For $0<s<1/2$, $-\alpha\le v\le0$, and $B=b(s,v)$,
\begin{equation}\label{bet:Rpositive}
 \operatorname{Re}R_v(z)\ge\operatorname{Re}k(z)>0,
 \qquad z\in\mathcal R_v.
\end{equation}
For $v<0$, the level set $\operatorname{Im}\Xi(z)=H(s,v)$
in $\mathcal R_v$ is a real-analytic graph
\[
 \Gamma_{s,v}=\{x+iy(x):-B\le x\le B\},\qquad
 y(\pm B)=v,\quad v<y(x)<0\ (|x|<B).
\]
At $v=0$, set $\Gamma_{s,0}=[-B,B]$. There is a unique quantile
parametrization $\zeta=\zeta_{s,v}:[0,1]\to\Gamma_{s,v}$ with
\begin{equation}\label{bet:contour-quantile}
 \Xi(\zeta(t))=\pi s(2t-1)+iH(s,v),\qquad
 \zeta'(t)=\frac{s}{R_v(\zeta(t))}.
\end{equation}
It satisfies $\zeta(0)=-B+iv$, $\zeta(1)=B+iv$ and
$\zeta(1-t)=-\overline{\zeta(t)}$. The differential $R_v(\xi)\,d\xi$
on $\Gamma_{s,v}$, oriented from left to right, defines a positive
measure of total mass $s$, with density $|R_v(\xi)|$ with respect to
arc length. For any $f$ holomorphic on a neighborhood of the closed
region between the contour and the horizontal segment, we have
\[
 s\int_0^1f(\zeta(t))\,dt
 =\int_{\Gamma_{s,v}}f(\xi)R_v(\xi)\,d\xi
 =\int_{-B}^B f(t+iv)U_v(t)\,dt.
\]
In particular, for every $z\in\Omega_v$,
\begin{equation}\label{bet:quantile}
 \Xi(z)=p(z)+s\int_0^1p(z-\zeta(t))\,dt.
\end{equation}
The quantiles are jointly real analytic locally in $(s,v,t)$,
including local extensions at $v=-\alpha,0$ and $t=0,1$.
\end{theorem}

\begin{proof}
\emph{Step 1. Boundary sign on the horizontal segment.}
Write $F=F_{s,v}$. For $v<0$, $\operatorname{Im}k(x+iv)$ is odd and
positive for $x>0$, by the kernel formula
\eqref{bet:momentum-derivative}. The operator $K_B$ preserves odd
functions that are nonnegative on $[0,B]$: for an odd function $g$
and $0\le x\le B$,
\[
 (K_Bg)(x)=\int_0^B\bigl(k(x-t)-k(x+t)\bigr)g(t)\,dt,
\]
and the kernel difference is nonnegative since $k$ is even and
decreasing on the positive half-axis. The Neumann series for $D_B$
therefore gives $\operatorname{Im}U_v(x)>0$ for $0<x\le B$, with
strict positivity coming from the zeroth term of the series. The
imaginary part of $F(x+iv)$ is even in $x$, has derivative
$2\pi\operatorname{Im}U_v(x)$, and vanishes at $x=\pm B$. Hence
\begin{equation}\label{bet:bottom-sign}
 \operatorname{Im}F(x+iv)<0\quad(-B<x<B),\qquad
 \operatorname{Im}F(\pm B+iv)=0.
\end{equation}

\emph{Step 2. Variation of the counting function and the sign on the real axis.}
To obtain the opposite sign on the real axis, we compare $F_{s,v}$
with $F_{s,0}$, which is real there. We first calculate the variation
of $F_{s,v}$ with respect to $v$ at fixed particle density $s$ and
fixed spatial argument $z$. This is a moving-endpoint calculation of
the type in \cite[\S III, Eqs.~(48)--(51), and Appendix~A]{NohKim96} and
\cite[\S3.3, Eqs.~(3.6)--(3.8), Lemmas~3.4 and~3.6]{KeatingReshetikhinSridhar22}.
Put $V(z)=\partial_v F_{s,v}(z)$, and write
$a_\pm(v)=\pm b(s,v)+iv$ for the endpoints of the oriented segment
$I_v=[a_-(v),a_+(v)]$. The endpoint values $F(a_\pm)=\pm\pi s$
are constant as $v$ varies, so the chain rule gives
\[
 V(a_\pm)+F'(a_\pm)a_\pm'=0.
\]
Here $F'$ denotes the spatial derivative and $a_\pm'$ the derivative
with respect to $v$. For any fixed test function $f$ holomorphic on
a neighborhood of the segment, Leibniz's rule and $2\pi R_v=F'$
give
\[
 \begin{aligned}
 2\pi\frac{d}{dv}\int_{I_v} f(\xi)R_v(\xi)\,d\xi
 &=f(a_+)F'(a_+)a_+'-f(a_-)F'(a_-)a_-'\\
 &\quad+\int_{I_v}f(\xi)V'(\xi)\,d\xi\\
 &=-\int_{I_v} f'(\xi)V(\xi)\,d\xi.
 \end{aligned}
\]
In the last line, integration by parts combines the boundary terms
into $f(a_+)\bigl(V(a_+)+F'(a_+)a_+'\bigr)$ minus the analogous
expression at $a_-$, both zero. The cancellation is thus a consequence
of keeping the particle density fixed, not of keeping the endpoints
fixed.

Applying this identity with $f(\xi)=p(z-\xi)$ to
\eqref{bet:counting}, and using $F=\Xi-iH$, gives
\[
 V(z)=-iH_v+\int_{I_v} k(z-\xi)V(\xi)\,d\xi.
\]
On writing $z=x+iv$ with $x\in[-B,B]$, the restriction of this
equation to the segment is precisely the equation with operator
$\mathrm{Id}-K_B$ and constant source $-iH_v$. Hence
$V(x+iv)=-iH_v h_B(x)$. Substituting back yields
\[
 \partial_vF(z)=-iH_v Z_v(z),\qquad
 Z_v(z)=1+\int_{-B}^B k(z-t-iv)h_B(t)\,dt.
\]
The function $Z_v$ is the holomorphic extension to $\Omega_v$ of
the shifted dressed charge function: $Z_v(x+iv)=h_B(x)$ for
$x\in[-B,B]$. In particular, $Z_v(\pm B+iv)=Z(B)$. It governs the
response of the normalized counting function to a variation of the
horizontal field at fixed particle density.

For real $x$, $\operatorname{Re}Z_v(x)\ge1$ since $h_B>0$ and
$\operatorname{Re}k(x-t-iv)>0$. As $F$ is real on the real axis
at $v=0$, integration at fixed $s,x$, using \eqref{bet:Hdiff}, gives
\begin{equation}\label{bet:top-sign}
 \operatorname{Im}F_{s,v}(x)=\int_v^0 H_u(s,u)
              \operatorname{Re}Z_u(x)\,du>0\qquad (v<0).
\end{equation}
Here $H_u$ denotes the derivative in the second variable; the real
axis belongs to every $\Omega_u$, regardless of the moving endpoints.
Both boundary signs have thus been established without assuming
positivity of $\operatorname{Re}R_v$ in the rectangle or the existence
of the contour.

\emph{Step 3. Construction of the contour under the positivity assumption.}
Suppose for the moment that $\operatorname{Re}R_v>0$ on
$\mathcal R_v$. Then
$\partial_y\operatorname{Im}F(x+iy)=2\pi\operatorname{Re}R_v(x+iy)>0$.
For $v<0$, the boundary signs show that each vertical segment with
$-B<x<B$ contains exactly one point where $\operatorname{Im}F=0$,
with imaginary part strictly between $v$ and $0$. At $x=\pm B$ the
unique such point is the lower endpoint. The strict positivity of the
vertical derivative allows us to apply the analytic implicit function
theorem, including at the endpoints, giving the asserted analytic graph.
At $v=0$ we use the real interval, with $R_0(x)=U_0(x)>0$.

In either case $\Xi$ is injective on the convex rectangle: for $z\ne w$
the real part of $(\Xi(z)-\Xi(w))/(z-w)$ is positive by integrating
$\Xi'$ along the segment joining $w$ to $z$. Thus along the graph
$\operatorname{Re}\Xi$ increases strictly from $-\pi s$ to $\pi s$.
Its inverse gives the quantile parametrization
\eqref{bet:contour-quantile}. The reflection symmetry of $F$ in
\eqref{bet:count-endpoints} (with the constant $iH$ subtracted) gives
$F(-\overline{\zeta(t)})=\pi s(2(1-t)-1)$, proving the asserted
symmetry of the quantiles by uniqueness. Moreover,
$R_v(\zeta(t))\zeta'(t)\,dt=s\,dt$, which proves the positivity and
mass of the contour measure, and its asserted arc-length density.
For $f$ holomorphic on a neighborhood of the region between the curves,
Cauchy's theorem and $R_v(t+iv)=U_v(t)$ give
\[
 \int_{\Gamma_{s,v}}f(\xi)R_v(\xi)\,d\xi
 =\int_{-B}^B f(t+iv)U_v(t)\,dt.
\]
This applies to $f(\xi)=p(z-\xi)$ for every $z\in\Omega_v$: as
$\xi$ varies between the contour and the horizontal segment,
$\operatorname{Im}(z-\xi)$ lies between $\operatorname{Im}z$ and
$\operatorname{Im}z-v$, both in $(-2\alpha,2\alpha)$. This proves
\eqref{bet:quantile} under the conditional positivity assumption.

\emph{Step 4. Positivity by continuation.} Fix $s$ and let $A$ be the set of
$v\in[-\alpha,0]$ such that $\operatorname{Re}R_v>0$ everywhere
on $\mathcal R_v$. It contains $0$. The rectangles are parametrized
by $z_v(x,\lambda)=b(s,v)x+i\lambda v$ for
$(x,\lambda)\in[-1,1]\times[0,1]$. Thus the minimum of
$\operatorname{Re}R_v(z_v(x,\lambda))$ over this fixed compact rectangle
is continuous in $v$, even when $v=0$, proving that $A$ is relatively
open.

For $v\in A$, differentiating \eqref{bet:quantile} gives
\[
 R_v(z)=k(z)+s\int_0^1 k(z-\zeta(t))\,dt.
\]
The advantage of this representation over \eqref{bet:R} is that the
complex differential on the horizontal segment has been replaced by
the positive measure on the Bethe contour, expressed here as $s\,dt$.
For $z\in\mathcal R_v$, the imaginary parts of $z$ and
$z-\zeta(t)$ have modulus at most $\alpha$. Positivity of the real part
of the bare kernel therefore gives the stronger bound
\eqref{bet:Rpositive} on $A$.

If $v_j\in A$ converges to $v_*$, we may pass to the limit in
$\operatorname{Re}R_{v_j}(z_{v_j}(x,\lambda))\ge
\operatorname{Re}k(z_{v_j}(x,\lambda))$ for each $(x,\lambda)$.
The resulting bound on $\mathcal R_{v_*}$ is strictly positive, so
$v_*\in A$. This uses continuity of the resolvent functions, not
convergence of the contours. Thus $A$ is also relatively closed,
and connectedness proves positivity and the contour construction
throughout the interval. For $s$ in any compact subset of $(0,1/2)$,
Corollary~\ref{bet:filling-inverse} gives a common upper bound $B_*$
on $b(s,v)$. The minimum of $\operatorname{Re}k(z)$ over
$[-B_*,B_*]+i[-\alpha,0]$ is positive, so the lower bound in
\eqref{bet:Rpositive} is uniform on these parameter sets.

\emph{Step 5. Joint analyticity of the quantiles.}
The implicit equation $\Xi_{s,v}(z)=\pi s(2t-1)+iH(s,v)$
has real Jacobian determinant $|\Xi'(z)|^2>0$ in the two real
coordinates of $z$. The analytic implicit function theorem gives
joint local analyticity, also at the parameter endpoints. To see
that its local solutions agree with the chosen quantiles, note that
any limit of quantiles as the parameters converge belongs to the
limiting rectangle and satisfies the same equation; uniqueness there
forces convergence to its quantile. This proves the assertion also
when $v=0$ and the rectangle degenerates.
\end{proof}

\section{The thermodynamic pressure and slope entropy}
\label{tor:pressure-section}

In this section we pass from the continuum Bethe contour of
Theorem~\ref{bet:contour-prop} to solutions of the finite-volume Bethe equations,
compute the Perron eigenvalue, and identify its limiting
pressure with a partial Legendre transform of the slope
entropy. This gives the
entropy bound needed in Section~\ref{ent:planes} to construct
supporting planes.

\subsection{Existence and quantitative condensation of Bethe roots}

The quantile parametrization constructed in Theorem~\ref{bet:contour-prop}
provides a natural approximation to the finite-volume Bethe roots: the
quantiles satisfy the logarithmic Bethe equations up to an
error which we will be able to control. This argument
extends the study of real-root condensation in
\cite[Thms.~2.1--2.3]{DorlasSamsonov09}, \cite{Kozlowski18}, and
\cite[\S2, Eq.~(25), Lemma~9 and Thm.~3]{DCKKMT} to the complex contours
constructed above. To identify the corresponding eigenvalue, we will analytically
continue the known real-root solution at zero field.

\begin{proposition}[Existence and quantitative condensation of Bethe roots]\label{bet:exactroots}
Let $K\Subset(0,1/2)$. For even $n,m$ with $n$ sufficiently large and
$s=m/n\in K$, and every $v\in[-\alpha,0]$, the system
\eqref{bet:finite} with $H=H(s,v)$ has a unique solution
$\boldsymbol z\in\mathcal T_m$. Let
\[
 t_j=\frac{j+1/2}{m},\qquad z_j^0=\zeta_{s,v}(t_j),
 \qquad 0\le j<m,
\]
be the midpoint quantiles of the normalized contour measure from
Theorem~\ref{bet:contour-prop}. Then, uniformly in the stated parameters,
\begin{equation}\label{bet:rooterror}
 \|\boldsymbol z-\boldsymbol z^0\|_2
                 \le \frac{C_K}{n\sqrt m},
\end{equation}
where $\|\cdot\|_2$ denotes the Euclidean norm. In particular, for every
Lipschitz function $f$ on a set containing the contour $\Gamma_{s,v}$
and the finite-volume roots,
\begin{equation}\label{bet:condensation}
 \frac1n\sum_{j=0}^{m-1}f(z_j)
 =s\int_0^1f(\zeta_{s,v}(t))\,dt
     +O_K\bigl(\operatorname{Lip}(f)/n\bigr).
\end{equation}
For fixed $n,m$, the solution is locally real analytic in $v$, including
at the endpoints of $[-\alpha,0]$, and is real at $v=0$. Its eigenvalue
in \eqref{bet:eigen} is $\Lambda_{n,m}(e^{-nH(s,v)})$.
\end{proposition}

\begin{proof}
Uniqueness follows from Lemma~\ref{bet:gaudin}, which establishes
injectivity of the Bethe map on $\mathcal T_m$. It remains to construct the solution, establish the
quantitative bounds, and identify its eigenvalue.

\emph{Step 1. The error at the midpoint quantiles.}
Write $\zeta=\zeta_{s,v}$, $B=b(s,v)$, and
$q_j=\pi(2j+1-m)+inH(s,v)$. By the choice of $t_j$ and
\eqref{bet:contour-quantile}, $n\Xi(z_j^0)=q_j$. Since $ns=m$,
the continuum Bethe equation \eqref{bet:quantile} gives
\[
 \mathcal B_j(\boldsymbol z^0)-q_j
 =\sum_{k=0}^{m-1}p(z_j^0-z_k^0)
       -m\int_0^1p(z_j^0-\zeta(t))\,dt.
\]
Thus the residual in each equation is $m$ times the error of the midpoint approximation to the integral. By Corollary~\ref{bet:filling-inverse}, $B$ stays
in a compact subset of $(0,\infty)$, and the contour lies in
$[-B,B]+i[v,0]$. The first two $t$-derivatives of $\zeta$ are uniformly
bounded by Theorem~\ref{bet:contour-prop} and compactness of the
parameter set. The arguments of $p$ lie in $[-2B,2B]+i[-\alpha,\alpha]$,
so the integrands have uniformly bounded second derivatives in $t$.
The midpoint rule gives an $O_K(m^{-2})$ error for the integral, and hence
\[
 \max_j|\mathcal B_j(\boldsymbol z^0)-q_j|=O_K(m^{-1}),
 \qquad
 \|\mathcal B(\boldsymbol z^0)-\boldsymbol q\|_2=O_K(m^{-1/2}).
\]

\emph{Step 2. Correction to an exact solution.}
Choose $r>0$ with $\alpha+2r<\pi/2$, and let $\mathcal D$ be the
closed Euclidean ball of radius $r$ about $\boldsymbol z^0$.
A perturbation of norm at most $r$ changes each coordinate by at most
$r$ and each coordinate difference by at most $2r$. Consequently,
$\mathcal D\subset\mathcal T_m$, and the coordinates and their differences
on $\mathcal D$ range over a fixed compact subset of
$\{|\operatorname{Im}z|<\pi/2\}$. In particular,
$\operatorname{Re}p'(w_j)\ge c_K>0$ for every
$\boldsymbol w\in\mathcal D$. The first sum in \eqref{bet:monotone}
therefore gives the uniform bound
\[
 \operatorname{Re}\sum_j\overline{d_j}(\mathcal G(\boldsymbol w)d)_j
 \ge nc_K\|d\|_2^2,\qquad \boldsymbol w\in\mathcal D.
\]
Integrating this inequality along a segment in the ball and applying
Cauchy--Schwarz yields
\[
 \|\mathcal B(\boldsymbol w)-\mathcal B(\widetilde{\boldsymbol w})\|_2
 \ge nc_K\|\boldsymbol w-\widetilde{\boldsymbol w}\|_2,
 \qquad \boldsymbol w,\widetilde{\boldsymbol w}\in\mathcal D.
\]
In particular, once an exact solution in the ball is found, the
last inequality bounds its displacement from $\boldsymbol z^0$
by the residual divided by $nc_K$.

To prove existence, set $F=\mathcal B-\boldsymbol q$. On
$\partial\mathcal D$, the preceding inequality gives
\[
 \|F(\boldsymbol w)\|_2\ge nc_Kr-\|F(\boldsymbol z^0)\|_2
 >\|F(\boldsymbol z^0)\|_2
\]
for sufficiently large $n$, uniformly in the stated parameters, by
Step~1. Hence $\|F\|_2^2$ attains its minimum on $\mathcal D$ at an
interior point $\boldsymbol w_*$. Since
$DF(\boldsymbol w_*)=\mathcal G(\boldsymbol w_*)$ is invertible by
Lemma~\ref{bet:gaudin}, the derivative of $\|F\|_2^2$ in the direction
$\mathcal G(\boldsymbol w_*)^{-1}F(\boldsymbol w_*)$ is
$2\|F(\boldsymbol w_*)\|_2^2$ and must vanish. Thus
$\boldsymbol z=\boldsymbol w_*$ is an exact solution, and
\[
 \|\boldsymbol z-\boldsymbol z^0\|_2
 \le \frac{\|F(\boldsymbol z^0)\|_2}{nc_K}
 =O_K\bigl(1/(n\sqrt m)\bigr),
\]
which is \eqref{bet:rooterror}.

\emph{Step 3. Condensation.}
By Cauchy--Schwarz and \eqref{bet:rooterror}, the replacement of the
exact roots by the midpoint quantiles costs at most
\[
 \frac1n\sum_j|f(z_j)-f(z_j^0)|
 \le\frac{\operatorname{Lip}(f)\sqrt m}{n}
          \|\boldsymbol z-\boldsymbol z^0\|_2
 =O_K\bigl(\operatorname{Lip}(f)/n^2\bigr).
\]
The function $f\circ\zeta$ is Lipschitz with constant at most
$\operatorname{Lip}(f)\sup_t|\zeta'(t)|$. Its midpoint Riemann sum,
multiplied by $s=m/n$, differs from its integral multiplied by $s$
by $O_K(\operatorname{Lip}(f)/n)$. This proves
\eqref{bet:condensation}.

\emph{Step 4. Identification of the Perron eigenvalue.}
For fixed $n,m$, the analytic implicit function theorem, using the
invertibility of $\mathcal G$ and the real analyticity of $H$ from
\eqref{ent:fieldJ-eq}, gives local real analyticity of the solution in
$v$, also at the endpoints. The local solutions agree on overlaps by
uniqueness in $\mathcal T_m$.
At $v=0$ we have $H=0$; conjugation then preserves the equations, so
the roots are real by uniqueness. For sufficiently large $n$ with
$m/n\in K$, \cite[Thms.~4--5]{DCKKMT} provide a centered real solution
which gives the Perron eigenvalue at zero field. In the notation of
that paper, $\zeta=2\pi/3$, $\mathfrak p(x)=p(2x)$,
$\vartheta(x)=-p(2x)$, and $\lambda_{j+1}=z_j/2$; thus their Eq.~(19)
is precisely \eqref{bet:finite} at $H=0$. Their real solution belongs
to $\mathcal T_m$ and so coincides with ours by Lemma~\ref{bet:gaudin}.
Proposition~\ref{bet:eigen-proposition}, applied to the continuous
family of solutions with parameters $(H(s,uv),\boldsymbol z(s,uv))$,
$0\le u\le1$, now identifies our eigenvalue with the Perron eigenvalue
for every $v\in[-\alpha,0]$.
\end{proof}

\begin{remark}[Conjectures C.1 and C.2 of Palamarchuk--Reshetikhin]
\label{bet:PR-conjectures}
Theorem~\ref{bet:contour-prop} and Proposition~\ref{bet:exactroots}
establish the complex-contour condensation and consecutive-quantum-number
assertions of \cite[Appendix~C]{PalamarchukReshetikhin} for square ice
($a=b=c=1$, $\Delta=1/2$), in the following density and field range.
In their notation, $N=n$, the number of roots is $m$, and their horizontal
field is $H_{\rm PR}=H(s,v)/2$. Write $w_j=w(z_j)$ for their
multiplicative rapidities, where $w(z)=e^{-ip(z)}$. At square ice,
the two root factors in their eigenvalue formula (Appendix~B, with
row spectral ratio equal to $1$) are $w_j/(w_j-1)=S_0(z_j)$ and
$1/(1-w_j)=S_1(z_j)$. Thus their sector eigenvalues agree with
\eqref{bet:eigen} up to the common positive factor
$e^{nH_{\rm PR}+(n-2m)V_{\rm PR}}$. The identity
\[
 \frac{1-w(z)+w(z)w(\xi)}{1-w(\xi)+w(z)w(\xi)}=e^{ip(z-\xi)}
\]
identifies their scattering ratio (49) with ours. Taking the branches
$\log w_j=-ip(z_j)$ and $\theta(w_j,w_k)=p(z_j-z_k)$,
\eqref{bet:finite} becomes their logarithmic equation (50):
\[
 \log w_j=2H_{\rm PR}+\frac{i\pi(m-1)}n
          +\frac{i}{n}\sum_{k=0}^{m-1}p(z_j-z_k)
          -\frac{2\pi i j}{n},\qquad 0\le j<m.
\]
By Proposition~\ref{bet:exactroots}, the consecutive integer indices
$-j$ give the Perron eigenvalue already at finite size for sufficiently
large even $n,m$. This is Conjecture C.2 of \cite{PalamarchukReshetikhin}.

For even $n,m$ with $s_n=m/n\to s\in(0,1/2)$ and
$v_n\to v$ in $[-\alpha,0]$, take the fields
$H_{\rm PR}^{(n)}=H(s_n,v_n)/2$ and put $W=w\circ\zeta_{s,v}$.
On the strip $|\operatorname{Im}z|<\pi/2$, we have
$\operatorname{Re}p'>0$, so $p$ is injective by integration along
segments; its horizontal limits $p(\pm\infty+iy)=\pm\alpha$ also give
$|\operatorname{Re}p|<\alpha$. Thus $w$ is injective on the strip,
with nonzero derivative. Note that $W([0,1])$ is a smooth conjugation-symmetric arc.
By \eqref{bet:rooterror} and continuity of the quantiles,
$\max_j|w_j-W(t_j)|\to0$, and \eqref{bet:condensation} gives
\[
 \frac1n\sum_{j=0}^{m-1}\delta_{w_j}\ \Longrightarrow\ s\,W_*dt,
\]
a measure with strictly positive smooth arc-length density
$s/|W'(t)|$ at $W(t)$. This proves the condensation of
Conjecture~C.1 of \cite{PalamarchukReshetikhin}.
\end{remark}

\subsection{The Perron eigenvalue and its thermodynamic limit}

We use the eigenvalue formula \eqref{bet:eigen} and pass from
sums over roots to integrals over the continuum contour; compare
\cite[\S6, Eq.~(57)]{DCKKMT} in the real-root setting and
\cite[\S2.3]{KeatingReshetikhinSridhar22} for the contour
formulation. The partial Legendre transform of surface tension
also appears as a Hamiltonian density in \cite{ReshetikhinSridhar17};
our normalized pressure will be identified with this transform in
Section~\ref{ent:duality-subsection}.


\begin{lemma}[Thermodynamic limit of the Perron eigenvalue]\label{bet:energylimit}
For $B>0$ and $-\alpha\le v<0$, define the normalized pressure
\begin{equation}\label{bet:energy}
 E(B,v)=\operatorname{Re}\int_{-B}^{B}
          [-ip(t+i(v+2\alpha))]U_v(t)\,dt.
\end{equation}
With $E(0,v)=0$, the function is jointly real analytic for
$B\ge0$ and $-\alpha\le v<0$, including local real-analytic
extensions across $B=0$ and $v=-\alpha$.
For even $n,m$ with $s=m/n$ in a compact subset of $(0,1/2)$,
\begin{equation}\label{bet:pressure-limit}
 \frac1n\log\Lambda_{n,m}(e^{-nH(s,v)})
 =E(b(s,v),v)-H(s,v)+O(n^{-1}).
\end{equation}
The error is uniform on such compact subsets and locally
uniform for $v\in[-\alpha,0)$.
\end{lemma}

\begin{proof}
For fixed $v<0$, Theorem~\ref{bet:contour-prop} places the
entire contour strictly below the real axis. The restriction $v<0$ ensures that the limiting
contour avoids the pole of $S_1$ at the origin,
allowing us to work with a holomorphic logarithm
of this eigenvalue factor.

By continuity of
the quantiles and \eqref{bet:rooterror}, the finite-volume Bethe roots and the
contour belong to a common compact subset of the strip
$-\pi/2<\operatorname{Im}z<0$ for large $n$, uniformly on the
indicated compact parameter sets. On this strip let
$\mathfrak l(z)=-ip(z+2i\alpha)$, with the momentum branch of
Definition~\ref{bet:mapdef}. Since $3\alpha=\pi$,
\eqref{bet:momentum} and \eqref{bet:eigen} give
\[
 S_1(z)=e^{\mathfrak l(z)},\qquad
 \frac{S_0(z)}{S_1(z)}=-e^{-ip(z)}.
\]
Summing \eqref{bet:finite} over $j$ and using oddness of $p$
gives $\sum_jp(z_j)=imH$, where $H=H(s,v)$. As $m$ is even,
Proposition~\ref{bet:exactroots} and \eqref{bet:eigen} yield
\[
 \Lambda_{n,m}(e^{-nH})=(e^{mH}+e^{-nH})
                         \exp\left(\sum_j\mathfrak l(z_j)\right).
\]
Taking absolute values and logarithms, and using $H<0$
by \eqref{bet:Hdiff}, we find
\[
 \frac1n\log\Lambda_{n,m}(e^{-nH})
 =-H+\frac1n\operatorname{Re}\sum_j\mathfrak l(z_j)+O(n^{-1}),
\]
since $0\le\log(1+e^{(m+n)H})\le\log2$.

Applying \eqref{bet:condensation} to $\mathfrak l$, whose derivative
is bounded on a compact rectangle containing the finite-volume Bethe roots and the
contour, yields
\[
 \frac1n\sum_j\mathfrak l(z_j)
 =s\int_0^1\mathfrak l(\zeta(t))\,dt+O(n^{-1}).
\]
Here $B=b(s,v)$ and $\zeta=\zeta_{s,v}$. The region between
the contour and the segment $[-B,B]+iv$ lies in $\Omega_v$
and strictly below the real axis, so $\mathfrak l R_v$ is
holomorphic there. Using \eqref{bet:contour-quantile}, Cauchy's
theorem, and Lemma~\ref{bet:densityidentities}, we obtain
\begin{align*}
 s\int_0^1\mathfrak l(\zeta(t))\,dt
 &=\int_{\Gamma_{s,v}}\mathfrak l(z)R_v(z)\,dz\\
 &=\int_{-B}^B[-ip(t+i(v+2\alpha))]U_v(t)\,dt.
\end{align*}
Taking real parts proves \eqref{bet:pressure-limit}.

Finally, substituting $t=Bx$ in \eqref{bet:energy} gives an
integral over $[-1,1]$ with prefactor $B$. The local analytic
regularity of $U_v(Bx)$ from Lemma~\ref{bet:densityidentities}
and the holomorphy of $p$ for $|\operatorname{Im}z|<2\alpha$
give joint real analyticity of this integral on the stated
parameter range, including at $B=0$ and $v=-\alpha$.
The prefactor gives $E(0,v)=0$.
\end{proof}

\subsection{Entropy duality}\label{ent:duality-subsection}

The relation between periodic pressure and entropy is classical;
see \cite[Thm.~3]{RuelleVariational} and, for the six-vertex
surface tension, \cite[\S6]{PalamarchukReshetikhin}.
We give a direct proof using Proposition~\ref{ent:periodiccounts}.

For a real field $h$, the standard periodic trace representation
(cf. \cite[\S1.3, Eq.~(9)]{DCKKMT}) in our convention for the twist is
\begin{equation}\label{ent:trace}
 Z_{n,k}(h):=\operatorname{tr}\bigl(M_{n,m}(e^{-nh})^k\bigr)
 =\sum_{d=0}^k|\mathcal T_{n,k}(m,d)|e^{-nh(k-d)}.
\end{equation}
By primitivity of the transfer matrix,
for fixed $n,m,h$, we have
\[
 \lim_{k\to\infty}\frac1{nk}\log Z_{n,k}(h)
        =\frac1n\log\Lambda_{n,m}(e^{-nh}).
\]

\begin{proposition}[Entropy duality]\label{ent:duality-prop}
For $s\in(0,1/2)$ and $v\in[-\alpha,0)$,
\begin{equation}\label{ent:duality}
 E(b(s,v),v)=\max_{0\le t\le1}\{e(s,t)+H(s,v)t\},
\end{equation}
where $e$ is the slope entropy from Definition~\ref{ent:entropydef}.
\end{proposition}

\begin{proof}
First fix a rational $s\in(0,1/2)$ and let $h=H(s,v)$.
Take $n$ through even multiples of the denominator of $s$
so that $m=ns$ is even. For a rational $t\in(0,1)$, restrict
further to multiples of its denominator. By
Proposition~\ref{ent:periodiccounts}(2), there are classes
$T_n$ of periodic height functions with fixed boundary values on squares
and of slope $(s,t)$ such that
$n^{-2}\log|T_n|\to e(s,t)$. Their contribution to the trace
and the bound of each eigenvalue in modulus by the spectral
radius give
\[
 |T_n|e^{-n^2h(1-t)}\le Z_{n,n}(h)
 \le \binom nm\Lambda_{n,m}(e^{-nh})^n.
\]
Since $\binom nm\le 2^n$, taking logarithms, dividing by
$n^2$, and applying \eqref{bet:pressure-limit} yields
\[
 e(s,t)+ht\le E(b(s,v),v).
\]
By continuity of $e$, this holds for every $t\in[0,1]$.

Conversely, the sector bound \eqref{ent:toruscountbound} and
\eqref{ent:trace} give
\[
 Z_{n,k}(h)\le (k+1)2^{n+k}
       \exp\left(nk\max_{0\le t\le1}\{e(s,t)-h(1-t)\}\right).
\]
Letting $k\to\infty$ at fixed $n,m$ gives
\[
 \frac1n\log\Lambda_{n,m}(e^{-nh})
 \le \max_{0\le t\le1}\{e(s,t)-h(1-t)\}+\frac{\log2}{n}.
\]
Now send $n\to\infty$ with $m/n=s$ and apply
\eqref{bet:pressure-limit}. This proves \eqref{ent:duality}
for rational $s$. Finally, $H(s,v)$ and $E(b(s,v),v)$ are continuous
in $s$ by \eqref{ent:fieldJ-eq}, Lemma~\ref{bet:energylimit}
and Corollary~\ref{bet:filling-inverse}. Continuity of $e$
on the compact slope square (Theorem~\ref{ent:LTtheorem})
ensures continuity of the maximum in $s$ and its attainment.
Thus the identity extends to all $s\in(0,1/2)$.
\end{proof}

\section{Entropy supporting planes and weighted conjugacy}\label{ent:planes}

The entropy duality of Proposition~\ref{ent:duality-prop} identifies
the normalized pressure $E$ with a partial Legendre transform of $e$. We will
compute its differential in the density and external field
coordinates $(s,h)$. The derivatives identify a slope
and determine a supergradient of the entropy at that slope. The same endpoint identities give
the conjugate differentials used in the calibration of
Section~\ref{cal:section}.

\subsection{Derivatives of the normalized pressure}

In the resolvent representation of \eqref{bet:energy}, the two functions
to which the pairing is applied undergo the same translation as $v$ varies.
Their joint variation is therefore
obtained from the endpoint differentiation rule. Related
variation formulas for Bethe-density integrals in density
and field coordinates appear in
\cite[\S III, Eqs.~(50)--(52)]{NohKim96} and
\cite[\S3.3, Prop.~3.8]{KeatingReshetikhinSridhar22}.

\begin{proposition}[Differential of the normalized pressure]\label{ent:exactdifferential}
For $B>0$ and $-\alpha<v<0$, set $w=v+2\alpha$ and
\begin{equation}\label{ent:energy-coordinates}
 s=\sigma(B,v),\qquad t=\sigma(B,w),\qquad
 h=J(B,v),\qquad j=J(B,w).
\end{equation}
Then the normalized pressure satisfies
\begin{equation}\label{ent:contact-differential}
 dE=j\,ds+t\,dh.
\end{equation}
\end{proposition}

\begin{proof}
Write $E=\operatorname{Re}A$, where
$A=\langle f_v,D_Bg_v\rangle_{I_B}$ is the bilinear pairing
of Definition~\ref{an:definitions}. To apply the differentiation rule
\eqref{an:shifted-pairing}, take the fixed holomorphic sources
\[
 f(z)=-ip(z+2i\alpha),\qquad g(z)=k(z).
\]
Their translates $f_v(x)=f(x+iv)=-ip(x+iw)$ and
$g_v(x)=g(x+iv)$ give the two functions in the pressure integral
\eqref{bet:energy}. Since $-\alpha<v<0$ and $w=v+2\alpha$,
both arguments stay inside the holomorphy strips of $p$ and $k$.
Set $F_v=D_Bf_v$ and $G_v=D_Bg_v$. By the reflection and conjugation
symmetries (see Lemmas~\ref{bet:densityidentities}
and~\ref{ent:endpointmoments}), we have
\[
 F_v(B)=-iM_w,\quad F_v(-B)=i\overline{M_w},\qquad
 G_v(B)=U_v(B),\quad G_v(-B)=\overline{U_v(B)}.
\]
With $Q=U_v(B)(dB+i\,dv)$, the two endpoint contributions in
\eqref{an:shifted-pairing} are conjugate to each other, and hence
\[
 dE=2\operatorname{Re}(-iM_wQ)=2\operatorname{Im}(M_wQ).
\]
By Lemma~\ref{ent:endpointmoments}, $M_w=\pi t/Z+iZj$. Using
\eqref{ent:J} for the differentials of $\sigma(B,v)$ and $J(B,v)$,
we obtain
\begin{equation*}
 dE=2Zj\operatorname{Re}Q+\frac{2\pi t}{Z}\operatorname{Im}Q
   =j\,d\sigma(B,v)+t\,dJ(B,v)=j\,ds+t\,dh.
\end{equation*}
\end{proof}

\subsection{Entropy supporting planes}

For $B>0$ and $-\alpha<v<0$, the nonvanishing Jacobian
\eqref{bet:field-jacobian} makes $(s,h)$ in
\eqref{ent:energy-coordinates} local real-analytic coordinates.
By Corollary~\ref{bet:filling-inverse} and \eqref{ent:fieldJ-eq},
we have $B=b(s,v)$ and $h=H(s,v)$. In particular,
$0<s<1/2$ and $h<0$ by \eqref{bet:Hdiff}.
Write $\widehat E(s,h)=E(B,v)$ in these coordinates. Then
\eqref{ent:contact-differential} and entropy duality
\eqref{ent:duality} give, throughout the open coordinate neighborhood,
\begin{gather}
 \partial_s\widehat E=j,\qquad \partial_h\widehat E=t,
 \label{ent:energy-partial}\\
 \widehat E(s,h)=\max_{0\le u\le1}\{e(s,u)+hu\}.
 \label{ent:energy-legendre}
\end{gather}
The latter is the partial Legendre transform of $-e$ in the second
slope, corresponding (up to height and field conventions) to the
Hamiltonian density in \cite{ReshetikhinSridhar17}.
The derivative with respect to $h$ will identify the second slope $t$,
while the derivative with respect to $s$, together with concavity of $e$,
will give a supporting plane at $(s,t)$. 
Note that, of course, we do not assume that $e$
itself is differentiable.

\begin{theorem}[Supporting field]\label{ent:support-theorem}
For $B\geq0$ and $|\theta|<\alpha$, define
\[
 s_\pm=\sigma(B,\theta\pm\alpha),\qquad
 j_\pm=J(B,\theta\pm\alpha).
\]
Then $(s_-,s_+)\in[0,1/2]^2$ and
\begin{equation}\label{ent:support}
 e(q)\leq e(s_-,s_+)+(j_+,-j_-)\cdot(q-(s_-,s_+)),
                       \qquad q\in[0,1]^2.
\end{equation}
At $B=0$, $s_-=s_+=0$ and
$j_\pm=\operatorname{Im}p(i(\theta\pm\alpha))$; the quantities
extend continuously to this edge, locally uniformly for
$|\theta|<\alpha$.
For $z\in U$, at the stationary parameters $(B_z,\theta_z)$
of Theorem~\ref{geo:unique}, we have
\begin{equation}\label{ent:stationary-slopes}
 \nabla c(z)=\bigl(\sigma(B_z,\theta_z-\alpha),
                   \sigma(B_z,\theta_z+\alpha)\bigr).
\end{equation}
\end{theorem}

\begin{proof}
First consider $B>0$ and $0<\theta<\alpha$, and use
\eqref{ent:energy-coordinates} with $v=\theta-\alpha$.
If $u_0$ maximizes \eqref{ent:energy-legendre}, then
$\widehat E(s,h')\ge e(s,u_0)+h'u_0$ for $h'$ near $h$,
with equality at $h'=h$. Differentiating at the point of equality
gives $u_0=\partial_h\widehat E(s,h)=t$. In particular, the
maximizer is unique and $e(s,t)=\widehat E(s,h)-ht$.
Since $h<0$ and $e(s,t)=e(s,1-t)$ by Proposition~\ref{ent:esym},
we have $t\le1/2$. Also $t\ge0$ by
its identification as a maximizing slope.

For the fixed $h$, the function
\[
 F_h(r)=\max_{0\le u\le1}\{e(r,u)+hu\},\qquad 0\le r\le1,
\]
is concave: for any two first slopes, choose a maximizing second
slope for each and apply joint concavity of $e$ to the corresponding
pairs. For $r$ in a neighborhood of $s$ at this fixed $h$,
$(r,h)$ lies in the open coordinate neighborhood above, so
$F_h(r)=\widehat E(r,h)$ and $F_h'(s)=j$ by
\eqref{ent:energy-partial}. The supporting-line inequality for
concave functions (cf., e.g., ~\cite[Thm.~23.2]{Rockafellar}) now gives
for every $(r,u)\in[0,1]^2$,
\[
 e(r,u)+hu\le F_h(r)\le F_h(s)+j(r-s)
                  =e(s,t)+ht+j(r-s).
\]
Rearranging gives \eqref{ent:support}, since $(s,t)=(s_-,s_+)$ and
$(j,-h)=(j_+,-j_-)$. Although the pressure formula was used only
locally in $(s,h)$, concavity gives the supporting inequality on
the entire slope square $[0,1]^2$; this will be important in
Section~\ref{cal:section}. The first slope is in $(0,1/2)$ by
Corollary~\ref{bet:filling-inverse}, so both slope bounds hold.

For negative $\theta$, apply the result at $-\theta$.
Evenness of $\sigma$ and oddness of $J$
(Lemma~\ref{ent:endpointmoments}) give
\[
 s_\pm(B,-\theta)=s_\mp(B,\theta),\qquad
 j_\pm(B,-\theta)=-j_\mp(B,\theta).
\]
Thus changing the sign of $\theta$ interchanges the slope coordinates
and also interchanges the components of the supporting vector
$(j_+,-j_-)$. The symmetry $e(s,t)=e(t,s)$ then gives
\eqref{ent:support} for negative $\theta$.
Continuity of $\sigma$, $J$ and $e$ gives the case $\theta=0$.
As $B\downarrow0$, the two slopes vanish and the supporting vector
converges by \eqref{ent:boundary-moments}, locally uniformly in
$\theta$. Passing to the limit in \eqref{ent:support} using continuity
of $e$ proves the assertion also at the frozen slope $(0,0)$.
Finally, substituting the density identity \eqref{bet:sigma}
into the derivative formulas for $c$ \eqref{geo:envelope-slopes} of
Corollary~\ref{geo:envelope} proves \eqref{ent:stationary-slopes}.
\end{proof}

\Needspace{9\baselineskip}
The last identities needed for the calibration are weighted
conjugacy relations, of the type studied in
\cite[\S3, Eqs.~(13)--(14)]{KenyonPrause22}. For related
Bethe-ansatz endpoint and second-variation formulas, see
\cite[\S3.4, Lemma~3.12 and Prop.~3.13]{KeatingReshetikhinSridhar22}.

\begin{corollary}[Conjugate differentials]\label{ent:conjugate}
With the conductivity $\omega$ of \eqref{an:conductivity}, for a real-valued
$C^2$ function $f(B,\theta)$ on a domain with $B>0$, define
\[
 \eta_f=\omega(B)(-f_\theta\,dB+f_B\,d\theta).
\]
If $f_{BB}+f_{\theta\theta}=2\rho f_B$, then $d\eta_f=0$.
In particular, on $B\ge0$, $|\theta|<\alpha$,
\begin{equation}\label{ent:conjugate-eq}
 dj_\pm=\eta_{s_\pm},\qquad d\eta_{\mathcal P}=0.
\end{equation}
These identities extend analytically across $B=0$.
\end{corollary}

\begin{proof}
By \eqref{ent:J},
$dJ=\pi Z^{-2}(-\sigma_v\,dB+\sigma_B\,dv)$, which gives
$dj_\pm=\eta_{s_\pm}$ by shifting $v$.
By \eqref{an:conductivity}, $\omega'=-2\rho\omega$, so
\[
 d\eta_f=\bigl(\partial_B(\omega f_B)+\partial_\theta(\omega f_\theta)\bigr)
                     \,dB\wedge d\theta
 =\omega(f_{BB}+f_{\theta\theta}-2\rho f_B)\,dB\wedge d\theta.
\]
Proposition~\ref{an:pde} gives the required equation for
$\mathcal P$. The functions $s_\pm$, $j_\pm$, $\mathcal P$ and $Z$
extend analytically across $B=0$, by Lemmas~\ref{bet:densityidentities},
\ref{ent:endpointmoments} and~\ref{an:regularity}. Since $Z(0)=1$,
the conductivity is analytic there as well, which justifies the
extension of the identities.
\end{proof}

By \eqref{bet:sigma}, the function $\Phi_{x,y}$ of
\eqref{eq:phase-first} can be written as
$\Phi_{x,y}=xs_-+ys_+-\mathcal P$. The three coefficients have the
same conductivity, and \eqref{ent:conjugate-eq} supplies their conjugate
differentials. In Section~\ref{cal:section}, these will be used to
construct a potential whose rotated gradient is the supporting field
$(j_+,-j_-)$ evaluated at the stationary parameters.

\part{Identification of the limit shape}\label{part:calibration}

\section{Proof of the limit-shape theorem}
\label{cal:section}

By Theorem~\ref{ent:LTtheorem} and Corollary~\ref{ent:genericconc},
it remains to show that the surface $c$ of
Section~\ref{intro:section} belongs to $\mathcal A$ and maximizes
$\mathcal E$. For this purpose, we construct a divergence-free field
of supergradients of $e$ at $\nabla c$ (a \emph{calibration}).
The construction uses the supporting planes and the conjugate
functions of Theorem~\ref{ent:support-theorem} and
Corollary~\ref{ent:conjugate}.

For a closely related calibration argument for dimer limit shapes,
including very close to ours extension of supergradients into frozen regions,
see \cite[Prop.~9.1 and Thm.~9.3]{AstalaDusePrauseZhong26}.
Here the field is constructed directly from the stationary parameters,
using the conjugacy relations of the type studied in
\cite[\S3, Eqs.~(13)--(14) and Thm.~3.2]{KenyonPrause22}.
A truncation in the final comparison avoids the need for an estimate
of the field near the outer boundary of the parameterized region.

\subsection{Admissibility of the candidate limit shape}

Write $D_0=(0,1/2)^2$ and $\Gamma=\{z\in D_0:\mathcal Q(z)=0\}$.
On the open quarter the candidate limit shape from Section~\ref{intro:section} is
\[
 c(z)=\begin{cases}
 \Phi_z(B_z,\theta_z),& z\in U,\\
 0,& z\in D_0\setminus U,
 \end{cases}
\]
where the stationary pair is given by Theorem~\ref{geo:unique}.

\begin{proposition}[Boundary values and admissibility]\label{cal:wall}
The restriction of $c$ to $D_0$ extends to a Lipschitz function on
$\overline D_0$
with coordinate slopes in $[0,1/2]$ almost everywhere. It vanishes
on the two axes and satisfies
\begin{equation}\label{cal:midlines}
 c(x,\tfrac12)=\tfrac x2,\qquad c(\tfrac12,y)=\tfrac y2
 \qquad(0\leq x,y\leq\tfrac12).
\end{equation}
Its extension to $S$ by the reflection relations
\eqref{eq:c-reflections} belongs to $\mathcal A$.
\end{proposition}

\begin{proof}
Theorem~\ref{ent:support-theorem}, in particular
\eqref{ent:stationary-slopes}, gives $0\leq c_x,c_y\leq1/2$ on $U$.
By Proposition~\ref{geo:frozen-edge}, $c$ is continuous
across $\Gamma$. For $0<y<1/2$, the quadratic $\mathcal Q(x,y)$
is positive at $x=0$ and negative at $x=1/2$:
\[
 \mathcal Q(0,y)=(y-\tfrac12)^2,\qquad
 \mathcal Q(\tfrac12,y)=y(y-\tfrac32).
\]
Thus a horizontal section of $D_0$ consists of a frozen interval
followed by a liquid interval, separated by one point of $\Gamma$.
The vertical sections have the same property by symmetry.
Integrating the slope bounds along these sections proves that $c$
is nondecreasing and $1/2$-Lipschitz in each coordinate, including
across the arc. It therefore extends continuously to $\overline D_0$,
vanishes on the axes, and satisfies
\begin{equation}\label{cal:quarter-bound}
 0\leq c(x,y)\leq\tfrac12\min(x,y).
\end{equation}

It suffices to prove that $c(1/2,1/2)=1/4$: the coordinate
Lipschitz bounds will then force the two midline values.
For $1-\sqrt3/2<t<1/2$ we have $(t,t)\in U$. Since
$\mathcal P(B,v)$ is even in $v$ (Lemma~\ref{an:regularity}),
$\Phi_{t,t}(B,\theta)$ is even in $\theta$. On the slice
$\theta=0$ its $B$-derivative is positive near zero and negative
for large $B$, by Lemmas~\ref{geo:boundary-data}
and~\ref{geo:outer-signs}. A zero of this derivative is a stationary
point, so Theorem~\ref{geo:unique} gives exactly one zero $B_t$.
Hence $\Phi_{t,t}(B_t,0)$ is the maximum on this slice, and the
density identity \eqref{bet:sigma} yields
\[
 c(t,t)\geq\Phi_{t,t}(B,0)
     =2t\,\sigma(B,-\alpha)-\mathcal P(B,0),\qquad B>0.
\]
By \eqref{an:moment-eq} and \eqref{an:height-determinant-bounds},
\[
 \mathcal P(B,0)=\int_{-B}^B h_B(u)\ell(u)\,du
 \leq\tfrac32\int_{\mathbb R}\ell(u)\,du=\tfrac14,
\]
using the integral of $\ell$ in Lemma~\ref{geo:whole-line}.
Since $\sigma(B,-\alpha)\to1/2$ by
Corollary~\ref{bet:filling-inverse}, sending $B\to\infty$ gives
$c(t,t)\geq t-1/4$. Letting $t\uparrow1/2$ and using
\eqref{cal:quarter-bound} proves the center value. It follows that
\[
 \tfrac14-\tfrac12(\tfrac12-x)\leq c(x,\tfrac12)\leq\tfrac x2,
\]
and similarly on the other midline, proving \eqref{cal:midlines}.

The reflection relations \eqref{eq:c-reflections} commute and,
by \eqref{cal:midlines}, the four Lipschitz pieces agree on their
common edges. Their gradients lie in $[0,1]^2$ almost everywhere,
since each reflection replaces one slope by its complement to $1$.
The reflected function has boundary trace $\min(x,y)$, so
Lemma~\ref{ent:compact} gives $c\in\mathcal A$.
\end{proof}

\subsection{A divergence-free supporting field}

For $z\in D_0$, let
\begin{equation}\label{cal:beta-eq}
 \beta(z)=\begin{cases}
  (B_z,\theta_z),&z\in U,\\
  (0,\theta_f(z)),&z\in D_0\setminus U,
 \end{cases}
\end{equation}
where $\theta_f$ is the angle of Proposition~\ref{geo:frozen-edge}.
By Theorem~\ref{geo:unique} and Proposition~\ref{geo:frozen-edge},
the map $\beta$ is continuous,
smooth off $\Gamma$, and stationary for $\Phi_z$ at every $z$:
\begin{equation}\label{cal:stationary-parameters}
 \Phi_{z,B}(\beta(z))=\Phi_{z,\theta}(\beta(z))=0.
\end{equation}
On the boundary $B=0$ of the parameter domain we use the analytic
extensions of the functions, as in Section~\ref{geo:section}.

Use $s_\pm,j_\pm$ and the conjugate differential $\eta_f$ from
Theorem~\ref{ent:support-theorem} and Corollary~\ref{ent:conjugate}.
In particular, $dj_\pm=\eta_{s_\pm}$ and $d\eta_{\mathcal P}=0$.
The latter identity gives a conjugate $\mathcal K$ of $\mathcal P$,
which we normalize by
\begin{equation}\label{cal:primitive}
 \mathcal K(B,\theta)=\int_0^\theta\omega(B)\mathcal P_B(B,u)\,du,
 \qquad d\mathcal K=\eta_{\mathcal P}.
\end{equation}
Indeed, $\mathcal K_\theta=\omega\mathcal P_B$ by definition.
Closedness of $\eta_{\mathcal P}$ gives
$\partial_B(\omega\mathcal P_B)=-\omega\mathcal P_{\theta\theta}$,
and therefore
\[
 \begin{aligned}
 \mathcal K_B(B,\theta)
 &=\int_0^\theta\partial_B\bigl(\omega(B)\mathcal P_B(B,u)\bigr)\,du\\
 &=-\omega(B)\bigl(\mathcal P_\theta(B,\theta)-\mathcal P_\theta(B,0)\bigr)\\
 &=-\omega(B)\mathcal P_\theta(B,\theta),
 \end{aligned}
\]
where the last equality uses the evenness of $\mathcal P(B,\theta)$ in
$\theta$. These identities hold also at $B=0$ by the analytic extensions
in Corollary~\ref{ent:conjugate}.

\begin{proposition}[Construction of a divergence-free supporting field]\label{cal:calibration-prop}
The field
\begin{equation}\label{cal:current}
 \boldsymbol j(z)=\bigl(j_+(\beta(z)),-j_-(\beta(z))\bigr)
\end{equation}
is continuous on $D_0$ and satisfies $\operatorname{div}\boldsymbol j=0$
in the distributional sense, that is,
\[
 \int_{D_0}\boldsymbol j(z)\cdot\nabla\varphi(z)\,dz=0
 \qquad\text{for every }\varphi\in C_c^\infty(D_0).
\]
For almost every $z\in D_0$, we have
$\boldsymbol j(z)\in\partial^+e(\nabla c(z))$, in the sense of
Definition~\ref{ent:supergradient}.
\end{proposition}

\begin{proof}
The continuity of $\boldsymbol j$ follows from that of $\beta$ and $j_\pm$.
By \eqref{ent:stationary-slopes} and the values $s_\pm(0,\theta)=0$,
we have $\nabla c(z)=(s_-,s_+)(\beta(z))$ almost everywhere.
The supergradient assertion is therefore exactly
\eqref{ent:support}, including the case $B=0$ in the frozen region.

To construct a potential for the supporting field, recall that the
density identity \eqref{bet:sigma} allows us to write
$\Phi_z=xs_-+ys_+-\mathcal P$. Replacing each of the three
coefficients by its weighted conjugate, we introduce
\[
 \widetilde\Phi_z(B,\theta)
 =xj_-(B,\theta)+yj_+(B,\theta)-\mathcal K(B,\theta).
\]
At fixed $z=(x,y)$, the conjugacy identities give
$d\widetilde\Phi_z=\eta_{\Phi_z}$, or explicitly,
\[
 \widetilde\Phi_{z,B}=-\omega\Phi_{z,\theta},\qquad
 \widetilde\Phi_{z,\theta}=\omega\Phi_{z,B}.
\]
Since $\omega>0$, the two functions have exactly the same stationary
points, including those at $B=0$. In particular, both are stationary
at $\beta(z)$ by \eqref{cal:stationary-parameters}. This is where the
stationarity condition in the $B$-direction in the frozen region is
needed: although the frozen height does not depend on the choice of
$\theta$ at $B=0$, the same is not true for $\widetilde\Phi_z$.

We thus define the continuous function $\chi$ in the same way as $c$,
by evaluating the respective functions at their common stationary
parameters:
\[
 c(z)=\Phi_z(\beta(z)),\qquad
 \chi(z)=\widetilde\Phi_z(\beta(z)).
\]
Differentiating $\chi$ off $\Gamma$, all terms involving derivatives
of $\beta$ vanish by stationarity. Hence
\begin{equation}\label{cal:chi-gradient}
 \nabla\chi=(j_-\circ\beta,j_+\circ\beta).
\end{equation}
The right-hand side is continuous on $D_0$. Indeed, every horizontal or
vertical segment crosses $\Gamma$ at most once. If $(x_0,y)\in\Gamma$, integration of
\eqref{cal:chi-gradient} along the horizontal section and continuity
at $(x_0,y)$ give, on either side of $x_0$,
\[
 \chi(x,y)-\chi(x_0,y)=\int_{x_0}^x j_-(\beta(u,y))\,du.
\]
Continuity of the integrand proves the formula for $\chi_x$ also at
$(x_0,y)$; the vertical derivative is treated similarly. Thus
\eqref{cal:chi-gradient} holds throughout $D_0$ and $\chi\in C^1(D_0)$.
Since $\boldsymbol j=(\chi_y,-\chi_x)$, commutation of mixed
distributional derivatives gives
\[
 \operatorname{div}\boldsymbol j
 =\partial_x\partial_y\chi-\partial_y\partial_x\chi=0
 \qquad\text{in }\mathcal D'(D_0).
\]
\end{proof}

There is also a geometric interpretation of the construction on the
frozen side. By Proposition~\ref{geo:frozen-edge}, the level sets of
$\theta_f$ lie on lines $X\cos(\theta_f/2)+Y\sin(\theta_f/2)=1$,
which are tangent to the circle $X^2+Y^2=1$ and hence, in the
$(x,y)$ coordinates, to the arctic ellipse. The field $\boldsymbol j$
is constant along these level sets, in agreement with the tangent-ray
extension of supporting fields in \cite[Thm.~9.3]{AstalaDusePrauseZhong26}.

\subsection{Identification of the entropy maximizer}

\begin{theorem}[Identification of the entropy maximizer]\label{cal:maximizer}
The candidate limit shape $c$ is the unique entropy maximizer $f_\star$
of Theorem~\ref{ent:LTtheorem}.
\end{theorem}

\begin{proof}
By the entropy symmetries \eqref{ent:entropysym}, the transformations
\[
 f(x,y)\mapsto y-f(1-x,y),\qquad
 f(x,y)\mapsto x-f(x,1-y)
\]
preserve $\mathcal A$ and $\mathcal E$ (the gradients transform by
complementing one slope coordinate). Uniqueness in
Theorem~\ref{ent:LTtheorem} implies that $f_\star$ is invariant
under both transformations. Evaluating these reflection identities
on the midlines gives
\[
 f_\star(\tfrac12,y)=\tfrac y2,\qquad
 f_\star(x,\tfrac12)=\tfrac x2.
\]
By Proposition~\ref{cal:wall}, these agree with the midline values of $c$,
and both functions have the prescribed boundary trace. Thus
\[
 d=f_\star-c\quad\text{on }\overline D_0
\]
is Lipschitz and vanishes on $\partial D_0$. By the reflection
symmetries of the two functions and of $e$,
\[
 \mathcal E(f_\star)-\mathcal E(c)=4\int_{D_0}b(z)\,dz,
 \qquad b=e(\nabla f_\star)-e(\nabla c).
\]
It therefore suffices to compare the two profiles on $D_0$, where the
supporting field is available. Proposition~\ref{cal:calibration-prop}
gives the pointwise bound $b\leq\boldsymbol j\cdot\nabla d$ almost everywhere.

If $\boldsymbol j$ were known to be integrable up to the boundary,
the usual calibration comparison would apply directly (see
\cite[Prop.~9.1]{AstalaDusePrauseZhong26}). Instead, we first integrate
the supporting inequality over $\{|d|>\delta\}$, which for $\delta>0$
is separated from $\partial D_0$. The idea is to test the divergence
identity with a function whose gradient equals $\nabla d$ on this set
and vanishes elsewhere. Unlike a spatial cutoff of $d$, such a function
introduces no additional gradient term. We use the signed truncation
\[
 T_\delta(d)=(d-\delta)_+-(-d-\delta)_+.
\]
It is Lipschitz with compact support in $D_0$, because $d$ is
continuous and vanishes on the boundary. By the Sobolev chain rule
and locality of weak gradients
\cite[\S4.2.2, Thm.~4(iii)--(iv)]{EvansGariepy},
$\nabla T_\delta(d)=\mathbf1_{\{|d|>\delta\}}\nabla d$ almost
everywhere. The mollifications of $T_\delta(d)$ (extended by zero outside
$D_0$) converge to it in $W^{1,1}(D_0)$ and, for sufficiently small
mollification radii, have supports in a fixed compact subset of $D_0$
(cf.~\cite[\S4.2.1, Thm.~1(vi)]{EvansGariepy}). Since $\boldsymbol j$
is bounded on this compact subset, we may pass to the limit in the
distributional divergence identity of Proposition~\ref{cal:calibration-prop}.
Hence
\[
 0=\int_{D_0}\boldsymbol j\cdot\nabla T_\delta(d)\,dz
 \geq\int_{\{|d|>\delta\}}b\,dz.
\]
By boundedness of $e$, dominated convergence as $\delta\downarrow0$
gives $\int_{\{d\ne0\}}b\,dz\leq0$. On $\{d=0\}$, locality of weak
gradients gives $\nabla d=0$ almost everywhere, so
$\nabla f_\star=\nabla c$ and $b=0$ there almost everywhere.
It follows that $\int_{D_0}b\leq0$, proving
$\mathcal E(f_\star)\leq\mathcal E(c)$. Since $c\in\mathcal A$
by Proposition~\ref{cal:wall}, uniqueness gives $c=f_\star$.
\end{proof}

Corollary~\ref{ent:genericconc} now implies \eqref{eq:LLN}. 
This completes the proof of Theorem~\ref{intro:thm}.


\begin{thebibliography}{99}
	
	\bibitem{Aggarwal20}
	A.~Aggarwal,
	\emph{Arctic boundaries of the ice model on three-bundle domains},
	Invent. Math. \textbf{220} (2020), no.~2, 611--671.
	\href{https://arxiv.org/abs/1812.03847}{arXiv:1812.03847}.
	
	\bibitem{Alessandrini}
	G.~Alessandrini, \emph{Critical points of solutions of elliptic
		equations in two variables}, Ann. Scuola Norm. Sup. Pisa Cl. Sci. (4)
	\textbf{14} (1987), no.~2, 229--256.
	\href{https://www.numdam.org/item/ASNSP_1987_4_14_2_229_0/}{NUMDAM}.
	
	\bibitem{AlessandriniMagnanini92}
	G.~Alessandrini and R.~Magnanini,
	\emph{The index of isolated critical points and solutions of
		elliptic equations in the plane},
	Ann. Scuola Norm. Sup. Pisa Cl. Sci. (4)
	\textbf{19} (1992), no.~4, 567--589.
	\href{https://www.numdam.org/item/ASNSP_1992_4_19_4_567_0/}{NUMDAM}.
	
	\bibitem{AllisonReshetikhin05}
	D.~Allison and N.~Reshetikhin,
	\emph{Numerical study of the 6-vertex model with domain wall boundary conditions},
	Ann. Inst. Fourier (Grenoble) \textbf{55} (2005), no.~6, 1847--1869.
	\href{https://arxiv.org/abs/cond-mat/0502314}{arXiv:cond-mat/0502314}.
	
	\bibitem{AstalaDusePrauseZhong26}
	K.~Astala, E.~Duse, I.~Prause, and X.~Zhong,
	\emph{Dimer models and conformal structures},
	Comm. Pure Appl. Math. \textbf{79} (2026), no.~2, 340--446,
	\href{https://arxiv.org/abs/2004.02599v8}{arXiv:2004.02599v8}.
	
	\bibitem{AyyerChhitaJohansson23}
	A.~Ayyer, S.~Chhita, and K.~Johansson,
	\emph{GOE fluctuations for the maximum of the top path in alternating sign matrices},
	Duke Math. J. \textbf{172} (2023), no.~10, 1961--2014.
	\href{https://arxiv.org/abs/2109.02422}{arXiv:2109.02422}.
	
	\bibitem{Baxter}
	R.~J.~Baxter, \emph{Exactly Solved Models in Statistical Mechanics},
	Academic Press, London, 1982.
	\href{https://physics.anu.edu.au/research/ftp/mpg/baxter_book.php}{Author's book page}.
	
	\bibitem{BleherFokin06}
	P.~Bleher and V.~Fokin,
	\emph{Exact solution of the six-vertex model with domain wall boundary conditions. Disordered phase},
	Comm. Math. Phys. \textbf{268} (2006), 223--284.
	\href{https://arxiv.org/abs/math-ph/0510033}{arXiv:math-ph/0510033}.
	
	\bibitem{BleherLiechty14}
	P.~Bleher and K.~Liechty,
	\emph{Random matrices and the six-vertex model},
	CRM Monograph Series, vol.~32, American Mathematical Society,
	Providence, RI, 2014.
	
	\bibitem{Bornemann}
	F.~Bornemann, \emph{On the numerical evaluation of Fredholm
		determinants}, Math. Comp. \textbf{79} (2010), 871--915.
	\href{https://arxiv.org/abs/0804.2543}{arXiv:0804.2543}.
	
	\bibitem{BorodinDeift02}
	A.~Borodin and P.~Deift,
	\emph{Fredholm determinants, Jimbo--Miwa--Ueno $\tau$-functions,
		and representation theory},
	Comm. Pure Appl. Math. \textbf{55} (2002), no.~9, 1160--1230.
	\href{https://arxiv.org/abs/math-ph/0111007}{arXiv:math-ph/0111007}.
	
	\bibitem{BorodinOlshanski98}
	A.~Borodin and G.~Olshanski,
	\emph{Point processes and the infinite symmetric group},
	Math. Res. Lett. \textbf{5} (1998), no.~6, 799--816.
	Preprint version (Part VI: Summary of results): \href{https://arxiv.org/abs/math/9810015}{arXiv:math/9810015}.
	
	\bibitem{BorodinOlshanski98III}
	A.~Borodin and G.~Olshanski,
	\emph{Point processes and the infinite symmetric group.
		Part III: Fermion point processes}, preprint (1998).
	\href{https://arxiv.org/abs/math/9804088}{arXiv:math/9804088}.
	
	\bibitem{BorodinOlshanski05}
	A.~Borodin and G.~Olshanski,
	\emph{Random partitions and the gamma kernel},
	Adv. Math. \textbf{194} (2005), no.~1, 141--202.
	\href{https://arxiv.org/abs/math-ph/0305043}{arXiv:math-ph/0305043}.
	
	\bibitem{Bressoud99}
	D.~M.~Bressoud,
	\emph{Proofs and Confirmations: The Story of the Alternating Sign Matrix Conjecture},
	Spectrum, Mathematical Association of America and Cambridge University Press, 1999.
	
	\bibitem{BO}
	A.~Bufetov and E.~Obukhov, \emph{Limiting shape of alternating sign
		matrices}, preprint (2026).
	\href{https://arxiv.org/abs/2609.16994v1}{arXiv:2609.16994v1}.
	
	\bibitem{BOLean}
	A.~Bufetov and E.~Obukhov,
	\emph{Lean formalization of the limit shape of uniformly random
		alternating sign matrices},
	GitHub repository (2026).
	\url{https://github.com/evgobmm/asm-limit-shape}.
	
	\bibitem{CohnElkiesPropp96}
	H.~Cohn, N.~Elkies, and J.~Propp,
	\emph{Local statistics for random domino tilings of the Aztec diamond},
	Duke Math. J. \textbf{85} (1996), 117--166.
	\href{https://arxiv.org/abs/math/0008243}{arXiv:math/0008243}.
	
	\bibitem{CKP}
	H.~Cohn, R.~Kenyon, and J.~Propp, \emph{A variational principle
		for domino tilings}, J. Amer. Math. Soc. \textbf{14} (2001),
	297--346.
	\href{https://arxiv.org/abs/math/0008220}{arXiv:math/0008220}.
	
	\bibitem{CohnLarsenPropp98}
	H.~Cohn, M.~Larsen, and J.~Propp,
	\emph{The shape of a typical boxed plane partition},
	New York J. Math. \textbf{4} (1998), 137--165.
	\href{https://arxiv.org/abs/math/9801059}{arXiv:math/9801059}.
	
	\bibitem{ColomoNoferiniPronko11}
	F.~Colomo, V.~Noferini, and A.~G.~Pronko,
	\emph{Algebraic arctic curves in the domain-wall six-vertex model},
	J. Phys. A \textbf{44} (2011), 195201.
	\href{https://arxiv.org/abs/1012.2555}{arXiv:1012.2555}.
	
	\bibitem{ColomoPronkoEFP08}
	F.~Colomo and A.~G.~Pronko,
	\emph{Emptiness formation probability in the domain-wall six-vertex model},
	Nuclear Phys. B \textbf{798} (2008), 340--362.
	\href{https://arxiv.org/abs/0712.1524}{arXiv:0712.1524}.
	
	\bibitem{ColomoPronkoArctic10}
	F.~Colomo and A.~G.~Pronko,
	\emph{The arctic curve of the domain-wall six-vertex model},
	J. Stat. Phys. \textbf{138} (2010), no.~4--5, 662--700.
	\href{https://arxiv.org/abs/0907.1264}{arXiv:0907.1264}.
	
	\bibitem{ColomoPronkoLimit10}
	F.~Colomo and A.~G.~Pronko,
	\emph{The limit shape of large alternating sign matrices},
	SIAM J. Discrete Math. \textbf{24} (2010), no.~4, 1558--1571.
	\href{https://arxiv.org/abs/0803.2697}{arXiv:0803.2697}.
	
	\bibitem{ColomoPronkoEFP24}
	F.~Colomo and A.~G.~Pronko,
	\emph{Evaluation of integrals for the emptiness formation probability in the square-ice model},
	Nuclear Phys. B \textbf{1004} (2024), 116565.
	\href{https://arxiv.org/abs/2405.04358}{arXiv:2405.04358}.
	
	\bibitem{ColomoPronkoFrozen26}
	F.~Colomo and A.~G.~Pronko,
	\emph{Frozen-corner enumeration of alternating sign matrices},
	Electron. J. Combin. \textbf{33} (2026), no.~3, Paper P3.32.
	\href{https://arxiv.org/abs/2509.14006}{arXiv:2509.14006}.
	
	\bibitem{ColomoPronkoZinnJustin10}
	F.~Colomo, A.~G.~Pronko, and P.~Zinn-Justin,
	\emph{The arctic curve of the domain-wall six-vertex model in its anti-ferroelectric regime},
	J. Stat. Mech. Theory Exp. (2010), L03002.
	\href{https://arxiv.org/abs/1001.2189}{arXiv:1001.2189}.
	
	\bibitem{ColomoSportiello16}
	F.~Colomo and A.~Sportiello,
	\emph{Arctic curves of the six-vertex model on generic domains: the tangent method},
	J. Stat. Phys. \textbf{164} (2016), no.~6, 1488--1523.
	\href{https://arxiv.org/abs/1605.01388}{arXiv:1605.01388}.
	
	\bibitem{deGierKenyonWatson21}
	J.~de Gier, R.~Kenyon, and S.~S.~Watson,
	\emph{Limit shapes for the asymmetric five vertex model},
	Comm. Math. Phys. \textbf{385} (2021), 793--836.
	\href{https://arxiv.org/abs/1812.11934}{arXiv:1812.11934}.
	
	\bibitem{DemboZeitouni}
	A.~Dembo and O.~Zeitouni,
	\emph{Large Deviations Techniques and Applications},
	second ed., Stochastic Modelling and Applied Probability,
	vol.~38, Springer, Berlin--Heidelberg, 2010.
	
	
	\bibitem{DorlasSamsonov09}
	T.~C.~Dorlas and M.~Samsonov,
	\emph{On the thermodynamic limit of the 6-vertex model},
	\href{https://arxiv.org/abs/0903.2657}{arXiv:0903.2657} (2009).
	
	\bibitem{DornicConte26}
	I.~Dornic and R.~Conte,
	\emph{Geometry of the Ising persistence problem and the universal
		Bonnet--Manin Painlev\'e VI distribution},
	J. Stat. Phys. \textbf{193} (2026), article~104.
	\href{https://arxiv.org/abs/2603.28632}{arXiv:2603.28632}.
	
	\bibitem{DCKKMT}
	H.~Duminil-Copin, K.~K.~Kozlowski, D.~Krachun, I.~Manolescu, and
	T.~Tikhonovskaia, \emph{On the six-vertex model's free energy},
	Comm. Math. Phys. \textbf{395} (2022), 1383--1430.
	\href{https://arxiv.org/abs/2012.11675}{arXiv:2012.11675}.
	
	\bibitem{ElkiesKuperbergLarsenPropp92}
	N.~Elkies, G.~Kuperberg, M.~Larsen, and J.~Propp,
	\emph{Alternating-sign matrices and domino tilings}, Parts I and II,
	J. Algebraic Combin. \textbf{1} (1992), 111--132 and 219--234.
	\href{https://arxiv.org/abs/math/9201305}{arXiv:math/9201305}.
	
	\bibitem{Evans}
	L.~C.~Evans, \emph{Partial Differential Equations}, second ed.,
	Graduate Studies in Mathematics, vol.~19, American Mathematical
	Society, Providence, RI, 2010.
	
	\bibitem{EvansGariepy}
	L.~C.~Evans and R.~F.~Gariepy,
	\emph{Measure Theory and Fine Properties of Functions},
	Studies in Advanced Mathematics,
	CRC Press, Boca Raton, FL, 1992.
	
	
	\bibitem{FischerReibnegger26}
	I.~Fischer and M.~Reibnegger,
	\emph{A new antisymmetrizer-to-determinant formula and a conjecture of Colomo and Pronko},
	\href{https://arxiv.org/abs/2608.24548}{arXiv:2608.24548} (2026).
	
	\bibitem{Fredholm}
	I.~Fredholm, \emph{Sur une classe d'\'equations fonctionnelles},
	Acta Math. \textbf{27} (1903), 365--390.
	
	\bibitem{Gorin14}
	V.~Gorin,
	\emph{From alternating sign matrices to the Gaussian Unitary Ensemble},
	Comm. Math. Phys. \textbf{332} (2014), 437--447.
	\href{https://arxiv.org/abs/1306.6347}{arXiv:1306.6347}.
	
	\bibitem{GorinLiechty25}
	V.~Gorin and K.~Liechty,
	\emph{Boundary statistics for the six-vertex model with DWBC},
	Comm. Pure Appl. Math. \textbf{78} (2025), 1847--1948.
	\href{https://arxiv.org/abs/2310.12735}{arXiv:2310.12735}.
	
	\bibitem{GorinNicoletti25}
	V.~Gorin and M.~Nicoletti,
	\emph{Six-vertex model and random matrix distributions},
	Bull. Amer. Math. Soc. \textbf{62} (2025), 175--234.
	\href{https://arxiv.org/abs/2309.12495}{arXiv:2309.12495}.
	
	\bibitem{GorinPanova15}
	V.~Gorin and G.~Panova,
	\emph{Asymptotics of symmetric polynomials with applications to statistical mechanics and representation theory},
	Ann. Probab. \textbf{43} (2015), 3052--3132.
	\href{https://arxiv.org/abs/1301.0634}{arXiv:1301.0634}.
	
	\bibitem{GR}
	I.~S.~Gradshteyn and I.~M.~Ryzhik, \emph{Table of Integrals,
		Series, and Products}, eighth ed., D.~Zwillinger (ed.),
	V.~Moll (scientific ed.), Academic Press, Amsterdam, 2014.
	
	\bibitem{HalmosSunder}
	P.~R.~Halmos and V.~S.~Sunder,
	\emph{Bounded Integral Operators on $L^2$ Spaces},
	Ergebnisse der Mathematik und ihrer Grenzgebiete, vol.~96,
	Springer-Verlag, Berlin--Heidelberg--New York, 1978.
	
	\bibitem{HartmanWintner53}
	P.~Hartman and A.~Wintner,
	\emph{On the local behavior of solutions of non-parabolic
		partial differential equations},
	Amer. J. Math. \textbf{75} (1953), no.~3, 449--476.
	
	\bibitem{IIKS}
	A.~R.~Its, A.~G.~Izergin, V.~E.~Korepin, and N.~A.~Slavnov,
	\emph{Differential equations for quantum correlation functions},
	Internat. J. Modern Phys. B \textbf{4} (1990), no.~5, 1003--1037.
	
	\bibitem{Izergin87}
	A.~G.~Izergin,
	\emph{Partition function of the six-vertex model in a finite volume},
	Soviet Phys. Dokl. \textbf{32} (1987), 878--879.
	
	\bibitem{IzerginCokerKorepin92}
	A.~G.~Izergin, D.~A.~Coker, and V.~E.~Korepin,
	\emph{Determinant formula for the six-vertex model},
	J. Phys. A \textbf{25} (1992), 4315--4334.
	
	\bibitem{JockuschProppShor}
	W.~Jockusch, J.~Propp, and P.~Shor,
	\emph{Random domino tilings and the arctic circle theorem},
	Ann. Inst. Henri Poincar\'e Comb. Phys. Interact. (2026), 
	\href{https://arxiv.org/abs/math/9801068}{arXiv:math/9801068}.
	
	\bibitem{Kato}
	T.~Kato, \emph{Perturbation Theory for Linear Operators},
	second ed., Classics in Mathematics, Springer-Verlag, Berlin, 1995.
	
	\bibitem{KeatingReshetikhinSridhar22}
	D.~Keating, N.~Reshetikhin, and A.~Sridhar,
	\emph{Integrability of limit shapes of the inhomogeneous six vertex model},
	Commun. Math. Phys. \textbf{391} (2022), no.~3, 1181--1207.
	\href{https://arxiv.org/abs/2004.08971}{arXiv:2004.08971}.
	
	\bibitem{KenyonOkounkov07}
	R.~Kenyon and A.~Okounkov,
	\emph{Limit shapes and the complex Burgers equation},
	Acta Math. \textbf{199} (2007), 263--302.
	\href{https://arxiv.org/abs/math-ph/0507007}{arXiv:math-ph/0507007}.
	
	\bibitem{KenyonOkounkovSheffield06}
	R.~Kenyon, A.~Okounkov, and S.~Sheffield,
	\emph{Dimers and amoebae},
	Ann. of Math. \textbf{163} (2006), 1019--1056.
	\href{https://arxiv.org/abs/math-ph/0311005}{arXiv:math-ph/0311005}.
	
	\bibitem{KenyonPrause22}
	R.~Kenyon and I.~Prause,
	\emph{Gradient variational problems in $\mathbb{R}^2$},
	Duke Math. J. \textbf{171} (2022), no.~14, 3003--3022.
	\href{https://arxiv.org/abs/2006.01219}{arXiv:2006.01219}.
	
	\bibitem{KenyonPrause24}
	R.~Kenyon and I.~Prause,
	\emph{Limit shapes from harmonicity: dominos and the five vertex model},
	J. Phys. A \textbf{57} (2024), no.~3, 035001.
	\href{https://arxiv.org/abs/2310.06429}{arXiv:2310.06429}.
	
	\bibitem{KMST}
	N.~Kitanine, J.~M.~Maillet, N.~A.~Slavnov, and V.~Terras,
	\emph{Master equation for spin-spin correlation functions of the
		XXZ chain}, Nuclear Phys. B \textbf{712} (2005), 600--622.
	\href{https://arxiv.org/abs/hep-th/0406190}{arXiv:hep-th/0406190}.
	
	\bibitem{Korepin}
	V.~E.~Korepin, \emph{Calculation of norms of Bethe wave functions},
	Comm. Math. Phys. \textbf{86} (1982), no.~3, 391--418.
	
	\bibitem{KorepinZinnJustin00}
	V.~E.~Korepin and P.~Zinn-Justin,
	\emph{Thermodynamic limit of the six-vertex model with domain wall boundary conditions},
	J. Phys. A \textbf{33} (2000), 7053--7066.
	\href{https://arxiv.org/abs/cond-mat/0004250}{arXiv:cond-mat/0004250}.
	
	\bibitem{Kozlowski18}
	K.~K.~Kozlowski,
	\emph{On condensation properties of Bethe roots associated with the XXZ chain},
	Commun. Math. Phys. \textbf{357} (2018), 1009--1069.
	\href{https://arxiv.org/abs/1508.05741}{arXiv:1508.05741}.
	
	\bibitem{KrantzParks}
	S.~G.~Krantz and H.~R.~Parks, \emph{The Implicit Function
		Theorem: History, Theory, and Applications}, Modern Birkh\"auser
	Classics, Birkh\"auser, New York, 2013.
	
	\bibitem{Kuperberg96}
	G.~Kuperberg,
	\emph{Another proof of the alternating-sign matrix conjecture},
	Int. Math. Res. Notices (1996), no.~3, 139--150.
	\href{https://arxiv.org/abs/math/9712207}{arXiv:math/9712207}.
	
	\bibitem{LammersTassy24}
	P.~Lammers and M.~Tassy, \emph{Macroscopic behavior of Lipschitz random
		surfaces}, Probab. Math. Phys. \textbf{5} (2024), 177--267,
	\href{https://arxiv.org/abs/2004.15025v1}{arXiv:2004.15025v1}.
	
	\bibitem{Li26}
	Y.~Li,
	\emph{The Colomo--Pronko conjecture for frozen-corner alternating sign matrices},
	\href{https://arxiv.org/abs/2609.14351}{arXiv:2609.14351} (2026).
	
	\bibitem{Liao26}
	Y.~Liao,
	\emph{The Airy line ensemble at the edge of uniform alternating sign matrices},
	\href{https://arxiv.org/abs/2609.20603}{arXiv:2609.20603} (2026).
	
	\bibitem{LiebIce}
	E.~H.~Lieb, \emph{Residual entropy of square ice},
	Phys. Rev. \textbf{162} (1967), 162--172.
	
	\bibitem{LiebWu72}
	E.~H.~Lieb and F.~Y.~Wu,
	\emph{Two-dimensional ferroelectric models},
	in Phase Transitions and Critical Phenomena, vol.~1,
	C.~Domb and M.~S.~Green (eds.), Academic Press, London, 1972,
	pp.~331--490.
	
	\bibitem{LybergKorepinViti23}
	I.~Lyberg, V.~Korepin, and J.~Viti,
	\emph{Fluctuation of the phase boundary in the six-vertex model with domain wall boundary conditions: a Monte Carlo study},
	J. Phys. A \textbf{56} (2023), 495002.
	\href{https://arxiv.org/abs/2303.14669}{arXiv:2303.14669}.
	
	\bibitem{MillsRobbinsRumsey83}
	W.~H.~Mills, D.~P.~Robbins, and H.~Rumsey, Jr.,
	\emph{Alternating sign matrices and descending plane partitions},
	J. Combin. Theory Ser. A \textbf{34} (1983), no.~3, 340--359.
	
	\bibitem{Milnor}
	J.~W.~Milnor, \emph{Topology from the Differentiable Viewpoint},
	Princeton Landmarks in Mathematics, Princeton University Press,
	Princeton, NJ, 1997.
	\href{https://press.princeton.edu/books/paperback/9780691048338/topology-from-the-differentiable-viewpoint}{Princeton University Press}.
	
	\bibitem{Nishigaki98}
	S.~M.~Nishigaki,
	\emph{Level spacing distribution of critical random matrix ensembles},
	Phys. Rev. E \textbf{58} (1998), no.~6, R6915--R6918.
	\href{https://arxiv.org/abs/cond-mat/9807282}{arXiv:cond-mat/9807282}.
	
	\bibitem{NohKim96}
	J.~D.~Noh and D.~Kim,
	\emph{Finite-size scaling and the toroidal partition function
		of the critical asymmetric six-vertex model},
	Phys. Rev. E \textbf{53} (1996), no.~4, 3225--3239.
	\href{https://arxiv.org/abs/cond-mat/9511001}{arXiv:cond-mat/9511001}.
	
	\bibitem{Pauling35}
	L.~Pauling,
	\emph{The structure and entropy of ice and of other crystals with some randomness of atomic arrangement},
	J. Amer. Chem. Soc. \textbf{57} (1935), 2680--2684.
	
	\bibitem{PrahoferSpohn24}
	M.~Pr{\"a}hofer and H.~Spohn,
	\emph{Domain wall fluctuations of the six-vertex model at the ice point},
	J. Phys. A \textbf{57} (2024), 025001.
	\href{https://arxiv.org/abs/2305.09502}{arXiv:2305.09502}.
	
	\bibitem{Propp01}
	J.~Propp,
	\emph{The many faces of alternating-sign matrices},
	in \emph{Discrete Models: Combinatorics, Computation, and Geometry},
	Discrete Math. Theor. Comput. Sci. Proc. AA (2001), 43--58.
	\href{https://arxiv.org/abs/math/0208125}{arXiv:math/0208125}.
	
	\bibitem{PalamarchukReshetikhin}
	K.~Palamarchuk and N.~Reshetikhin,
	\emph{The 6-vertex model with fixed boundary conditions},
	\href{https://arxiv.org/abs/1010.5011}{arXiv:1010.5011} (2010).
	
	\bibitem{ReshetikhinSridhar17}
	N.~Reshetikhin and A.~Sridhar,
	\emph{Integrability of limit shapes of the six vertex model},
	Commun. Math. Phys. \textbf{356} (2017), no.~2, 535--565.
	\href{https://arxiv.org/abs/1510.01053}{arXiv:1510.01053}.
	
	\bibitem{RobbinsRumsey86}
	D.~P.~Robbins and H.~Rumsey, Jr.,
	\emph{Determinants and alternating sign matrices},
	Adv. Math. \textbf{62} (1986), 169--184.
	
	\bibitem{Rockafellar}
	R.~T.~Rockafellar, \emph{Convex Analysis}, Princeton Mathematical
	Series, vol.~28, Princeton University Press, Princeton, NJ, 1970.
	\href{https://press.princeton.edu/books/paperback/9780691015866/convex-analysis}{Publisher page}.
	
	\bibitem{RuelleVariational}
	D.~Ruelle, \emph{A variational formulation of equilibrium statistical
		mechanics and the Gibbs phase rule}, Comm. Math. Phys.
	\textbf{5} (1967), 324--329.
	\href{https://www.ihes.fr/~ruelle/PUBLICATIONS/%5B18%5D.pdf}{Article}.
	
	\bibitem{Sheffield05}
	S.~Sheffield, \emph{Random surfaces}, Ast\'erisque \textbf{304} (2005).
	\href{https://arxiv.org/abs/math/0304049}{arXiv:math/0304049}.
	
	\bibitem{Simon}
	B.~Simon, \emph{Trace Ideals and Their Applications}, second ed.,
	Mathematical Surveys and Monographs, vol.~120,
	American Mathematical Society, Providence, RI, 2005.
	
	\bibitem{Sutherland67}
	B.~Sutherland,
	\emph{Exact solution of a two-dimensional model for hydrogen-bonded crystals},
	Phys. Rev. Lett. \textbf{19} (1967), 103--104.
	
	\bibitem{SutherlandYangYang67}
	B.~Sutherland, C.~N.~Yang, and C.~P.~Yang,
	\emph{Exact solution of a model of two-dimensional ferroelectrics
		in an arbitrary external electric field},
	Phys. Rev. Lett. \textbf{19} (1967), no.~10, 588--591.
	
	\bibitem{SyljuasenZvonarev04}
	O.~F.~Sylju{\aa}sen and M.~B.~Zvonarev,
	\emph{Directed-loop Monte Carlo simulations of vertex models},
	Phys. Rev. E \textbf{70} (2004), 016118.
	\href{https://arxiv.org/abs/cond-mat/0401491}{arXiv:cond-mat/0401491}.
	
	\bibitem{TarasovVarchenko95}
	V.~Tarasov and A.~Varchenko,
	\emph{Completeness of Bethe vectors and difference equations with regular singular points},
	Int. Math. Res. Not. (1995), no.~13, 637--669.
	\href{https://arxiv.org/abs/q-alg/9504011}{arXiv:q-alg/9504011}
	
	\bibitem{TracyWidom}
	C.~A.~Tracy and H.~Widom,
	\emph{Fredholm determinants, differential equations and matrix models},
	Comm. Math. Phys. \textbf{163} (1994), 33--72.
	\href{https://arxiv.org/abs/hep-th/9306042}{arXiv:hep-th/9306042}.
	
	\bibitem{WielandASM}
	B.~Wieland,
	\emph{Frozen regions of ASMs}
	(simulation data and code), \url{https://nokedli.net/asm-frozen/}.
	
	\bibitem{YangYang66}
	C.~N.~Yang and C.~P.~Yang,
	\emph{One-dimensional chain of anisotropic spin-spin interactions. I.
		Proof of Bethe's hypothesis for ground state in a finite system},
	Phys. Rev. \textbf{150} (1966), 321--327.
	
	\bibitem{Zeilberger96}
	D.~Zeilberger,
	\emph{Proof of the alternating sign matrix conjecture},
	Electron. J. Combin. \textbf{3} (1996), no.~2, Research Paper 13.
	\href{https://arxiv.org/abs/math/9407211}{arXiv:math/9407211}.
	
	\bibitem{ZeilbergerRefined96}
	D.~Zeilberger,
	\emph{Proof of the refined alternating sign matrix conjecture},
	New York J. Math. \textbf{2} (1996), 59--68.
	\href{https://arxiv.org/abs/math/9606224}{arXiv:math/9606224}.
	
	\bibitem{ZinnJustin00}
	P.~Zinn-Justin,
	\emph{Six-vertex model with domain wall boundary conditions and one-matrix model},
	Phys. Rev. E \textbf{62} (2000), 3411--3418.
	\href{https://arxiv.org/abs/math-ph/0005008}{arXiv:math-ph/0005008}.
	
	\bibitem{ZinnJustin02}
	P.~Zinn-Justin,
	\emph{The influence of boundary conditions in the six-vertex model},
	\href{https://arxiv.org/abs/cond-mat/0205192}{arXiv:cond-mat/0205192} (2002).
	
\end{thebibliography}
\end{document}